\documentclass[11pt,reqno]{amsart}
\usepackage[utf8]{inputenc}
\usepackage[T1]{fontenc}
\usepackage[english]{babel}
\usepackage{amsmath,amsthm,amssymb,xcolor}
\usepackage[colorlinks=true]{hyperref}
\hypersetup{linkcolor=red,citecolor=blue,filecolor=dullmagenta,urlcolor=blue}
\usepackage[square,numbers,sort&compress]{natbib}
\usepackage{enumitem}
\usepackage[letterpaper, margin=2.6cm]{geometry}
\numberwithin{equation}{section}

\theoremstyle{plain}
\newtheorem{thm}{Theorem}[section]
\newtheorem{lem}[thm]{Lemma}
\newtheorem{cor}[thm]{Corollary}
\newtheorem{prop}[thm]{Proposition}
\theoremstyle{definition}

\theoremstyle{remark}
\newtheorem{rem}[thm]{Remark}

\DeclareMathOperator{\sech}{sech}
\newcommand{\pt}{\partial_t}
\newcommand{\py}{\partial_y}
\newcommand{\eps}{\varepsilon}
\newcommand{\R}{\mathbb{R}}

\newcommand{\zB}{\zeta_B}
\newcommand{\vA}{\varphi_A}
\newcommand{\vB}{\varphi_B}
\newcommand{\gar}{\gamma}
\newcommand{\Opg}{{(1-\gar \partial_y^2)^{-1}}}
\newcommand{\LL}{\mathcal{L}}
\newcommand{\Jap}[2]{\left\langle {#1}, {#2} \right\rangle}
\newcommand{\et}{\eta}
\newcommand{\kk}{\kappa_*}
\newcommand{\hs}{h_*}
\newcommand{\bmin}{b_{\min}}
\newcommand{\Hc}{\mathbf{E}_H}
\newcommand{\bW}{\mathfrak b}
\newcommand{\rhoell}{\varrho_\ell}
\newcommand{\Rf}{\mathcal{R}}
\newcommand{\Eg}{\mathcal{E}_\gar}
\newcommand{\V}{\mathcal V}
\newif\ifCstexplicit
\newcommand{\Cst}{\ifCstexplicit\frac{4}{e\,\kk}\else C_*\fi}

\newcommand{\be}{\begin{equation}}
\newcommand{\ee}{\end{equation}}
\newcommand{\bea}{\begin{equation}\begin{aligned}}
\newcommand{\eea}{\end{aligned} \end{equation}}
\newcommand{\ba}{\begin{aligned}}
\newcommand{\ea}{\end{aligned}}
\newcommand{\bpm}{\begin{pmatrix}}
\newcommand{\epm}{\end{pmatrix}}

\newcommand{\ben}{\begin{enumerate}}
\newcommand{\een}{\end{enumerate}}

\title[Kinks of gKdV equations]{Kinks of generalized Korteweg-de Vries equations:\\ asymptotic stability under a positivity condition}
\author[Alegr\'ia]{Francisco Alegria}
\address{ Instituto de Ciencias Físicas y Matemáticas, Facultad de Ciencias Universidad Austral de Chile, Valdivia, Chile.}
\email{franciscoalegria@uach.cl}

\author[Maul\'en]{Christopher Maul\'en}
\address{Departamento de Ingenier\'ia Matem\'atica \& CI$^2$MA, Facultad de Ciencias F\'isicas y Matem\'aticas, Universidad de Concepci\'on, Concepci\'on, Chile.}
\email{chrismaulen@udec.cl}

\date{\today}

\begin{document}

\begin{abstract}
We consider the defocusing generalized Korteweg-de Vries equation, written in terms of a double-well potential $W$. In the cubic case the asymptotic stability of the kink was proved by Merle and Vega by means of the Miura transformation, and the case of other powers remained open. In this paper we prove that the kink $H$ joining two consecutive zeros of $W$ is asymptotically stable in the energy space, provided the function $\mathfrak b=\frac{3(W')^2}{2W}-2W''$ is positive between the two zeros of $W$. This is the case of the power nonlinearities $|u|^{p-1}u$, $p\geq 3$, with any speed $c>0$, and of kinks of the cubic-quintic (2+4) KdV equation of internal waves. The proof uses virial estimates in the spirit of the works by Kowalczyk, Martel, Mu\~noz and Van Den Bosch, and a transformed problem in which only the positivity of $\mathfrak b$ is needed.
\end{abstract}

\maketitle

\setcounter{tocdepth}{2}
\tableofcontents

\section{Introduction}

\subsection{Setting}
In this work we study the long time dynamics of kink solutions for generalized Korteweg-de Vries (gKdV) models written in terms of a double-well potential $W$,
\begin{equation}\label{eq:mKdV}
\pt u + \partial_x\left(\partial_x^2 u - W'(u)\right) = 0,\quad (t,x)\in \R \times \R .
\end{equation}
 Here $u=u(t,x)$ is assumed real-valued. Equation \eqref{eq:mKdV} is Hamiltonian, $\pt u=\partial_x E'(u)$, and it formally preserves the energy
\begin{equation}\label{eq:E}
E[u] = \int_{\R}\left(\frac{1}{2} (\partial_x u)^2 + W(u)\right)  dx \quad (\mbox{Energy}).
\end{equation}
 Notice that \eqref{eq:E} coincides with the potential part of the energy of the scalar field models
\[\pt^2\phi-\partial_x^2\phi+W'(\phi)=0,\]
 studied by Kowalczyk, Martel, Mu\~noz and Van Den Bosch \cite{KMMV21}. Both dynamics share the kink solution, but not the Hamiltonian structure, which is given by $\partial_x$ in \eqref{eq:mKdV} and by the symplectic matrix in the scalar field case. One of our motivations is to understand how this difference affects the stability theory of kinks.

\medskip

Equation \eqref{eq:mKdV} is the defocusing gKdV equation
\begin{equation}\label{eq:gkdv_lab}
\pt v+\partial_x^3v-\partial_x\left(f(v)\right)=0
\end{equation}
with nonlinearity $f=W'$, and there is no loss of generality in writing $W'=f$. For a given nonlinearity $f$, the kinks are not necessarily static, and they travel with some speed. Indeed, if $v(t,x)=H(x+ct)$ is a kink of \eqref{eq:gkdv_lab} connecting $\zeta_-$ to $\zeta_+$, after integrating once the profile equation we obtain $H''=f(H)-cH+k$ for some $k\in \R$. Then $H$ is the static kink of \eqref{eq:mKdV} for
\begin{equation}\label{eq:W_f}
W'(s)=f(s)-cs+k,\quad \mbox{that is,}\quad W(s)=F(s)-\frac c2s^2+ks+\mathrm{const},\quad F'=f ,
\end{equation}
and $u(t,x)=v(t,x-ct)$ solves \eqref{eq:mKdV}. The constant $k$ plays no role, since the nonlinearity appears in \eqref{eq:gkdv_lab} as $\partial_x f$. The conditions $W'(\zeta_\pm)=0$ determine the speed:
\[
c=\frac{f(\zeta_+)-f(\zeta_-)}{\zeta_+-\zeta_-}.
\]
 In particular, a nonlinearity may have travelling kinks and no static one. This is the case of $f(v)=|v|^{p-1}v$: the potential $W=F$ has a single well, so that \eqref{eq:mKdV} with $W'=f$ has no kink, whereas for each $c>0$ the potential in \eqref{eq:W_f} is a double well with minima $\pm c^{1/(p-1)}$, and the corresponding kink travels with speed $c$, see Section \ref{Sec:appl}. Conversely, the Galilean transformation $v(t,x)\mapsto v(t,x-\beta t)$ sends \eqref{eq:gkdv_lab} to the same equation with $f$ replaced by $f-\beta \mathrm{id}$, and a kink of speed $c$ to a kink of speed $c-\beta$. Notice that \eqref{eq:W_f} does not change under this transformation. Therefore, the potential $W$ is invariant under Galilean transformations, and we shall state all our results for \eqref{eq:mKdV}, as it is done with the potential $W$ in \cite{KMMV21}.

\medskip

\noindent {\it Assumptions on the potential}. As in \cite[(1.3)]{KMMV21}, with one more derivative and with an additional alternative needed only for the Cauchy problem, we assume:

\begin{enumerate}[label=(W\arabic*)]
\item \label{W1} $W:\R \to[0,\infty)$ is of class $C^4$;
\item \label{W2} there are two points $\zeta_-<\zeta_+$ where $W$ vanishes, with $W'(\zeta_\pm)=0$ and $W''(\zeta_\pm)>0$, and $W$ is positive on $(\zeta_-,\zeta_+)$;
\item \label{W3} either (a) $W'$ is real-analytic on $\R$ and its Taylor series at $0$ has infinite radius of convergence (for instance, $W$ is a polynomial), or (b) $W''(\zeta_-)=W''(\zeta_+)$ (for instance, $W$ is even with respect to $\frac{\zeta_-+\zeta_+}2$).
\end{enumerate}

Under \ref{W1}--\ref{W2}, the profile equation $h''=W'(h)$ has a solution increasing from $\zeta_-$ to $\zeta_+$, unique up to translations, which is a static solution of \eqref{eq:mKdV}: the kink. Its properties are well-known, see \cite[Lemma~1.1 and \S2.1]{KMMV21}. The new point below is the bound on $H^{(5)}$, for which we use $W\in C^4$, see Section \ref{ssec:kink}.

\begin{lem}\label{lem:kink0}
Assume \ref{W1}-\ref{W2}. There exists a solution $H\in C^5(\R)$ of
\begin{equation}\label{eq:Hcprofile}
H''=W'(H)\ \mbox{ on }\R,\quad \lim_{-\infty}H=\zeta_-,\quad \lim_{+\infty}H=\zeta_+ ,
\end{equation}
which is unique up to translations, is increasing, $H'>0$, and satisfies the first integral
\begin{equation}\label{eq:bogo}
\frac12(H')^2=W(H) .
\end{equation}
Furthermore, setting
\begin{equation}\label{Hc'}
\kappa_\pm=\sqrt{W''(\zeta_\pm)},\quad \kappa=\min \{\kappa_-,\kappa_+\},\quad \kk=\frac \kappa2 ,
\end{equation}
there exists $C>0$ such that
\[|H(y)-\zeta_\pm|\leq Ce^{\mp \kappa_\pm y} \mbox{ for }\pm y\geq0,\]
and on $\R$, for $1\leq k\leq5$,
\begin{equation*}
|H^{(k)}(y)|\leq Ce^{-\kappa|y|}=Ce^{-2\kk|y|}.
\end{equation*}
\end{lem}

We fix the translation invariance by requiring $H(0)=s_0$, where $s_0\in(\zeta_-,\zeta_+)$ is a point at which $W|_{[\zeta_-,\zeta_+]}$ attains its maximum. Then
\[
H''(0)=W'(s_0)=0,
\]
and $H'$ is maximal at $y=0$. For instance, the potential $W(s)=\frac14(s^2-c)^2$ corresponds to the defocusing mKdV equation ($f(v)=v^3$ in \eqref{eq:W_f}), and in this case
\begin{equation*}
H(y)=\sqrt c\tanh(\sqrt{c/2} y),\quad \kappa_\pm=\sqrt{2c},\quad \kk=\sqrt{c/2}.
\end{equation*}

\medskip

Recall that \eqref{eq:mKdV} formally conserves, in addition to the energy in \eqref{eq:E}, the quantities
\begin{equation}\label{eq:conserved}
M[u]=\int u^2  dx\quad (\mbox{Mass}),\quad \int u   dx\quad (\mbox{Mean}).
\end{equation}
However, these quantities are not well-defined in general. Since $W\geq0$, the energy \eqref{eq:E} is nonnegative, and the set of functions with finite energy is
\[
\mathbf{E}=\{u \in L^1_{\rm loc}\ :\ \partial_x u \in L^2(\R),\  \sqrt{W(u)}\in L^2(\R)\}.
\]
This set contains the kink. To study the stability of $H$, we work in s subset of $\mathbf{E}$, given by
\begin{equation}\label{def:Energyspace}
\Hc = H+H^1(\R)=\{u\in \mathbf{E}\ :\ u-H\in H^1(\R)\},
\end{equation}
as in \cite{KMMV21}. The energy is finite and continuous on $\Hc$, and it is conserved by the flow.On the other hand, the mass and the mean \eqref{eq:conserved} are not defined on $\Hc$, and they will not be used in this paper.

\medskip

 The linearized operator around the kink is $\LL=-\py^2+W''(H)$, the same as in \cite{KMMV21}, and the linearized flow of \eqref{eq:mKdV} is $\py \LL$. Notice that the kink is static, and that, for perturbations in $\Hc$, its position is the only parameter to be modulated. Indeed, \eqref{eq:mKdV} has no travelling kink joining $\zeta_-$ to $\zeta_+$ with nonzero speed, and a perturbation in $H^1$ does not modify the limits at $\pm\infty$, see Subsection \ref{ssec:kink}. This differs from the scalar field models \cite{KMMV21}, where kinks can be Lorentz boosted without changing the limits $\zeta_\pm$.

\subsection{Main results}\label{ssec:main}

 We first state the orbital stability of the kink.

\begin{thm}[Orbital stability]\label{MT1}
Assume \ref{W1}-\ref{W3}. There exist $\delta_0>0$ and $C_0>0$ such that for all $0<\delta<\delta_0$ the following holds. Let $u_0\in \Hc$ be such that \[\| u_0- H\|_{H^1}<\delta.\] Then there exists a unique global solution $u$ of \eqref{eq:mKdV} with $u(0)=u_0$. Moreover, for some $\rho \in C^1(\R;\R)$
\begin{equation}\label{OS}
\sup_{t\in \R} \| u(t,\cdot-\rho(t))-H \|_{H^1} \leq C_0\| u_0- H\|_{H^1},
\quad \sup_{t\in \R}|\rho'(t)|\leq C_0\delta .
\end{equation}
\end{thm}

For kinks of defocusing gKdV equations with $H'>0$, the orbital stability goes back to Zhidkov \cite[Theorem~III.2.4]{Zhi01}. For the cubic case, Merle and Vega gave a complete proof in $H^1$, including an adapted Cauchy theory \cite[Proposition~3.1]{MV03}, see also the discussion in \cite[Section~1]{Mu16}. We need the bound on $\rho'$ in \eqref{OS} and the compatibility with the Cauchy theory of Subsection \ref{ssec:cauchy} under \ref{W3}, and for this reason we give a proof in Section \ref{ssec:orbital}, by standard energy arguments.

\medskip

In the spirit of \cite{KMMV21}, we give a simple sufficient condition on $W$ for the asymptotic stability of the kink, with no symmetry assumption on $W$ or on the kink. The condition is written in terms of the function $\bW:(\zeta_-,\zeta_+)\to \R$ defined by
\begin{equation}\label{eq:bW}
\bW=\frac{3 (W')^2}{2 W}-2W'' = 2\mathcal V-\frac{(W')^2}{2W},
\end{equation}
where $\mathcal V=-W(\log W)''=\frac{(W')^2}{W}-W''$ is the transformed potential of \cite{KMMV21}, in terms of which their condition is written.

Our main result is the following. It is proved in Section \ref{Sec:proof}.

\begin{thm}[Asymptotic stability]\label{MT}
Assume \ref{W1}-\ref{W3}, and that
\begin{equation}\label{eq:bmin}
\bmin=\inf_{(\zeta_-,\zeta_+)}\bW>0 .
\end{equation}
Then $H$ is asymptotically stable in the energy space: taking $\delta_0$ smaller if necessary, the solution $u$ and the shift $\rho$ of Theorem \ref{MT1} satisfy, for any bounded interval $I\subset \R$,
\begin{equation}\label{AS}
\lim_{t\to +\infty} \| u (t,\cdot - \rho(t))- H\|_{H^1(I)}=0 .
\end{equation}
Moreover, we have the integrated local decay estimate
\begin{equation}\label{eq:intro_int}
\int_0^\infty  \int_\R \sech^2(\kk y)\left(\eps^2+(\py \eps)^2+(\py^2\eps)^2\right)(t,y) dy dt+\int_0^\infty|\rho'(t)|^2 dt<\infty .
\end{equation}
\end{thm}

In the proof of Theorem \ref{MT}, condition \eqref{eq:bmin} is only used to obtain the coercivity of the quadratic form of the operator $-3\py^2+\bW(H)$ in the virial estimates of Sections \ref{Sec:virial} and \ref{Sec:proof}. Therefore, Theorem \ref{MT} may be improved for specific potentials by a case-by-case spectral analysis of this operator.

Condition \eqref{eq:bmin} plays the role of the repulsivity condition \cite[(1.6)]{KMMV21}. Using the identity $\bW'=-4\sqrt W(\sqrt W)'''$, see Subsection \ref{ssec:darboux}, we obtain a sufficient condition of the same form as \cite[(1.6)]{KMMV21}.

\begin{cor}\label{cor:monot}
Assume \ref{W1}-\ref{W3}, and that there exists $\zeta_0\in[\zeta_-,\zeta_+]$ such that
\begin{equation}\label{eq:monot}
(s-\zeta_0) \left(\sqrt W\right)'''(s)\ \geq \ 0\quad \mbox{for all }s\in(\zeta_-,\zeta_+),
\end{equation}
or equivalently $(s-\zeta_0) \bW'(s)\leq0$. Then
\begin{equation*}
\bmin=\min \{W''(\zeta_-),W''(\zeta_+)\}>0,
\end{equation*}
and $H$ is asymptotically stable.
\end{cor}

We prove Corollary \ref{cor:monot} in Subsection \ref{ssec:darboux}. It applies to the squares of cubic polynomials and to the $\phi^8$ potentials of Section \ref{Sec:appl}.

\medskip

Going back to \eqref{eq:gkdv_lab} by means of \eqref{eq:W_f}, we obtain the result for a prescribed nonlinearity.

\begin{cor}\label{cor:lab}
Let $f\in C^3(\R)$ and $c,k\in \R$ be such that the potential $W$ given by \eqref{eq:W_f}, normalized by $W(\zeta_\pm)=0$, satisfies \ref{W1}-\ref{W3} and \eqref{eq:bmin}. Then the travelling kink $H(x+ct)$ of \eqref{eq:gkdv_lab} is asymptotically stable, in the following sense. If
\[
\|v_0-H\|_{H^1}<\delta<\delta_0,
\]
there exists $\rho \in C^1$ such that $\sup_{t\geq0}|\rho'(t)-c|\leq C_0\delta$ and, for any bounded interval $I$,
\begin{equation*}
\lim_{t\to+\infty}\|v(t,\cdot-\rho(t))-H\|_{H^1(I)}=0,\qquad \lim_{t\to+\infty}\rho'(t)=c.
\end{equation*}
In particular, this is the case for $f(v)=|v|^{p-1}v$ with $p\geq3$ and any $c>0$.
\end{cor}

In the case $f(v)=|v|^{p-1}v$, Corollary \ref{cor:lab} answers, for $p\geq3$ and in $H^1_{\rm loc}$, the question left open by Merle and Vega. Precisely, they proved the asymptotic stability of the kink for $p=3$ by means of the Miura transformation, and they pointed out that this is still an open problem for different powers \cite{MV03},  see Proposition \ref{prop:powers} for more details. As far as we know, this work is the first to address this question.

The restriction $p\geq3$ is due to the regularity of the potential, and not to the criterion. Indeed, \eqref{eq:bmin} holds for any $p>1$ and any $c>0$, see Lemma \ref{lem:b1}, but for $1<p<3$ the potential given by \eqref{eq:W_f} is not of class $C^4$, and \ref{W1} fails. The parts of the proof where this regularity is used are described in Remark \ref{rem:p}.

\begin{rem}[The constant case]\label{rem:integrable}
By Lemma \ref{lem:bW}, $\bW$ is constant on $(\zeta_-,\zeta_+)$ if and only if $\sqrt W$ is a quadratic polynomial there. This means that on $[\zeta_-,\zeta_+]$ one has
\[
W(s)=\alpha^2(s-\zeta_-)^2(\zeta_+-s)^2.
\]
In that case,
\begin{equation*}
\bW \equiv2\alpha^2(\zeta_+-\zeta_-)^2>0.
\end{equation*}
Up to an affine change of the unknown and a scaling, this is the $\phi^4$ potential of the integrable defocusing mKdV equation. It is interesting to compare this fact with \cite[\S5.2]{KMMV21} , which shows that $\mathcal V$ is constant only for the integrable sine-Gordon model. In \cite{KMMV21}, the constant case is excluded by the condition $\mathcal V'\not \equiv0$, and this is consistent with the lack of asymptotic stability of the sine-Gordon kink in the energy space \cite[Remark~1.3]{KMM17}. Furthermore, for the same $\phi^4$ potential $W_4=(\phi^2-1)^2$ their condition fails, and their theorem does not apply \cite[\S5.3.1]{KMMV21}. In our setting, the sine-Gordon potential satisfies \eqref{eq:bmin}, since by \eqref{eq:bW} one has
\[
\bW=\frac{3-\cos s}2\geq1.
\]
Therefore, for KdV-type flows the integrable case is not excluded. Mathematically speaking, the conjugated flow is anti-self-adjoint, and the localized term of indefinite sign that repulsivity controls in the scalar field case does not appear, see Lemma \ref{lem:der_of_J}.

 Condition \eqref{eq:bmin} is invariant under the normalizations used above and in Section \ref{Sec:appl}. Indeed, the affine change of the unknown $u=\alpha \tilde u+\beta$, $\alpha \ne0$, transforms \eqref{eq:mKdV} into the same equation with the potential $\widetilde W(\tilde s)=\alpha^{-2}W(\alpha \tilde s+\beta)$, for which $\widetilde{\bW}(\tilde s)=\bW(\alpha \tilde s+\beta)$. The scaling $u(t,x)=\tilde u(\nu^3t,\nu x)$, $\nu>0$, replaces $W$ by $\nu^{-2}W$ and $\bW$ by $\nu^{-2}\bW$. Finally, Galilean transformations leave $W$ unchanged, as observed after \eqref{eq:W_f}.
\end{rem}

\medskip

 Condition \eqref{eq:bmin} does not exclude internal modes of $\LL$, that is, eigenvalues in $(0,\kappa^2)$. For $W(s)=\frac14(s^2-c)^2$, the operator $\LL$ has the eigenvalue $\frac{3c}2\in(0,2c)$, and the same happens for the nonintegrable power potentials $W_{p,c}$ of Section \ref{Sec:appl} with $p\in \{4,5\}$, see Remark \ref{rem:internal}. In \cite{KMMV21}, the repulsivity condition rules out internal modes and resonances, which are known spectral obstructions to virial estimates for wave-type flows. Internal modes can be handled at the price of additional arguments, for odd perturbations \cite{KMM17,KM24,CM23} and, under a Fermi golden rule, for general perturbations of moving kinks \cite{CLY26}. Here the linearized flow is $\py \LL$, and an eigenfunction of $\LL$ is not a mode of $\py \LL$. In the proof of Theorem \ref{MT} we use the spectral gap $\lambda_1>0$ of Lemma \ref{lem:L-properties}, by means of Lemma \ref{lem:gap_M}, but not the absence of eigenvalues of $\LL$ in $(0,\kappa^2)$.

\medskip

Moreover, the condition \eqref{eq:bmin} is not always satisfied. By Lemma \ref{lem:bW}$(i)$, at any interior local minimum of $g=\sqrt W$ one has $\bW=-4gg''\leq0$. For instance, $W_a(s)=(1-s^2)^2(s^2+a)^2$ with $0<a<1$ is an even polynomial satisfying \ref{W1}-\ref{W3}, its kink joins $-1$ to $1$, and $\bW(0)=-8a(1-a)<0$. We do not know whether the kinks of such potentials are asymptotically stable, nor whether the spectral analysis mentioned after Theorem \ref{MT} is enough to treat them.

The extra derivative in \ref{W1}, with respect to \cite[(1.3)]{KMMV21}, is also needed because $b_1=\bW(H)$ and its first two derivatives appear in the second and third virial estimates, see Section \ref{Sec:virial}.

Sections \ref{Sec:virial}-\ref{Sec:proof} only use \ref{W1}-\ref{W2}, \eqref{eq:bmin}, and three properties of the Cauchy theory of Subsection \ref{ssec:cauchy}, namely local well-posedness in $\Hc$, persistence of $H^2$ regularity and conservation of energy. Any Cauchy theory with these properties can be used instead of \ref{W3}.

In Section \ref{Sec:appl} we check the condition \eqref{eq:bmin} on several models, following \cite[\S5]{KMMV21}. Since for KdV-type equations the physical datum is the nonlinearity $f$, we order them by $f$. We consider the power nonlinearities $f(v)=|v|^{p-1}v$, $p\geq3$, which include mKdV, the quadratic-cubic nonlinearity of the Gardner equation \cite{Ka12}, whose kinks reduce to the mKdV kink, and the cubic-quintic nonlinearities $f(v)=av^5-bv^3$, $a>0$, of the (2+4) KdV equation of internal waves in a symmetric three-layer fluid \cite{KKSPR11,KP22}. For the latter we describe all the kinks whose potential satisfies \ref{W1}-\ref{W2}, and \eqref{eq:bmin} holds for all of them except for the odd kinks which are static or travel to the right, see Proposition \ref{prop:cq}. This family contains the kinks of the quintic perturbation $f(v)=v^3+\mu v^5$, $\mu>0$, of mKdV, the non-symmetric kink of the $\phi^6$ potential, and kinks whose potentials are of Christ-Lee type \cite{CL75}, see Subsection \ref{ssec:cq}. Finally, we compare \eqref{eq:bmin} with the repulsivity condition on the squares of cubic polynomials, the $\phi^8$ potentials, the sine-Gordon potential $W=1-\cos s$ and the double sine-Gordon potentials, see Subsection \ref{ssec:criteria}. The two conditions are not comparable. For several of these potentials the repulsivity condition fails, while \eqref{eq:bmin} fails for some double sine-Gordon potentials.

\subsection{Previous results}\label{ssec:lit}
We classify the main previous results into four lines: kinks of KdV-type equations, solitons of gKdV equations, kinks of scalar field models, and the Cauchy problem around kink-like backgrounds.

\medskip

\noindent {\it Kinks of KdV-type equations}. For $W(s)=\frac14(s^2-c)^2$, equation \eqref{eq:gkdv_lab} is the defocusing modified KdV equation. This model is completely integrable, and it is related to the KdV equation by means of the Miura transformation. If $v$ solves mKdV, then $w=v^2+\sqrt2 v_x$ solves
\[
\pt w+\partial_x^3 w-3 w \partial_x w=0,
\]
and the Miura image of the kink is the constant $c$. The map $v^2-\sqrt2 \partial_x v$ also sends solutions to solutions, and it sends the kink to a KdV soliton on the constant state $c$. Merle and Vega \cite{MV03} used this second map, see \cite[(2.2) and (2.7)]{MV03}, to obtain the $L^2$ stability and asymptotic stability of the KdV soliton from the $H^1$ stability of the mKdV kink and the results of Martel and Merle \cite{MM01}. As a consequence, they proved the asymptotic stability of the mKdV kink in $H^1_{\rm loc}$ \cite[Corollary 4.4]{MV03} (see also \cite{AMV13,Mu16} for multi-solitons and multi-kinks via the Gardner equation). Their argument is restricted to the cubic case, since no analogue of the Miura map is known for other nonlinearities. For a class of non-integrable defocusing gKdV equations, Mu\~noz \cite{Mu16} obtained the $H^1$ stability of well-prepared generalized multi-kinks. For the defocusing mKdV equation with kink-type boundary conditions and generic data in weighted Sobolev spaces, the long-time asymptotics was obtained by inverse scattering in \cite{XZF23,ZXF25}, see also \cite{WXF25}. These results also rely on the integrability of the cubic case. However, Theorem \ref{MT} does not use any integrable structure. In the cubic case, it provides a direct proof of the Merle-Vega corollary, in the same $H^1_{\rm loc}$ topology. This proof does not use the Liouville theorem, the compactness arguments or the nonlinear Miura map. Only the linearization at the kink of the first map $v^2+\sqrt2 v_x$ is used. Up to a constant, it coincides with the factor $M$ of the factorization $\LL=M^*M$. Up to normalization, the linearization of the map used in \cite{MV03} is $\sqrt2 M^*$, see Remark \ref{rem:cubic}.

\medskip

\noindent {\it Solitons of gKdV equations}. Pego and Weinstein \cite{PW94} proved the asymptotic stability of gKdV solitons in exponentially weighted spaces, under spectral assumptions, and Mizumachi \cite{Miz01} for perturbations with polynomial decay. In the energy space, Martel and Merle proved the asymptotic stability of subcritical gKdV solitons by means of a nonlinear Liouville theorem \cite{MM01}, and then by a direct virial argument \cite{MM05}, see also \cite{Ma06} for related linear problems and \cite{MM08} for general nonlinearities. For the focusing mKdV equation, Germain, Pusateri and Rousset \cite{GPR16} obtained the full asymptotic stability of solitons, with a modified scattering description of the radiation, by combining the virial approach of \cite{MM05} with the weighted estimates of \cite{PW94}. The virial approach was extended to the Zakharov-Kuznetsov equation in \cite{CMPS16}.

\medskip

\noindent {\it Kinks of scalar field models}. For scalar field models, the orbital stability of kinks goes back to Henry, Perez and Wreszinski \cite{HPW82}. Asymptotic stability results were obtained by Cuccagna \cite{Cuc08} for the planar $\phi^4$ kink in three space dimensions, under compactly supported perturbations, and by Kopylova and Komech \cite{KK11} for odd perturbations of the kink of relativistic Ginzburg-Landau equations. Kowalczyk, Martel and Mu\~noz \cite{KMM17} proved the asymptotic stability of the $\phi^4$ kink under odd perturbations in the energy space, by means of virial estimates, and \cite{KMMV21} gives a sufficient condition on $W$ without symmetry assumptions. The asymptotic stability of kinks with internal modes was proved under odd perturbations in \cite{KM24,CM23}, and, without symmetry assumptions, for moving kinks with one internal mode, under a repulsivity condition on a twice transformed potential and a Fermi golden rule \cite{CLY26}. Delort and Masmoudi \cite{DM22} obtained long-time dispersive estimates for small, smooth, decaying and odd perturbations of the $\phi^4$ kink, on time intervals of length almost $\delta^{-4}$, where $\delta$ is the size of the perturbation, and Germain and Pusateri \cite{GP22} studied quadratic Klein-Gordon equations with a potential by means of the distorted Fourier transform. For the sine-Gordon kink, the asymptotic stability fails in the energy space because of the wobbling kinks \cite[Remark~1.3]{KMM17}, see also \cite[Proposition~1.11]{CLL20}, although it holds in the energy space on a manifold of symmetric data of infinite codimension \cite{AMP23}. In weighted spaces with polynomial weights, the asymptotic stability was proved for odd perturbations \cite{LS23}, by inverse scattering \cite{CLL20}, by means of the B\"acklund transformation \cite{KY26}, and, without symmetry assumptions and without using integrability, by means of the distorted Fourier transform \cite{CL24}. Finally, the asymptotic stability of the kink of the fourth-order $\phi^4$ model in the energy space was proved in \cite{MaMu25}.

\medskip

\noindent {\it The Cauchy problem}. Local theories for KdV-type equations with bore-like backgrounds, that is, backgrounds tending to different constants at $\pm\infty$, or kink-like backgrounds at higher regularity are classical. We refer to \cite{BRS94,ILS98,Gal05} for the KdV equation with bore-like data and on Zhidkov spaces, and to \cite{Zhi01} for general nonlinearities in $H+H^2(\R)$, under additional conditions on $f$ and on the limits of the background, see the discussion in \cite[Section~1]{Pal23}. 
Palacios \cite{Pal23} obtained a local theory for the gKdV equation around a general bounded background, which is smooth and solves the equation up to a localized error, see \cite[(1.7)]{Pal23}, for nonlinearities given by an entire power series. In the energy space we use \cite{Pal23} in case \ref{W3}(a), and the contraction argument of \cite{KPV93} in case \ref{W3}(b), see Section \ref{ssec:cauchy}.

\subsection{Idea of the proof}

 The proof is based on three localized virial estimates.  We follow the strategy introduced by Kowalczyk, Martel and Mu\~noz for the $\phi^4$ kink \cite{KMM17} and extended in \cite{KMMV21} to scalar field models with general double-well potentials, the virial arguments for KdV-type solitons of \cite{MM01,MM05,Ma06}, see also \cite{CMPS16}, and the weighted estimates for transformed variables of \cite{Mau22,MaMu20} for Boussinesq-type models and of \cite{MaMu25} for the kink of the fourth-order $\phi^4$ model.

\medskip

The first step is to decompose the solution close to the kink. We choose $\rho(t)$ such that
\[
u(t,x)=H(y)+\eps(t,y),\quad y=x+\rho(t),\quad \Jap{\eps(t)}{H'}=0,
\]
and, by Theorem \ref{MT1}, $\|\eps(t)\|_{H^1}+|\rho'(t)|\lesssim \delta$. Then $\eps$ satisfies \eqref{eq:eps}, whose linear part is $\py \LL \eps$. For an adequate weight $\vA$ placed at the scale $A=\delta^{-1}$, we obtain the virial estimate (see Proposition \ref{prop:dtI})
\begin{equation}\label{eq:I_intro}
\frac12\frac{d}{dt}\int \vA \eps^2\leq -\frac12\int \left(3(\py w)^2+\kappa^2w^2\right)+C_1|\rho'|\|w\|_{L^2}+C_1\delta \|w\|_{H^1}^2+C_1\int \sech(\kk y)\eps^2,
\end{equation}
where $w=\zeta_A\eps$ is a localized version of $\eps$ at the scale $A$, and $C_1$ denotes a fixed constant depending only on $W$. This estimate is standard, but it is not enough to conclude, because of the last term and of the term with $\rho'$. They come, respectively, from the lower bound $V\geq \kappa^2-C\sech(\kk y)$ of the potential of $\LL$, and from the term $\rho'H'$ in \eqref{eq:eps}.

\medskip

Then we transform the problem, in the spirit of \cite{Ma06}. The operator $\LL$ factorizes as in \cite{KMMV21}. Since $\LL H'=0$ and $H'>0$, one has
\begin{equation*}
\LL=M^*M,\quad M=\py-a,\quad a=H''/H'.
\end{equation*}
In \cite{KMMV21} the conjugated operator is $MM^*=-\py^2+\mathcal V(H)$, and the sufficient condition is the repulsivity of $\mathcal V$. In our setting, the linearized flow is $\py \LL=\py M^*M$, and by Proposition \ref{prop:free} the main identity is
\begin{equation}\label{eq:free_intro}
M \py M^*=-\py^3+\frac12\left(b_1\py+\py b_1\right),\quad b_1=a^2-2a'=\bW(H)=\mathcal V(H)-a' .
\end{equation}
In other words, $M$ conjugates the flow linearized around the kink to an anti-self-adjoint third-order operator, without second-order term and with variable coefficient $b_1$. For the $\phi^4$ potential $b_1$ is constant, and \eqref{eq:free_intro} is the Airy flow with constant drift, which corresponds to the linearized Miura map.

For $\gar>0$ small, we define the transformed variable $z=\Opg M\eps$, see \eqref{eq:z_cv_v2}. Since $MH'=0$, the term $\rho'H'$ of \eqref{eq:eps} does not contribute to the equation of $z$, and
\[
\pt z=M\py M^*z+\Eg+\mathcal M_\rho+\mathcal N,
\]
where the modulation and nonlinear terms $\mathcal M_\rho$ and $\mathcal N$ are quadratic, see \eqref{eq:z-eq-v2}. If $b_1$ is not constant, $M\py M^*$ and $\Opg$ do not commute, and a commutator term $\Eg$ appears, see \eqref{eq:Eg}.

\medskip

For an adequate weight $\psi_{A,B}=\chi_A^2\vB$, placed at the smaller scale $B=A^{1/2}=\delta^{-1/2}$ and cut off at the scale $A$, we obtain the new virial estimate (see Proposition \ref{prop:dtJ})
\begin{equation}\label{eq:J_intro}
\frac12\frac{d}{dt}\int \psi_{A,B}z^2\leq -\frac12\int \left(3(\py \et)^2+b_1\et^2\right)+C_2\left(\delta^{1/2}+\gar^{1/2}\right)\|\et \|_{H^1}^2+C_2\gar^{-1}\delta^{1/2}\|w\|_{H^1}^2,
\end{equation}
where $\et=\chi_A\zB z$ is a localized version of $z$ at the scale $B$, and $C_2$ is a fixed constant. The operator $\frac12(b_1\py+\py b_1)$ being anti-self-adjoint, the localized term of indefinite sign disappears from the second virial identity (Lemma \ref{lem:der_of_J}), and the positivity of $b_1$ is enough. Indeed, under \eqref{eq:bmin}, the quadratic form in \eqref{eq:J_intro} is bounded below by $\frac{\mu_1}2\|\et\|_{H^1}^2$, with $\mu_1=\min\{3,\bmin\}$, without orthogonality conditions or spectral information, see \eqref{eq:wV_pos}.
Moreover, $\rho'$ does not appear in \eqref{eq:J_intro}, and the terms coming from $\Eg$ contain the factor $\gar$, so that they are absorbed by taking $\gar$ small, depending only on $W$.

\medskip

In order to combine \eqref{eq:I_intro} and \eqref{eq:J_intro}, we need an estimate for the localized term of \eqref{eq:I_intro}. Using the orthogonality condition $\Jap{\eps}{H'}=0$ and a weighted coercivity property of $\LL$, we prove (see Lemma \ref{lem:transfer})
\begin{equation}\label{eq:transfer_intro}
\int \sech(\kk y)\eps^2\leq C_4\left(\|\et \|_{L^2}^2+\gar^2\|\py^2\et \|_{L^2}^2+\delta \|w\|_{H^1}^2\right),
\end{equation}
and the same quantities control $|\rho'|$, see Corollary \ref{cor:mod}. The term $\gar^2\|\py^2\et \|_{L^2}^2$ is not controlled by \eqref{eq:J_intro}. It comes from the fact that $\eps$ is recovered from $M\eps=(1-\gar \py^2)z$, and this requires a third virial estimate for $\py \et$ in $H^1$. We obtain (see Proposition \ref{prop:dtK})
\begin{equation}\label{eq:K_intro}
\begin{aligned}
\frac12\frac{d}{dt}\int \psi_{A,B}(\py z)^2\leq &~{}-\frac12\int \left(3(\py^2\et)^2+b_1(\py \et)^2\right)+C_3\left(\delta^{1/2}+\gar^{1/2}\right)\|\py \et \|_{H^1}^2\\
&~{}+C_3\|\et \|_{H^1}^2+C_3\gar^{-2}\delta^{1/2}\|w\|_{H^1}^2,
\end{aligned}
\end{equation}
with $C_3>0$ fixed.

\medskip

Finally, we consider a functional $\mathcal H$, a well-chosen linear combination of the three functionals above, such that, by \eqref{eq:I_intro}, \eqref{eq:J_intro}, \eqref{eq:transfer_intro} and \eqref{eq:K_intro}, one has
\[
\frac{d}{dt}\mathcal H\leq -\frac{C_2}{2}\gar_0^{-1}B^{-1}\left(\|w\|_{H^1}^2+\gar_0^2\|\py \et \|_{H^1}^2\right)-\frac{\mu_1}{4}\|\et \|_{H^1}^2\quad \mbox{for all }t\geq0.
\]
This estimate gives the integrability in time of $\|w\|_{H^1}^2$ and of $|\rho'|^2$, and then the bounds of \eqref{eq:intro_int} on $\eps$, $\py \eps$ and $\rho'$. The decay of the local $L^2$ norm of $\eps$ follows as in \cite{KMM17,CMPS16}. The convergence in $H^1_{\rm loc}$ is obtained from a localized energy estimate, based on the local smoothing effect of KdV-type flows (Lemma \ref{lem:kato}), which also gives the bound of \eqref{eq:intro_int} on $\py^2\eps$.

\subsection{Notation} We denote by $\Jap{f}{g}=\int_\R fg dy$ the real $L^2$ pairing, and we set $\|\cdot \|_{L^2}=\|\cdot \|_{L^2(\R)}$ and $\|f\|_{H^1}^2=\|f\|_{L^2}^2+\|f'\|_{L^2}^2$. We write $a\lesssim b$ if $a\leq Cb$ with $C$ depending only on $W$ (and on the fixed cut-off $\chi$ below). The constants of the virial and transfer estimates are numbered in order of appearance.

\subsection*{Organization of this paper} In Section \ref{Sec:prelim} we gather the properties of the kink and the spectral theory of $\LL$: the Darboux factorization $\LL=M^*M$, the conjugated flow and the spectral gap. Section \ref{Sec:orbital} contains the expansion of the energy, the modulation lemmas and the local theory, whose proof is given in Appendix \ref{app:cauchy} together with a global existence result. It ends with the proof of Theorem \ref{MT1} and with the bounds \eqref{eq:small} used in the rest of the paper. In Section \ref{Sec:virial} we prove the three virial estimates, the first one on $\eps$ and the other two on the transformed variable $z$. In Section \ref{Sec:proof} we prove the coercivity and transfer estimates, we construct the Lyapunov functional and we conclude the proof of Theorem \ref{MT}. Finally, Section \ref{Sec:appl} is devoted to the applications.

\subsection*{Acknowledgments} Francisco Alegría was partially supported by ANID through FONDECYT Iniciación Grant No. 11251554.

\section{The kink solution and its spectral theory}\label{Sec:prelim}

 In this section we recall some properties of the kink $H$ and of the linearized operator $\LL$. We also introduce the factorization $\LL$, which is the key point on the argument of Theorem \ref{MT}, and it is going to be used on the  transformed problem in Section \ref{Sec:virial}.

\subsection{The kink}\label{ssec:kink}

 We start with the regularity and the decay of the kink, in order to ensure the well definition of the auxiliary functions that are considered in Subsection \ref{ssec:darboux}.

\begin{lem}\label{lem:kink}
Assume \ref{W1}-\ref{W2}, and let $H$ be the kink of Lemma \ref{lem:kink0}, normalized by $H(0)=s_0$. Then $H\in C^5(\R)$, and the function
\be\label{eq:a}
a=\frac{H''}{H'}=(\log H')'=\frac{W'(H)}{\sqrt{2W(H)}}
\ee
is of class $C^3$ and bounded. Moreover, $a(0)=0$,
\be\label{eq:bound_a'}
\lim_{y\to\pm \infty} a(y)= \mp\kappa_{\pm}~{} \mbox{  and }~{} |a'|+|a''|+|a'''|\leq Ce^{-\kappa|y|}.
\ee
\end{lem}
\begin{proof}[Proof of Lemmas \ref{lem:kink0} and \ref{lem:kink}]
Except for the case $k=5$, Lemma \ref{lem:kink0} is \cite[Lemma~1.1]{KMMV21}, stated there with $H\in C^4$ and $1\leq k\leq4$ for $W\in C^3$. The first integral \eqref{eq:bogo} and the rates $\kappa_\pm$ are established in its proof, see \cite[(2.2)-(2.6)]{KMMV21}. Our normalization $H(0)=s_0$ differs from the one in \cite{KMMV21} by a translation. Now, $W\in C^4$, and differentiating three times in \eqref{eq:Hcprofile}, we obntain
\begin{equation*}
H^{(5)}=W^{(4)}(H)(H')^3+3W'''(H)H'H''+W''(H)H''',
\end{equation*}
where each term contains a factor $H^{(j)}$, $1\leq j\leq3$, and then we get $|H^{(5)}|\lesssim e^{-\kappa|y|}$.

\medskip

Now we prove Lemma \ref{lem:kink}. Using \eqref{eq:bogo} and \eqref{eq:Hcprofile}, we obtain that
\[
a=\frac{H''}{H'}=\frac{W'(H)}{\sqrt{2W(H)}}
\]
is a $C^3$ function of $H$ on $(\zeta_-,\zeta_+)$. This function extends continuously to $\zeta_\pm$ with values $\mp \kappa_\pm$, thanks to the Taylor expansion
\begin{equation*}
W(s)=\frac{\kappa_\pm^2}2(s-\zeta_\pm)^2(1+O(s-\zeta_\pm)).
\end{equation*}
Then $a$ is bounded, and
\[
a(0)=\frac{W'(s_0)}{\sqrt{2W(s_0)}}=0.
\]

Next, by definition of $a$ and differentiating \eqref{eq:Hcprofile}, we have $H'''=W''(H)H'$, and then
\begin{equation}\label{eq:a'}
a'=\frac{H'''}{H'}-\left(\frac{H''}{H'}\right)^2=W''(H)-a^2 .
\end{equation}
Differentiating twice more,
\[
a''=W'''(H)H'-2aa',\quad a'''=W^{(4)}(H)(H')^2+W'''(H)H''-2(a')^2-2aa''.
\]
Since $a$ and $W^{(k)}(H)$, $k\leq4$, are bounded, each term of $a''$ and $a'''$ contains a factor $H^{(j)}$, $1\leq j\leq2$, or $a'$. Thus it is enough to prove that $a'$ decays. Near $\zeta_\pm$, both $W''$ and
\[
a^2=\frac{W'(H)^2}{2W(H)}
\]
are $C^1$ functions of $H$ with the same value $\kappa_\pm^2$ at $\zeta_\pm$. Since $|H-\zeta_\pm|\lesssim e^{-\kappa_\pm|y|}$ for $\pm y\geq0$, we get $|a'|\lesssim e^{-\kappa|y|}$, and then $|a^{(j)}|\lesssim e^{-\kappa|y|}$ for $j=1,2,3$.
\end{proof}

\begin{rem}[Travelling kinks and limits at infinity]\label{rem:moving}
{}Equation \eqref{eq:mKdV} is a conservation law for $u$. Consider a travelling wave $u(t,x)=Q(x-\sigma t)$ with $Q(\pm \infty)=a_\pm$, $a_-\neq a_+$, and $Q'$, $Q''$ vanishing at infinity. After integration of \eqref{eq:mKdV} in $x$ one obtains
\begin{equation*}
\sigma=-\frac{W'(a_+)-W'(a_-)}{a_+-a_-},
\end{equation*}
the so-called Rankine-Hugoniot condition \cite[Section~3]{EHS17}, see also the formula for $c$ after \eqref{eq:W_f}. If $a_\pm=\zeta_\pm$, we get $\sigma=0$. Since a perturbation in $H^1$ does not modify the limits of $u$ at infinity, the speed is not a modulation parameter, and only the shift $\rho(t)$ is needed in Theorems \ref{MT1} and \ref{MT}. We also mention that for the mKdV equation, written as $\pt u+\partial_x(u^3)=\partial_x^3u$ after the changes $x\mapsto-x$ and $x\mapsto x+ct$, the kinks are undercompressive travelling waves, since the associated shock of $\pt u+\partial_x(u^3)=0$ has speed $s=c$ and is subsonic on both sides, $s<3u_\pm^2=3c$, see \cite[Section~1]{EHS17}.

\end{rem}

\subsection{Linearization in the moving frame}
 Now we write the equation satisfied by a perturbation of the kink, in a moving frame.
Let $\rho \in C^1$ and let us consider the following decomposition of the solution to \eqref{eq:mKdV} as \begin{equation}\label{H+eps}
u(t,x) = H (y) + \eps(t,y), \quad y=x+\rho(t),
\end{equation}
so that $\eps(t,y)=u(t,y-\rho(t))-H(y)$. Replacing \eqref{H+eps} into \eqref{eq:mKdV} and using \eqref{eq:Hcprofile}, we obtain that $\eps$ satisfies
\begin{equation}\label{eq:eps}
\pt \eps - \py \LL \eps + \rho' \py (H + \eps)  -\py \Rf[\eps] = 0,
\end{equation}
where the linearized operator and the nonlinearity are given by
\begin{equation}\label{eq:NL}
\ba\LL=-\py^2+V, &\quad V=W''(H),  \\ \Rf[\eps]=W'(H+\eps)&-W'(H)-W''(H)\eps,
\ea\end{equation}
Using that $W\in C^4$ and that $|H|+|\eps|$ is bounded, we get
\be\label{Rf}
|\Rf[\eps]|\lesssim \eps^2,\quad |\py \Rf[\eps]|\lesssim|\eps||\py \eps|+\eps^2|H'|.
\ee

The operator $\LL$ is a Schr\"odinger operator with a bounded potential converging exponentially to $\kappa_\pm^2>0$ at $\pm \infty$.

\subsection{Spectral properties of \texorpdfstring{$\LL$}{L}}
 We recall the spectral properties of $\LL$. They are standard, see \cite[Lemma~2.6]{KMMV21} and the reference therein.

\begin{lem}\label{lem:L-properties}
The operator $\LL$ defined in \eqref{eq:NL} is self-adjoint on $L^2(\R)$ with domain $H^2(\R)$, and the following holds:
\begin{enumerate}[label=$(\roman*)$]
\item its essential spectrum is $[\kappa^2,\infty)$, $\kappa=\min \{\kappa_-,\kappa_+\}$;
\item $\LL \geq0$ and $\ker \LL = \mathrm{span}\{H'\}$;
\item $0$ is the lowest eigenvalue of $\LL$, it is simple and isolated, that is,
\begin{equation*}
\lambda_1=\inf \left(\sigma(\LL)\setminus \{0\}\right)>0.
\end{equation*}
\end{enumerate}
\end{lem}
\begin{proof}
The proof is standard. Differentiating \eqref{eq:Hcprofile} we obtain $\LL H'=0$, and $H'>0$ belongs to $L^2$. By Sturm-Liouville theory, a positive eigenfunction is the ground state, so that $0$ is the lowest eigenvalue, it is simple, and $\LL \geq0$.

By Lemma \ref{lem:kink0} and the mean value theorem,
\be \label{eq:V-kappa}
|V(y)-\kappa_\pm^2|=|W''(H(y))-W''(\zeta_\pm)|\leq \max_{[\zeta_-,\zeta_+]}|W'''|\,|H(y)-\zeta_\pm|\leq Ce^{-\kappa_\pm|y|},\quad \pm y\geq0 .
\ee
In particular $V\to\kappa_\pm^2$ as $y\to\pm\infty$, and by Weyl's theorem, see \cite[Lemma~2.6]{KMMV21}, the essential spectrum of $\LL$ is
\be[\kappa^2,\infty), \mbox{ where }\kappa^2=\min \{\kappa_-^2,\kappa_+^2\}
\ee
Then $0$ is isolated and $\lambda_1>0$. We shall not need the explicit value of $\lambda_1$.
\end{proof}

\subsection{The Darboux factorization}\label{ssec:darboux}
 Since $\LL H'=0$ and $H'>0$, there exists a factorization of the operator $\LL$. In this subsection we prove this factorization and we compute the conjugated flow $M\py M^*$. Its coefficient is $b_1=\bW(H)$, and this is the place where the condition \eqref{eq:bmin} enters.

\begin{lem}\label{lem:facto}
Let us consider the following operators
\begin{equation}\label{eq:Mdef}
M=\py-a,\quad M^*=-\py-a ,\mbox{ where } a=\frac{H''}{H'} \end{equation}
Then
\begin{equation}\label{eq:LMM}
\ba
\LL=&M^*M,
\\ \widetilde \LL=MM^*=-\py^2+\V, & \quad \V=a^2-a'=V-2a',
\ea
\end{equation}
where $\LL$ and $V$ are given in \eqref{eq:NL}, and
\begin{equation}\label{eq:kerM}
\ker M=\mathrm{span}\{H'\},\quad \ker M^*\cap L^2(\R)=\{0\}.
\end{equation}
Moreover, for any $g\in C^1(\R)$ one has
\begin{equation}\label{eq:bogo_diff}
M\left(H' g\right)=H' g' .
\end{equation}
\end{lem}
\begin{proof}
We have
\[
M^*Mg=-g''+(a'+a^2)g,\quad MM^*g=-g''+(a^2-a')g.
\]
Recall that $\LL H'=0$, so that $H'''/H'=V$. On the other hand, recalling
\begin{equation}a'+a^2=\bigg(\frac{H''}{H'}\bigg)'+\bigg(\frac{H''}{H'}\bigg)^2=H'''/H'=V,
\end{equation}
 we get $M^*M=\LL$. In the other side,  one has
\[
MM^*=-\py^2+a^2-a'=-\py^2+V-2a'.
\]
From $MH'=0$ we get $M(H'g)=H'g'$, and by \eqref{eq:bogo},
\begin{equation*}
a^2-a'=2a^2-V=\frac{W'(H)^2}{W(H)}-W''(H)=\V(H).
\end{equation*}

Finally, the equation $Mg=0$ is equivalent to $g'/g=(\log g)' =(\log H')'$. Similarly, $M^*g=0$ is equivalent to $(\log g)' = -(\log H')'$, along with the fact that $H'$ decrease like $e^{-\kappa_\pm|y|}$ as $y\to \pm \infty$, then $g$ is not in $L^2$.

\end{proof}

The following identity is the main ingredient of this paper.

\begin{prop}\label{prop:free}
Let us consider $M$ and $M^*$ as in \eqref{eq:Mdef}, set
\begin{equation}\label{eq:b1def}
b_1=a^2-2a'=3a^2-2V= \V-a' .
\end{equation}
Then, the operator $\mathcal A$, defined by
\begin{equation}\label{eq:AA}
\mathcal A=M\py M^*=-\py^3+\frac12\left(b_1\py+\py b_1\right),
\end{equation}
 is anti-self-adjoint on $L^2(\R)$, with domain $H^3(\R)$.
Along the kink,
\begin{equation}\label{eq:b1H}
b_1(y)=\bW \left(H(y)\right)=\frac{3 W'(H)^2}{2 W(H)}-2W''(H),\quad \lim_{y\to \pm \infty}b_1(y)=\kappa_\pm^2.
\end{equation}
Furthermore, $b_1\in C^2(\R)$ is bounded, and
\begin{equation*}
|b_1'|+|b_1''|\leq Ce^{-\kappa|y|}=Ce^{-2\kk|y|}.
\end{equation*}
Under \eqref{eq:bmin}, we have
\begin{equation}\label{eq:b1pos}
b_1(y)\ \geq \ \bmin \ >\ 0\quad \mbox{for all }y\in \R .
\end{equation}
\end{prop}
\begin{proof}
Let $g\in C^3$. We expand
\[
M\py M^*g=(\py-a)\left(-g''-a'g-ag'\right).
\]
The terms $\mp ag''$ cancel out, and we get
\begin{equation*}
M\py M^*g=-g'''+(a^2-2a')g'+(aa'-a'')g .
\end{equation*}
Notice that
\[
aa'-a''=\frac12(a^2-2a')'=\frac12b_1'.
\]
 This proves \eqref{eq:AA}. Since $\py^*=-\py$, we have $\Jap{\mathcal Af}{g}=-\Jap{f}{\mathcal Ag}$ for $f,g\in H^3(\R)$. Moreover, $-\py^3$ is anti-self-adjoint with domain $H^3(\R)$, and, since $b_1$ and $b_1'$ are bounded by Lemma \ref{lem:kink}, $\frac12(b_1\py+\py b_1)$ is $\py^3$-bounded with relative bound $0$. By the Kato-Rellich theorem applied to $i\mathcal A$, $\mathcal A$ is anti-self-adjoint on $L^2(\R)$ with domain $H^3(\R)$.
The different expressions in \eqref{eq:b1def} follow from \eqref{eq:a'}. Concerning \eqref{eq:b1H}, from \eqref{eq:bogo} and \eqref{eq:Hcprofile} we have
\begin{equation*}
a^2=\bigg(\frac{H''}{H'}\bigg)^2=\frac{W'(H)^2}{2W(H)}, \mbox{ and } V=W''(H).
\end{equation*}

By Lemma \ref{lem:kink}, $a^2\to\kappa_\pm^2$ as $y\to\pm\infty$, and $V=W''(H)\to\kappa_\pm^2$. Then $b_1=3a^2-2V\to\kappa_\pm^2$. Moreover,
\[
b_1'=2aa'-2a'',\quad b_1''=2(a')^2+2aa''-2a''',
\]
so that, by Lemma \ref{lem:kink}, $b_1\in C^2(\R)$ is bounded and $|b_1'|+|b_1''|\leq Ce^{-\kappa|y|}$. Finally, \eqref{eq:b1pos} is \eqref{eq:bmin}, since $H(y)\in(\zeta_-,\zeta_+)$. This ends the proof of Proposition \ref{prop:free}.
\end{proof}

\begin{rem}\label{rem:cubic}
Let us consider the defocusing mKdV equation, which corresponds to  $W(s)=\frac14(s^2-c)^2$. In this case, we have that the kink is $H(y)=\sqrt c\tanh(\kk y)$, and
\[
a=-\sqrt2H, \qquad M=\py+\sqrt2H, \qquad \LL=M^*M=-\py^2+2c-3c\sech^2(\kk y).
\]
Furthermore, the Miura map
\[
\mathfrak m(u)=u^2+\sqrt2\,\py u
\]
sends solutions of \eqref{eq:mKdV} to solutions of
\[
\pt w+\py^3w-3w\py w+c\py w=0
\]
and maps the kink to the constant state, $\mathfrak m(H)\equiv c$. More precisely,
\[
\mathfrak m(H+\eps)=c+\sqrt2\,M\eps+\eps^2,
\]
so that, up to the factor $\sqrt2$, $M$ is the linearization of the Miura map at the kink. Up to normalization, the map used by Merle and Vega is $\mathfrak m(-u)=u^2-\sqrt2\,\py u$, which sends the kink to a soliton, and its linearization at the kink is $\sqrt2M^*$, see \cite[(2.2) and (2.7)]{MV03}. The operator introduced in \eqref{eq:AA} now has the form\[
\mathcal A_c=-\py^3+2c\py ,
\]
 with $b_1=a^2-2a'=2H^2+2\sqrt2H'=2\mathfrak m(H)=2c$.

For a general potential no Miura map is available, but $M=\py-H''/H'$ is still defined, since $H'>0$. The coefficient $b_1=\bW(H)$ is then no longer constant, which later produces new complications, see Subsection \ref{Sec:second}. In the general setting, the condition $b_1>0$ takes the place of the positivity of the constant $2c$.
\end{rem}

\begin{lem}\label{lem:bW}
Assume \ref{W1}-\ref{W2} and set $g=\sqrt W$ on $(\zeta_-,\zeta_+)$, so that $g\in C^4(\zeta_-,\zeta_+)$ and $g>0$. Then:
\begin{enumerate}[label=$(\roman*)$]
\item $\bW=2(g')^2-4g g''$ on $(\zeta_-,\zeta_+)$, and $\bW$ extends continuously to $[\zeta_-,\zeta_+]$, with
\[
\bW(\zeta_\pm)=W''(\zeta_\pm)=\kappa_\pm^2;
\]
\item $\bW'=-4 g g'''$ on $(\zeta_-,\zeta_+)$;
\item $\bW$ is constant on $(\zeta_-,\zeta_+)$ if and only if $g$ is a quadratic polynomial there, i.e. $W(s)=\alpha^2(s-\zeta_-)^2(\zeta_+-s)^2$ on $[\zeta_-,\zeta_+]$ for some $\alpha>0$. In that case, $\bW \equiv2\alpha^2(\zeta_+-\zeta_-)^2$;
\item if \eqref{eq:monot} holds for some $\zeta_0\in[\zeta_-,\zeta_+]$, then $\bW$ is nondecreasing on $(\zeta_-,\zeta_0]$ and nonincreasing on $[\zeta_0,\zeta_+)$, and
\begin{equation*}
\inf_{(\zeta_-,\zeta_+)}\bW=\min \{\kappa_-^2,\kappa_+^2\}=\kappa^2{;}
\end{equation*}
\item if there exists $\zeta_0\in(\zeta_-,\zeta_+)$ such that $(s-\zeta_0)g'''(s)\leq0$ for all $s\in(\zeta_-,\zeta_+)$, then $\bW$ is nonincreasing on $(\zeta_-,\zeta_0]$ and nondecreasing on $[\zeta_0,\zeta_+)$, and
\begin{equation*}
{\inf_{(\zeta_-,\zeta_+)}\bW=\bW(\zeta_0).}
\end{equation*}
\end{enumerate}
\end{lem}
\begin{proof}
Let us prove $(i)$. Using $W=g^2$, we have $W'=2gg'$ and $W''=2(g')^2+2gg''$, so that
\[
\frac{3(W')^2}{2W}=6(g')^2,\quad \bW=6(g')^2-4(g')^2-4gg''.
\]
Near $\zeta_+$, Taylor's formula with integral remainder implies $W(s)=(s-\zeta_+)^2h(s)$, with
\begin{equation*}
h(s)=\int_0^1(1-\tau)W''(\zeta_++\tau(s-\zeta_+)) d\tau \in C^2,\quad h(\zeta_+)=\frac12\kappa_+^2>0.
\end{equation*}
Then $g=(\zeta_+-s)\sqrt h$ is of class $C^2$ up to $\zeta_+$, $g\to0$, $(g')^2\to h(\zeta_+)$ and $gg''\to0$. We conclude that $\bW \to2h(\zeta_+)=\kappa_+^2$. The proof at $\zeta_-$ is the same.

\medskip

\noindent For $(ii)$, differentiating $(i)$ we get
\[
\bW'=4g'g''-4g'g''-4gg'''=-4gg'''.
\]

\medskip

\noindent Next, we prove $(iii)$. Now, $g>0$ on $(\zeta_-,\zeta_+)$, and then $(ii)$ shows that $\bW$ is constant if and only if $g'''\equiv0$. Then $g$ is a quadratic polynomial. Since $g$ vanishes at $\zeta_\pm$ and is positive in between, we get $g=\alpha(s-\zeta_-)(\zeta_+-s)$ with $\alpha>0$. Writing $s=m+x$, with
\begin{equation*}
m=\frac{\zeta_-+\zeta_+}2,\quad \ell=\frac{\zeta_+-\zeta_-}2,
\end{equation*}
we obtain
\[
2(g')^2-4gg''=8\alpha^2x^2+8\alpha^2(\ell^2-x^2)=8\alpha^2\ell^2.
\]

\medskip

\noindent Next, we prove $(iv)$. By $(ii)$, we get
\begin{equation*}
(s-\zeta_0)\bW'(s)=-4g(s) (s-\zeta_0)g'''(s)\leq0.
\end{equation*}
This proves the monotonicity. Then the infimum of $\bW$ is attained at the endpoints, where $\bW=\kappa_\pm^2$ by $(i)$.

\medskip

\noindent Finally, under the assumption of $(v)$, we get from $(ii)$ that $(s-\zeta_0)\bW'(s)=-4g(s)(s-\zeta_0)g'''(s)\geq0$. Then $\bW$ is nonincreasing on $(\zeta_-,\zeta_0]$ and nondecreasing on $[\zeta_0,\zeta_+)$, and its infimum is $\bW(\zeta_0)$.
\end{proof}

We can now prove Corollary \ref{cor:monot}.

\begin{proof}[Proof of Corollary \ref{cor:monot}]
By Lemma \ref{lem:bW}$(iv)$, condition \eqref{eq:monot} implies
\[
\bmin=\inf_{(\zeta_-,\zeta_+)}\bW=\min \{W''(\zeta_-),W''(\zeta_+)\}=\kappa^2>0 .
\]
The proof concludes applying Theorem \ref{MT}.
\end{proof}

\begin{rem}\label{rem:concave}
Let $h=W^{1/4}$ on $(\zeta_-,\zeta_+)$, so that $\sqrt W=h^2$. Then Lemma \ref{lem:bW}$(i)$ gives
\begin{equation}\label{eq:bW_h}
\bW=8h^2(h')^2-4h^2\left(2(h')^2+2hh''\right)=-8h^3h'' .
\end{equation}
Since $\bW$ is continuous on $[\zeta_-,\zeta_+]$ and positive at $\zeta_\pm$, condition \eqref{eq:bmin} holds if and only if $(W^{1/4})''<0$ on $(\zeta_-,\zeta_+)$. In particular, under \eqref{eq:bmin}, $W^{1/4}$ is strictly concave on $[\zeta_-,\zeta_+]$.
\end{rem}

\begin{lem}\label{lem:gap_M}
If $f\in H^1(\R)$ and $\Jap{f}{H'}=0$, then
\begin{equation}\label{eq:gap}
\Jap{\LL f}{f}=\|Mf\|_{L^2}^2\geq \lambda_1\|f\|_{L^2}^2 ,
\end{equation}
and consequently
\begin{equation}\label{eq:coer_glob}
\Jap{\LL f}{f}=\|Mf\|_{L^2}^2 \geq {\mu_0} \|f\|_{H^1}^2,\quad {\mu_0}=\frac{\lambda_1}{1+\lambda_1+\|V\|_{L^\infty}}{.}
\end{equation}
\end{lem}
\begin{proof}
Recall that the identity $\Jap{\LL f}{f}=\|Mf\|_{L^2}^2$ is \eqref{eq:LMM}. By Lemma \ref{lem:L-properties}, we have $\sigma(\LL)\cap(0,\lambda_1)=\varnothing$, and the spectral theorem on $\{H'\}^\perp$ implies \eqref{eq:gap}. Note that
\[
\Jap{\LL f}{f}\geq \|f'\|_{L^2}^2-\|V\|_{L^\infty}\|f\|_{L^2}^2.
\]
We write
\begin{equation*}
\Jap{\LL f}{f}=\theta \Jap{\LL f}{f}+(1-\theta)\Jap{\LL f}{f},\quad \theta=\frac{\lambda_1}{1+\lambda_1+\|V\|_{L^\infty}}\in(0,1).
\end{equation*}
Using \eqref{eq:gap} for the second summand, we obtain
\[
\begin{aligned}
\Jap{\LL f}{f}\geq&~{}\theta \|f'\|_{L^2}^2+\left(\lambda_1-\theta(\lambda_1+\|V\|_{L^\infty})\right)\|f\|_{L^2}^2\\
=&~{}\theta \|f\|_{H^1}^2.
\end{aligned}
\]
This proves \eqref{eq:coer_glob}.
\end{proof}

\section{Orbital stability}\label{Sec:orbital}
In this section we prove Theorem \ref{MT1}. The proof uses the conservation of the energy, the coercivity of $\LL$ under the orthogonality condition $\Jap{\eps}{H'}=0$, and the modulation of the translation parameter.

\subsection{Expansion of the energy}
We first expand the energy around the kink. The quadratic term is given by $\LL$, and the remainder is cubic in $H^1$.

\begin{lem}\label{lem:energy}
Let $v\in H^1(\R)$ with $\|v\|_{L^\infty}\leq1$. Then the following holds:
\begin{enumerate}[label=$(\roman*)$]
\item One has
\begin{equation*}
E[H]=\int_\R(H')^2 dy<\infty;
\end{equation*}
\item (Energy expansion) One has
\[
\begin{aligned}
E[H + v] =&~{} E[H] + \frac{1}{2}\Jap{\LL v}{v} + N_E[v],
\\
N_E[v] =&~{} \int_{\R}\left(W(H+v)-W(H)-W'(H)v-\frac12W''(H)v^2\right) dy ,
\end{aligned}
\]
with $\LL$ as in \eqref{eq:NL}. In addition, with $R=\max \{|\zeta_-|,|\zeta_+|\}+1$, one has
\begin{equation*}
|N_E[v]|
\lesssim \|v\|_{H^1}^3.
\end{equation*}
\end{enumerate}
\end{lem}
\begin{proof}
We first prove $(i)$. Recalling \eqref{eq:bogo}, we have $W(H)=\frac12(H')^2$, so that $E[H]=\int(H')^2$.

\medskip

\noindent
\noindent Now we prove $(ii)$. By definition of the energy,
\[
E[H+v]=\frac12\int(H'+\py v)^2+\int W(H+v).
\]
Expanding the square, integrating by parts in the cross term, and adding and subtracting $\int\big(W(H)+W'(H)v+\frac12W''(H)v^2\big)$, we have
\[\ba
E[H+v]
=&~{}\int\Big(\frac12(H')^2+W(H)\Big)
+\int (-H''+W'(H))v+\frac12\int ((\py v)^2+W''(H)v^2)
 \\&+\int \big( W(H+v)-W(H)-W'(H)v-\frac12W''(H)v^2\big)
 =: E_1+E_2+E_3+N_E [v],
\ea
\]
and $E_1=E[H]$. By \eqref{eq:Hcprofile}, $E_2=0$, and $E_3=\frac12\Jap{\LL v}{v}$.
Finally, by Taylor's formula, for each $y$ there exists $\xi$ between $H$ and $H+v$ such that the integrand of $N_E[v]$ is $\frac16W'''(\xi)v^3$. Since $|H|<\max\{|\zeta_-|,|\zeta_+|\}$ and $\|v\|_{L^\infty}\leq1$, we have $|\xi|\leq R$, and then
\[
|N_E[v]|\leq \frac16\sup_{|s|\leq R}|W'''(s)|\int|v|^3\lesssim \|v\|_{H^1}^3.
\]
This concludes the proof.
\end{proof}

\subsection{Modulation}\label{ssec:modulation}
The coercivity of $\LL$ requires the orthogonality condition $\Jap{\eps}{H'}=0$, see \eqref{eq:coer_glob}. As usual, we obtain it by choosing the translation parameter, first for a fixed function and then along the flow.

\begin{lem}\label{lem:mod}
There exist $C,\delta_*>0$ such that for any $\delta\in(0,\delta_*)$ the following holds. Let $u\in C([T_1,T_2];\Hc)$ be a solution of \eqref{eq:mKdV} such that
\begin{equation}\label{expectation}
\sup_{t\in [T_1,T_2]}\ \inf_{\rho_0\in \R}\ \| u(t,\cdot-\rho_0)-H\|_{H^1}\leq \delta .
\end{equation}
Then there exists a unique function $\rho:[T_1,T_2]\to\R$ of class $C^1$ such that one has the decomposition
\begin{equation}\label{eq:decomp}
u(t,y-\rho(t))=H(y)+\eps(t,y),
\end{equation}
and the following hold:
\begin{enumerate}[label=$(\roman*)$]
\item \emph{Smallness.} $\|\eps(t)\|_{H^1}\leq C\delta$.
\item \emph{Orthogonality.} One has
\begin{equation}\label{eq:orto}
\Jap{\eps(t)}{H'}=0.
\end{equation}
\item \emph{Estimate on the modulation parameter.}
\begin{equation}\label{eq:c'}
|\rho'(t)| \leq C\left(\int \sech(\kk y)\, \eps^2(t,y)\, dy\right)^{1/2}\leq C\delta .
\end{equation}
\end{enumerate}
\end{lem}

\begin{proof}
For a fixed time, the construction of the modulation parameter is standard. Let $u\in\Hc$ and $\rho_0\in\R$ be such that $\|u(\cdot-\rho_0)-H\|_{H^1}\leq\delta$, and set
\[
F(\rho)=\Jap{u(\cdot-\rho)-H}{H'} .
\]
Since $F(\rho_0)=O(\delta)$ and $F'(\rho)=-\|H'\|_{L^2}^2+O(\delta)$ for $|\rho-\rho_0|\leq C\delta$, with $C$ chosen large and then $\delta_*$ small, there exists a unique $\rho$ with $|\rho-\rho_0|\leq C\delta$ and $F(\rho)=0$, and then $\|u(\cdot-\rho)-H\|_{H^1}\leq C\delta$. Moreover, $F$ has no other zero on $\R$. Indeed, uniformly in $\sigma\in\R$,
\[
F(\rho_0+\sigma)=\Jap{H(\cdot-\sigma)-H}{H'}+O(\delta).
\]
Since $H'>0$, the first term is decreasing in $\sigma$, and its absolute value at $\sigma=\pm C\delta$ is at least $\frac12\|H'\|_{L^2}^2C\delta$. Thus $F$ has no zero with $|\rho-\rho_0|>C\delta$. In particular, $\rho$ does not depend on the choice of $\rho_0$. If $\tilde u\in\Hc$ also satisfies $\|\tilde u(\cdot-\rho_0)-H\|_{H^1}\leq\delta$, then $F$ changes by at most $\|\tilde u-u\|_{L^2}\|H'\|_{L^2}$ when $u$ is replaced by $\tilde u$. Since $F'\leq-\frac12\|H'\|_{L^2}^2$ for $|\rho-\rho_0|\leq C\delta$, the corresponding parameter satisfies $|\tilde\rho-\rho|\lesssim\|\tilde u-u\|_{L^2}$.

\medskip
Now we follow the parameter in time. Taking the time derivative of \eqref{eq:orto}, and using \eqref{eq:eps}, the self-adjointness of $\LL$ and $\LL H''=-V'H'$, we get
\begin{equation}\label{eq:rho_ode}
\rho'\left(\|H'\|_{L^2}^2-\Jap{\eps}{H''}\right)=\Jap{\eps}{V'H'}-\Jap{\Rf[\eps]}{H''},
\end{equation}
where $\eps(t,y)=u(t,y-\rho(t))-H(y)$, and all the derivatives fall on $H'$. This computation is justified, since $u-H\in C^1([T_1,T_2];H^{-2})$ by \eqref{eq:mKdV}, and $H',H''\in H^2$ by Lemma \ref{lem:kink0}. As long as $\|\eps\|_{H^1}\leq 2C\delta$, we have
\begin{equation}\label{eq:rho_ode_low}
\|H'\|_{L^2}^2-\Jap{\eps}{H''}\geq\frac12\|H'\|_{L^2}^2 .
\end{equation}
Then, since $u\in C([T_1,T_2];\Hc)$, \eqref{eq:rho_ode} is a first-order differential equation for $\rho$, with right-hand side continuous in $t$ and Lipschitz in $\rho$.

Let $\rho(T_1)$ be given by the fixed-time construction applied to $u(T_1)$. By the Cauchy-Lipschitz theorem, \eqref{eq:rho_ode} has a unique solution $\rho$ of class $C^1$. By the same computation, $\Jap{\eps}{H'}$ is constant on its interval of existence, so that \eqref{eq:orto} holds there, as in \cite[Lemma~2.11]{KMMV21}. By \eqref{expectation}, this construction applies to $u(t)$ at each time, and, since $F$ has only one zero, $\rho(t)$ coincides with the parameter it gives. Thus $\|\eps(t)\|_{H^1}\leq C\delta<2C\delta$, and the solution is defined on $[T_1,T_2]$. This proves $(i)$, $(ii)$ and the uniqueness of $\rho$.

\medskip
It remains to prove $(iii)$. By \eqref{eq:rho_ode} and \eqref{eq:rho_ode_low},
\[
|\rho'|\leq\frac{2}{\|H'\|_{L^2}^2}\left(\big|\Jap{\eps}{V'H'}\big|+\big|\Jap{\Rf[\eps]}{H''}\big|\right).
\]
Since $|V'H'|+|H''|\lesssim e^{-2\kk|y|}$ by Lemma \ref{lem:kink0}, $|\Rf[\eps]|\lesssim\eps^2$ by \eqref{Rf} and $\|\eps\|_{L^\infty}\lesssim\delta$, we obtain the first inequality in \eqref{eq:c'} by the Cauchy-Schwarz inequality. The second one follows from $\|\eps\|_{L^2}\lesssim\delta$.
\end{proof}

\subsection{Local well-posedness}\label{ssec:cauchy}
The energy and virial arguments of this paper rely on the following local theory. Its proof is standard, and it is given in Appendix \ref{app:cauchy}.

\begin{prop}\label{prop:LWP}
Assume \ref{W1}-\ref{W3}. For any $u_0\in \Hc$ there exist $T=T(\|u_0-H\|_{H^1})>0$, nonincreasing in $\|u_0-H\|_{H^1}$, and a solution $u\in C([0,T];\Hc)$ of \eqref{eq:mKdV} with $u(0)=u_0$, unique in the class given at the end of this statement. Moreover, the following holds:
\begin{enumerate}[label=$(\roman*)$]
\item (blow-up alternative) if $T_{\max}<\infty$, where $[0,T_{\max})$ is the maximal interval of existence of $u$, then $\lim_{t\uparrow T_{\max}}\|u(t)-H\|_{H^1}=+\infty$;
\item (continuity of the flow) for any $M>0$, the map $u_0-H\mapsto u(\cdot)-H$ is continuous from $\{\|u_0-H\|_{H^1}\leq M\}$ into $C([0,T(M)];H^1(\R))$. Moreover, if $t<T_{\max}$, $u_{0,n}\in \Hc$ and $u_{0,n}-u_0\to 0$ in $H^1(\R)$, then for $n$ large the solution $u_n$ with $u_n(0)=u_{0,n}$ is defined on $[0,t]$, and $u_n-u\to 0$ in $C([0,t];H^1(\R))$;
\item (persistence of regularity) if $u_0\in H+H^2(\R)$, then $u\in C([0,T_{\max});H+H^2(\R))$;
\item (conservation of energy) $E[u(t)]=E[u_0]$ for all $t\in[0,T_{\max})$;
\item (time reversal) the same results hold backward in time.
\end{enumerate}
In case \ref{W3}(a), uniqueness holds unconditionally in $L^\infty((0,T);\Hc)$. In case \ref{W3}(b), it holds in the class of the solutions $u\in C([0,T];\Hc)$ such that $w(t,z)=(u-H)(t,z-\kappa_+^2t)$ satisfies
\begin{equation}\label{eq:class_b}
\partial_zw\in L^4_TL^\infty_z,\quad \partial_z^2w\in L^\infty_zL^2_T,\quad w\in L^2_zL^\infty_T,
\end{equation}
where $L^q_TL^p_z=L^q((0,T);L^p(\R))$ and $L^p_zL^q_T=L^p(\R;L^q(0,T))$.
\end{prop}

By \eqref{eq:eps} with $\rho\equiv0$, the perturbation $v=u-H$ solves an equation whose linear part contains the term $-\partial_x(W''(H)v)$, and $W''(H)\to\kappa_\pm^2$ as $x\to\pm\infty$. The drift terms $\kappa_\pm^2\partial_xv$ are not localized, and the contraction argument of \cite{KPV93} does not apply directly, since the coefficient of $\partial_xv$ is not integrable, as observed in \cite[Section~1]{Pal23}. In case \ref{W3}(b), we have $\kappa_-=\kappa_+$, and one Galilean change of frame removes both drifts, the remaining coefficient $W''(H)-\kappa_+^2$ being exponentially localized, so that this argument applies. If $\kappa_-\neq\kappa_+$, this is no longer possible, and we use instead the local theory of Palacios, which requires a nonlinearity given by an entire power series. This is the origin of \ref{W3}(a).

\medskip

Both cases of \ref{W3} are used in Section \ref{Sec:appl}, since the power potentials $W_{p,c}$ with $p\geq3$ not an odd integer satisfy \ref{W3}(b) but not \ref{W3}(a), and the $\phi^6$ potential satisfies \ref{W3}(a) but not \ref{W3}(b). For a potential satisfying \ref{W1}-\ref{W2} and \eqref{eq:bmin} for which both fail, the missing ingredient is the local theory in $\Hc$. Indeed, the local theory in $H+H^2(\R)$ of Appendix \ref{app:cauchy}, see also \cite[Theorem~III.2.1]{Zhi01}, only uses \ref{W1}-\ref{W2}, so that it allows $\kappa_-\neq\kappa_+$. Its solutions coincide with any distributional solution in $L^\infty_tH^1$ with the same data. Then local well-posedness in $\Hc$, with distributional solutions, existence times bounded below on bounded sets and continuous dependence on the data, would imply the other two properties listed in Subsection \ref{ssec:main}. We believe that \ref{W3} can be removed in this way, but we do not study this question here.

\subsection{Proof of \texorpdfstring{Theorem \ref{MT1}}{the orbital stability theorem}}\label{ssec:orbital}
We now prove Theorem \ref{MT1} by a bootstrap argument, based on Lemma \ref{lem:energy}, the coercivity \eqref{eq:coer_glob} and Lemma \ref{lem:mod}.

Let $T_{\max}\in(0,+\infty]$ be the maximal time of existence of $u$ in $\Hc$ given by Proposition \ref{prop:LWP}, so that either $T_{\max}=+\infty$, or
\[
\lim_{t\uparrow T_{\max}}\|u(t)-H\|_{H^1}=+\infty.
\]
We shall obtain global existence from the bootstrap argument below.

Let $C_0\geq 2$ be a constant to be fixed, and let $\delta_*$ be as in Lemma \ref{lem:mod}. Let
\begin{equation*}
T^*=\sup \left \{T\in(0,T_{\max}):\ \inf_{\rho_0}\|u(t,\cdot-\rho_0)-H\|_{H^1}\leq C_0\delta \ \mbox{ for all } t\in[0,T]\right \}.
\end{equation*}
Recall that $\|u_0-H\|_{H^1}<\delta$. By continuity of the flow, we have $T^*>0$ if $C_0\delta<\delta_*$. On $[0,T^*)$, by Lemma \ref{lem:mod} we have $\rho(t)$ and $\eps(t)$ with $\Jap{\eps}{H'}=0$ and $\|\eps(t)\|_{H^1}\leq CC_0\delta$. The energy $E$ is invariant under translations and conserved. Applying Lemma \ref{lem:energy}$(ii)$ at time $t$ and at time $0$ with $v_0=u_0-H$, where no orthogonality is needed, we get
\[
\begin{aligned}
\frac12\Jap{\LL \eps(t)}{\eps(t)}+N_E[\eps(t)]=&~{}E[u(t)]-E[H]=E[u_0]-E[H]\\
=&~{}\frac12\Jap{\LL v_0}{v_0}+N_E[v_0]\leq C\delta^2 ,
\end{aligned}
\]
where we used $|N_E[v]|\lesssim \|v\|_{H^1}^3$ for $\|v\|_{H^1}\leq1$, and
\begin{equation*}
|\Jap{\LL v}{v}|\leq(1+\|V\|_{L^\infty})\|v\|_{H^1}^2.
\end{equation*}
From the coercivity \eqref{eq:coer_glob} and Lemma \ref{lem:energy}$(ii)$ we obtain
\[
\begin{aligned}
\frac{{\mu_0}}2\|\eps(t)\|_{H^1}^2\leq&~{}C\delta^2+C\|\eps(t)\|_{H^1}^3\\
\leq&~{}C\delta^2+C (CC_0\delta) \|\eps(t)\|_{H^1}^2 .
\end{aligned}
\]
We choose first $C_0^2\geq 8C/{\mu_0}$, and then $\delta_0$ small such that $C\cdot CC_0\delta_0\leq {\mu_0}/4$ and $C_0\delta_0<\delta_*$. In this way, on $[0,T^*)$ we have
\begin{equation*}
\|\eps(t)\|_{H^1}^2\leq \frac{4C}{{\mu_0}}\delta^2\leq \frac{C_0^2}2\delta^2,
\end{equation*}
and then $\|\eps(t)\|_{H^1}\leq \frac{C_0}{\sqrt2}\delta$. Since
\[
\inf_{\rho_0}\|u(t,\cdot-\rho_0)-H\|_{H^1}\leq \|\eps(t)\|_{H^1},
\]
by continuity in time we get a contradiction with the definition of $T^*$, unless $T^*=T_{\max}$. On the other hand,
\begin{equation*}
\|u(t)-H\|_{H^1}\leq \|\eps(t)\|_{H^1}+\|H(\cdot+\rho(t))-H\|_{H^1},
\end{equation*}
where the right-hand side stays bounded on bounded subintervals of $[0,T^*)$. Indeed, $|\rho(t)|\leq|\rho(0)|+C_0\delta t$ by \eqref{eq:c'}, and $\|H(\cdot+\sigma)-H\|_{H^1}\lesssim1+|\sigma|$, because $\|H'\|_{L^1}=\zeta_+-\zeta_-$ and
\[
\|H(\cdot+\sigma)-H\|_{L^2}^2\leq|\sigma| \|H'\|_{L^1}\|H(\cdot+\sigma)-H\|_{L^\infty}\leq(\zeta_+-\zeta_-)^2|\sigma|.
\]
If $T_{\max}<\infty$, then $T^*=T_{\max}<\infty$ and $\|u(t)-H\|_{H^1}$ remains bounded as $t\uparrow T_{\max}$, a contradiction with the blow-up alternative in Proposition \ref{prop:LWP}. Hence $T^*=T_{\max}=+\infty$, and \eqref{OS} holds for $t\geq0$. The bound on $\rho'$ is \eqref{eq:c'} with $\delta$ replaced by $C_0\delta$ (after changing $C_0$ into $\max \{C_0,CC_0\}$). For $t\leq0$ we argue in the same way, since the Cauchy theory holds backward in time by Proposition \ref{prop:LWP}$(v)$, and the modulation and energy arguments are independent of the direction of time. This ends the proof of Theorem \ref{MT1}.

\section{Virial estimates}\label{Sec:virial}

From now on we fix $W$ satisfying \ref{W1}-\ref{W3} and \eqref{eq:bmin}, $u_0$ as in Theorem \ref{MT1}.
 We consider the global solution $u\in C(\R;\Hc)$ of \eqref{eq:mKdV} with initial data $u_0$ as in Theorem \ref{MT1}, and the corresponding $\rho(t)$ and $\eps(t)$, given by Lemma \ref{lem:mod} as in the proof of Theorem \ref{MT1}. In particular, $\eps$ satisfies the uniform smallness condition and the orthogonality condition
\begin{equation}\label{eq:small}
\sup_{t\geq0}\|\eps(t)\|_{H^1}\leq C_0\delta,\quad  \Jap{\eps(t)}{H'}=0,\quad \sup_{t\geq0}|\rho'(t)|\leq C_0\delta ,
\end{equation}
where $\delta$ will be taken small enough.

The virial identities below are proved first for $u_0\in H+H^2(\R)$, for which $\eps\in C([0,\infty);H^2)$, and the transformed variable of Subsection \ref{Sec:second} belongs to $C([0,\infty);H^3)$, with time derivative in $C([0,\infty);L^2)$. In integrated form, all their terms are continuous with respect to $\eps\in H^1$, and they extend to $u_0\in\Hc$ by Proposition \ref{prop:LWP}$(ii)$.

\subsection{Weighted functions}\label{ssec:weights}
We recall the weights of \cite{KMM17,KMMV21}. Let $\chi:\R \to[0,1]$ be a smooth even function such that
\begin{equation*}
\chi=1 \mbox{ on } [-1,1], \quad \chi=0 \mbox{ on } (-\infty,-2]\cup [2,\infty), \quad \chi'\leq 0 \mbox{ on } [0,\infty).
\end{equation*}
For $K>0$, we define
\begin{equation}\label{eq:varphi}
\zeta_K(x)=\exp \left( -\frac{1}{K}(1-\chi(x))|x|\right),
\quad \varphi_K(x)=\int_{0}^{x} \zeta_K^2(y) dy ,
\quad \chi_K(x)=\chi \left(\frac xK\right),
\end{equation}
and, for $A,B>0$,
\begin{equation}\label{eq:psi_eti}
\psi_{A,B}(x)=\chi^2_A(x)\varphi_B(x).
\end{equation}
These functions will be used in arguments of virial type with two different scales $A$ and $B$, under the constraint
\begin{equation}\label{eq:scales}
1\ll B \ll A.
\end{equation}
More precisely, we will take $A=\delta^{-1}$ in Proposition \ref{prop:dtI} and $B=A^{1/2}=\delta^{-1/2}$ in Proposition \ref{prop:dtJ}.
Recall the following elementary bounds, see \cite{KMMV21,Mau22}. First, $\vA$ satisfies
\begin{equation}\label{eq:vA_prop}
\ba
0<\vA'\leq 1, \quad  |\vA(x)| &\leq \min \{|x|,CA\},\quad
\\
|\vA(x)H'(x) | \leq&~{} C\sech(\kk x),
\ea
\end{equation}
where the last bound in \eqref{eq:vA_prop} follows from $|\vA|\leq|x|$ and $|H'|\leq Ce^{-2\kk|x|}$. For $\vB$ and $\psi_{A,B}$, one has
\begin{equation}\label{eq:vB_psi_prop}
\ba
|\vB(x)|\leq \min \{|x|,CB\},\quad |\psi_{A,B}(x)|\leq CB \chi_A^2(x),
\quad |\psi_{A,B}'|\leq C .
\ea
\end{equation}
We will also need the localization inequalities
\begin{equation}\label{eq:chiA_zA}
\begin{aligned}
\int \chi_A^2 v^2\leq \int_{|x|\leq 2A} v^2 \lesssim &~{} \int_{|x|\leq 2A} e^{-4|x|/A}v^2 \lesssim \| \zeta_A^2 v\|_{L^2}^2 ,\\
\int_{|x|\leq 2A}|fg|\lesssim &~{} \|\zeta_A^2f\|_{L^2} \|\zeta_A^2g\|_{L^2} .
\end{aligned}
\end{equation}
For $K$ large enough, one has
\begin{equation}\label{eq:z11}
\begin{gathered}
\left|\frac{ \zeta_K''}{\zeta_K} -2\left(\frac{\zeta_K'}{\zeta_K} \right)^{2}\right|\lesssim \frac{1}{K},\quad
\left| \frac{\zeta_K'}{\zeta_K}\right|\lesssim K^{-1} \mathbf{1}_{\{|x|>1\}},
\\
\left| \frac{\zeta_K^{(n)}}{\zeta_K}\right|\lesssim K^{-n}+K^{-1}\sech(x)\lesssim K^{-1},\quad n=2,3,4,
\end{gathered}
\end{equation}
and, for $A\geq K$,
\begin{equation}\label{eq:C*z'/z}
\bigg| \mathbf{1}_{\{A<|x|<2A\}} \frac{\zeta_K^{(n)}}{\zeta_K}\bigg|\lesssim K^{-n},\quad
|(\chi_A^2)^{(n)}|\lesssim A^{-n}\mathbf 1_{\{A\leq|x|\leq2A\}},\quad n\in \mathbb N .
\end{equation}

\subsection{First virial estimate}\label{Sec:first}
 We start with the virial functional for $\eps$, localized at the scale $A$. Let $\vA$ be as in \eqref{eq:varphi} and $\eps$ as in  \eqref{eq:small}.  Let us consider the functional
\begin{equation}\label{eq:def_I}
\mathcal I(t) = \frac{1}{2}\int \vA (y) \eps^2(t,y)  dy ,\quad
w=\zeta_A \eps .
\end{equation}

\begin{prop}\label{prop:dtI}
There exist $C_1=C_1(W)>0$ and $\delta_1>0$ such that for all $\delta \in(0,\delta_1]$ the following holds. Fix
\begin{equation}\label{eq:A}
A=\delta^{-1},
\end{equation}
and assume \eqref{eq:small}. Then, for all $t\geq0$, one has
\begin{equation}\label{cota_I}
\begin{aligned}
\frac{d}{dt} \mathcal I
\leq&~{}
{-\frac12 \int \left( 3(\py w)^2 + \kappa^2 w^2\right)}
\\&~{}
+C_1 |\rho'| \|w\|_{L^2}
+C_1 \delta \|w\|_{H^1}^2
+C_1\int \sech(\kk y) \eps^2 .
\end{aligned}
\end{equation}
\end{prop}

In order to prove this estimate, we shall need the following identity.

\begin{lem}\label{lem:der_of_I}
Let $\vA$ be as in \eqref{eq:varphi}. Then
\begin{equation}\label{eq:der_of_I}
\begin{aligned}
\frac{d}{dt}\mathcal I(t)=&~{}-\frac12\int \vA'\left(3(\py \eps)^2+V\eps^2\right)+\frac12\int \vA'''\eps^2+\int \vA H' \Rf[\eps]\\
&~{}{-\int \vA'\left(\eps \left[W'(H+\eps)-W'(H)\right]-\left[W(H+\eps)-W(H)-W'(H)\eps \right]-\frac12V\eps^2\right)}\\
&~{}-\rho'\int \vA \eps H'+\frac12\rho'\int \vA'\eps^2 .
\end{aligned}
\end{equation}
Moreover, for $\eps$ satisfying \eqref{eq:small}, we have
\begin{equation}\label{eq:cubic_bound}
\left|\eps \left[W'(H+\eps)-W'(H)\right]-\left[W(H+\eps)-W(H)-W'(H)\eps \right]-\frac12V\eps^2\right|\lesssim|\eps|^3
\end{equation}
and $|\Rf[\eps]|\lesssim \eps^2$.
\end{lem}
\begin{proof}
Differentiating \eqref{eq:def_I} with respect to time. Then, by \eqref{eq:eps}, we have
\[\ba
\frac{d}{dt}\mathcal I(t)
=&~{} \int \vA \eps \py \LL \eps+ \int \vA \eps \py \Rf[\eps]  -\rho'\int \vA \eps \py(H+\eps).
\ea\]
Integrating by parts in the first term, we get
\[\ba
\int \vA \eps \py \LL \eps =&~{} -\int \vA \eps \py^3 \eps+\int \vA \eps \py (V\eps)\\
=&~{} \frac12\int \vA'''\eps^2-\frac32\int \vA'(\py \eps)^2-\frac12\int \vA'V\eps^2+\frac12\int \vA V'\eps^2\\
=&~{} -\frac12\int \vA'\left(3(\py \eps)^2+V\eps^2\right)+\frac12\int \vA'''\eps^2+\frac12\int \vA V'\eps^2 .
\ea\]
Let us focus on the second term. Integrating by parts, we have
\[
\int \vA \eps \py \Rf[\eps]=-\int \vA' \eps \Rf[\eps]-\int \vA \Rf[\eps]\py \eps ,
\]
and we observe that
\[\ba
\Rf[\eps]\py \eps =&~{} \py \left[W(H+\eps)-W(H)-W'(H)\eps-\frac12V\eps^2\right]-H'\Rf[\eps]+\frac12V'\eps^2 .
\ea\]
Then, integrating by parts once more and using $\eps\Rf[\eps]=\eps\left[W'(H+\eps)-W'(H)\right]-V\eps^2$, we conclude
\[\ba
\int \vA \eps \py \Rf[\eps] =&~{} -\int \vA'\left(\eps \left[W'(H+\eps)-W'(H)\right]-\left[W(H+\eps)-W(H)-W'(H)\eps \right]-\frac12V\eps^2\right)\\
&~{} +\int \vA H' \Rf[\eps]-\frac12\int \vA V'\eps^2 .
\ea\]
The terms $\pm\frac12\int \vA V'\eps^2$ cancel when the two identities are added.

\bigskip

For the modulation term, integrating by parts we get
\begin{equation*}
-\rho'\int \vA \eps \py(H+\eps)=-\rho'\int \vA \eps H'+\frac12\rho'\int \vA'\eps^2 .
\end{equation*}
Gathering the previous identities, we conclude \eqref{eq:der_of_I}. Finally, since $W\in C^3$, $V=W''(H)$ and by \eqref{eq:small}, Taylor's formula gives
\[
\eps \left[W'(H+\eps)-W'(H)\right]=V\eps^2+O(|\eps|^3),\quad W(H+\eps)-W(H)-W'(H)\eps=\frac12V\eps^2+O(|\eps|^3),
\]
which proves \eqref{eq:cubic_bound}. In the same way, $|\Rf[\eps]|\lesssim \eps^2$.
\end{proof}

Now, we write the main part of \eqref{eq:der_of_I} in terms of the localized variable $w=\zeta_A\eps$ introduced in \eqref{eq:def_I}.

\begin{lem}\label{lem:localized_first_virial}
Let $w=\zeta_A\eps$, and recall that $\vA'=\zeta_A^2$. Then
\begin{equation}\label{eq:first_virial_localized}
\begin{aligned}
\frac{d}{dt}\mathcal I(t)
=&~{}
-\frac12\int \left(3(\py w)^2+\left(V+\frac{\zeta_A''}{\zeta_A}-2\left(\frac{\zeta_A'}{\zeta_A}\right)^2\right)w^2\right)
\\&~{}
{-\int \zeta_A^2\left(\eps \left[W'(H+\eps)-W'(H)\right]-\left[W(H+\eps)-W(H)-W'(H)\eps \right]-\frac12V\eps^2\right)}
\\&~{}
+\int \vA H' \Rf[\eps]-\rho'\int \vA \eps H'
+\frac12\rho'\int w^2 .
\end{aligned}
\end{equation}
\end{lem}
\begin{proof}

From \eqref{eq:varphi} and the definition of $w$ in \eqref{eq:def_I}, we have
\begin{equation}\label{eq:w_py_eps}
\vA'=\zeta_A^2,\quad \vA'''=2[(\zeta_A')^2+\zeta_A\zeta_A''],\quad  \zeta_A \py \eps=\py w-\frac{\zeta_A'}{\zeta_A}w.
\end{equation}

Then
\begin{equation*}
\vA'(\py \eps)^2=(\py w)^2-2\frac{\zeta_A'}{\zeta_A}w\py w+\left(\frac{\zeta_A'}{\zeta_A}\right)^2w^2.
\end{equation*}
Integrating by parts the middle term, and using
\[
\left(\frac{\zeta_A'}{\zeta_A}\right)'=\frac{\zeta_A''}{\zeta_A}-\left(\frac{\zeta_A'}{\zeta_A}\right)^2,
\]
we obtain
\begin{equation*}
\begin{aligned}
-3\int \vA'(\py \eps)^2=&~{}-3\int (\py w)^2-3\int \frac{\zeta_A''}{\zeta_A}w^2,
\end{aligned}
\end{equation*}
and
\begin{equation*}
\begin{aligned}
\int \vA'V\eps^2=&~{}\int Vw^2 ,\quad
\int \vA'''\eps^2=&~{}2\int \left[\left(\frac{\zeta_A'}{\zeta_A}\right)^2+\frac{\zeta_A''}{\zeta_A}\right]w^2 .
\end{aligned}
\end{equation*}
This proves the first term in \eqref{eq:first_virial_localized}. The remaining terms in \eqref{eq:der_of_I} are rewritten using $\vA'=\zeta_A^2$.
\end{proof}

\subsubsection{Proof of Proposition \ref{prop:dtI}}
We start with the leading quadratic form in \eqref{eq:first_virial_localized}.
Since $W\in C^4$, see \ref{W1}, and $|H(y)-\zeta_\pm|\leq Ce^{\mp \kappa_\pm y}$ for $\pm y\geq0$, see Lemma \ref{lem:kink0}, we recall \eqref{eq:V-kappa},  so
\[
|V(y)-\kappa_\pm^2|=|W''(H(y))-W''(\zeta_\pm)|\leq Ce^{-\kappa|y|},\quad \pm y\geq0.
\]
Since $\kappa_\pm\geq \kappa$ and $e^{-\kappa|y|}\leq \sech(\kk y)$ (see  \eqref{Hc'}), we get
\begin{equation}\label{eq:V_lower}
V(y)\geq \kappa^2-C\sech(\kk y),\quad y\in \R .
\end{equation}
Moreover, by \eqref{eq:z11},
\[
\bigg|\frac{\zeta_A''}{\zeta_A}-2(\frac{\zeta_A'}{\zeta_A})^2 \bigg|\lesssim A^{-1}=\delta.
\]
Therefore,
\[
\begin{aligned}
&-\frac12\int \left(3(\py w)^2+\left(V+\frac{\zeta_A''}{\zeta_A}-2\left(\frac{\zeta_A'}{\zeta_A}\right)^2\right)w^2\right)\\
&\qquad \leq -\frac12\int \left(3(\py w)^2+\kappa^2w^2\right)+C\int \sech(\kk y)\eps^2+C\delta \|w\|_{L^2}^2 .
\end{aligned}
\]

\medskip

Now we estimate the remaining terms in \eqref{eq:first_virial_localized}.

\medskip

We start with the cubic term. Using \eqref{eq:cubic_bound} and $\|\eps \|_{L^\infty}\lesssim \delta$, we get
\be\label{eq:bound_NL_I}
\begin{aligned}
& \bigg|\int \zeta_A^2\left(\eps \left[W'(H+\eps)-W'(H)\right]-\left[W(H+\eps)-W(H)-W'(H)\eps \right]-\frac12V\eps^2\right)\bigg|\\
&\qquad \lesssim \|\eps \|_{L^\infty}\int \zeta_A^2\eps^2\lesssim \delta \|w\|_{L^2}^2 .
\end{aligned}
\ee

\medskip

Next, we consider the localized quadratic term. Using $|\vA H'|\lesssim \sech(\kk y)$, see \eqref{eq:vA_prop}, and $|\Rf[\eps]|\lesssim \eps^2$, we have
\begin{equation}\label{eq:R_bound}
\bigg|\int \vA H' \Rf[\eps]\bigg|\lesssim \int \sech(\kk y) \eps^2 .
\end{equation}
This is the last term in \eqref{cota_I}.

\medskip

It remains to estimate the modulation terms. For $A$ large, one has
\[
|\vA H'\zeta_A^{-1}|\lesssim|y|e^{|y|/A}e^{-2\kk|y|}\lesssim \sech(\kk y).
\]
Using $|\rho'|\lesssim \delta$ from \eqref{eq:small}, we get
\begin{equation}\label{eq:Bound_rho_I}
\begin{aligned}
\bigg|\rho'\int \vA \eps H'\bigg|=&~{}\bigg|\rho'\int \vA H'\zeta_A^{-1} w\bigg|\lesssim|\rho'| \|w\|_{L^2} ,\\
\bigg|\frac12\rho'\int w^2\bigg|\lesssim &~{}\delta \|w\|_{L^2}^2 .
\end{aligned}
\end{equation}
Gathering \eqref{eq:first_virial_localized}, \eqref{eq:bound_NL_I}, \eqref{eq:Bound_rho_I} and \eqref{eq:R_bound}, it follows that
\begin{equation*}
\begin{aligned}
\frac{d}{dt}\mathcal I\leq &~{}-\frac12\int \left(3(\py w)^2+\kappa^2w^2\right)+C\int \sech(\kk y)\eps^2+C\delta \|w\|_{L^2}^2\\
&~{}+\bigg|\int \vA H'\Rf[\eps]\bigg|+\bigg|\rho'\int \vA \eps H'\bigg|+\bigg|\frac12\rho'\int w^2\bigg|\\
\leq &~{}-\frac12\int \left(3(\py w)^2+\kappa^2w^2\right)+C|\rho'|\|w\|_{L^2}+C\delta \|w\|_{H^1}^2+C\int \sech(\kk y)\eps^2 .
\end{aligned}
\end{equation*}
This proves \eqref{cota_I}, and ends the proof of Proposition \ref{prop:dtI}.

\subsection{The transformed variable}\label{Sec:second}
We follow the idea of Martel \cite{Ma06} and we introduce a transformed problem. We use the factorization $\LL=M^*M$, as in \cite{KMMV21}, and we define the new variable with the first-order operator $M$.  We define
\begin{equation}\label{eq:z_cv_v2}
z = \Opg M\eps ,\mbox{ where } \gar \in (0,1)
\end{equation}
with $M$ as in \eqref{eq:Mdef}.

Applying $\Opg M$ to \eqref{eq:eps}, and using $M\eps=(1-\gar \py^2)z$, $MH'=0$ and $[M,\py]=a'$, we obtain that $z$ satisfies
\begin{equation}\label{eq:z-eq-v2}
\pt z=\mathcal{A} z+\Eg+\mathcal M_\rho+\mathcal N,
\end{equation}
where
\[\mathcal{A}=M\py M^*= -\py^3+\frac12\left(b_1\py+\py b_1\right)\]
 (see \eqref{eq:AA}), and
\begin{equation}\label{eq:MN}
\begin{aligned}
\mathcal M_\rho=&~{}{-\rho'\Opg M\py(H+\eps)}
		=-\rho' \py z-\rho' \Opg \left(a' \eps \right),\\
\mathcal N=&~{}\Opg M\py \Rf[\eps],
\end{aligned}
\end{equation}
and $\Eg$ is the commutator term
\begin{equation}\label{eq:Eg}
\begin{aligned}
\Eg=&~{}\frac{\gar}{2}  \Opg \left( b_1' \py^2 z+ \py( 3 b_1' \py z + b_1'' z)\right){.}
\end{aligned}
\end{equation}
Recall that $a$ and $b_1$ are given in \eqref{eq:a} and \eqref{eq:b1def}, respectively.

Notice that $M\eps(t)\in L^2$, since $\eps(t)\in H^1$ and $a$ is bounded. Then $z(t)\in H^2(\R)$, and $\|z(t)\|_{H^2}\leq \gar^{-1}\|M\eps(t)\|_{L^2}$, see Lemma \ref{lem:estimates_IOp}.

\subsubsection{Technical estimates}\label{ssec:tech}

The following result has been used in the case of the fourth-order $\phi^4$ model \cite[Lemma~5.4]{MaMu25}, as well as, the scalar field equation \cite[Lemma~4.7(1)]{KMMV21}.  Let $\gar \in(0,1)$, and $\Opg$ be the bounded operator from $L^2(\R)$ to $H^2$ with Fourier multiplier $(1+\gar \xi^2)^{-1}$.

This operator satisfies:
\begin{lem}[\cite{KMMV21,MaMu25}]\label{lem:estimates_IOp}
Let $f\in L^2(\R)$ and $0<\gar<1$. Then
\begin{equation*}
\begin{aligned}
\| \Opg f\|_{L^2}\leq \|f \|_{L^2},\quad & \| \Opg \py f\|_{L^2}\leq \gar^{-1/2}\|f \|_{L^2},\\
\|\Opg(1-\py^2)f\|_{L^2}~{}&\leq \gar^{-1}\|f\|_{L^2}.
\end{aligned}
\end{equation*}
\end{lem}

The next result also has been used in \cite{MaMu25,KMMV21,MaMu25b}.

\begin{lem}\label{lem:weighted_Opg}
Let $K_0=\max \{1,\kk \}$. There exist $\gar_1=\gar_1(W)\in(0,1)$ and $C=C(W)>0$ such that for all $0<\gar \leq \gar_1$, all $0<K\leq K_0$ and all $g\in L^2(\R)$, one has
\begin{align}
\label{eq:sech_Opg}
\left \| \sech( K y)  \Opg g\right \|_{L^2} &\leq C \left \| \Opg \left[ \sech(Ky)  g\right]\right \|_{L^2},
\\
\label{eq:cosh_kink}
\left \| \cosh( Ky)  \Opg \left[\sech( Ky) g\right]\right \|_{L^2} &\leq C \left \| \Opg g\right \|_{L^2},\\ \label{eq:sech_Opg_p}
\left \| \sech(Ky) \Opg \py g \right \|_{L^2} &\leq C \gar^{-1/2} \left \| \sech(Ky) g \right \|_{L^2} ,\\
\label{eq:sech_Opg_1pp}
\left \| \sech(Ky) \Opg(1-\py^2)g \right \|_{L^2} &\leq C \gar^{-1} \| \sech(Ky) g \|_{L^2} .
\end{align}
Moreover, if $\varrho$ is a weight such that $c_0\sech(Ky)\leq \varrho \leq C_0\sech(Ky)$, then
\[
\begin{aligned}
&\|\varrho \Opg g\|_{L^2}\leq C'\|\varrho g\|_{L^2},\quad \|\varrho^{-1}\Opg[\varrho g]\|_{L^2}\leq C'\|g\|_{L^2},\\
&\|\varrho \Opg \py g\|_{L^2}\leq C'\gar^{-1/2}\|\varrho g\|_{L^2},\quad \|\varrho \Opg(1-\py^2)g\|_{L^2}\leq C'\gar^{-1}\|\varrho g\|_{L^2},
\end{aligned}
\]
with $C'$ depending only on $C$, $c_0$ and $C_0$.
\end{lem}
For $0<K\leq1$, estimates \eqref{eq:sech_Opg}-\eqref{eq:sech_Opg_1pp} are \cite[Lemma~5.5]{MaMu25}, see also \cite[Lemma~4.7(2)]{KMMV21} and \cite[Section~3]{Mau22}. If $\kk>1$, we also need the range $1<K\leq \kk$, for the weight $\sech(\kk y)$. Since $\kk<\kappa$, estimates \eqref{eq:sech_Opg}-\eqref{eq:cosh_kink} are given in this range by \cite[Lemma~4.7(2)]{KMMV21}, which is stated for the weights $\sech(\frac{\kappa}{K'}y)$, $K'\geq1$, with $\kappa$ as in \eqref{Hc'}.

\begin{lem}\label{lem:z_norms}
There exists $C=C(W)>0$ such that for all $0<\gar \leq \gar_1$ and all $1\leq K\leq A$, we have
\begin{equation}\label{eq:zA_z}
\ba
\|\zeta_K z\|_{L^2}\leq&~{} C \|w\|_{H^1},\\
\|\zeta_K \py z\|_{L^2}\leq C \gar^{-1/2} \|w\|_{H^1}, &
\quad
\|\zeta_K \py^2 z\|_{L^2}\leq C \gar^{-1} \|w\|_{H^1}.
\ea
\end{equation}
\end{lem}
\begin{proof}
First, by the second part of Lemma \ref{lem:weighted_Opg}, applied to the weight $\varrho=\zeta_K$, which is comparable to $\sech(y/K)$ with $1/K\leq1$, we have
\begin{equation*}
\|\zeta_Kz\|_{L^2}=\|\zeta_K\Opg M\eps \|_{L^2}\lesssim \|\zeta_KM\eps \|_{L^2}.
\]
Recall that $M\eps=\py \eps-a\eps$ with $a$ bounded, and that $\zeta_K\leq \zeta_A$. Since
\[
\zeta_A\py \eps=\py w-\frac{\zeta_A'}{\zeta_A}w,\quad \bigg|\frac{\zeta_A'}{\zeta_A}\bigg|\lesssim A^{-1},
\end{equation*}
we get
\[
\begin{aligned}
\|\zeta_K M\eps \|_{L^2}\leq &~{} \|\zeta_A\py \eps \|_{L^2}+\|a\|_{L^\infty} \|\zeta_A\eps \|_{L^2}\\
\leq &~{} \|\py w\|_{L^2}+\left(CA^{-1}+\|a\|_{L^\infty}\right)\|w\|_{L^2}\lesssim \|w\|_{H^1}.
\end{aligned}
\]
For the second bound, since $\py z=\Opg \py(M\eps)$, by \eqref{eq:sech_Opg_p} we get
\begin{equation*}
\|\zeta_K\py z\|_{L^2}\lesssim \gar^{-1/2}\|\zeta_KM\eps \|_{L^2}.
\end{equation*}
For the third bound, we write
\[
\py^2 z=\Opg M\eps-\Opg(1-\py^2)M\eps,
\]
and we apply the first bound and \eqref{eq:sech_Opg_1pp}.
For the weight $\sech(\kk y)$, we use $\sech(\kk y)\leq C\zeta_A$. This concludes the proof.
\end{proof}

\begin{rem}\label{rem:zA_z}
Let us compare with the 4th order $\phi^4$ equation. In \cite{MaMu25}, the transformation is of second order, $z_1=\Opg \LL \eps$, and one has
\[
\|\zeta_Az_1\|_{L^2}\lesssim \gar^{-1/2}\|w\|_{H^1}.
\]
In other words, each weighted norm of the transformed variable loses a factor $\gar^{-1/2}$. Here the situation is better: $M$ is of first order, and $\Opg$ absorbs this derivative, see \eqref{eq:z_cv_v2}. Therefore, no smallness is lost in the change of variables.
\end{rem}

\subsection{Second virial estimate}

Now we prove a virial estimate for $z$, localized at the scale $B$. Since the linear flow of $z$ is anti-self-adjoint, the main term is coercive under the condition \eqref{eq:bmin}.

Recall that $\psi_{A,B}=\chi_A^2\varphi_B$, and set
\begin{equation}\label{eq:sec_vir}
\mathcal J(t) = \frac12\int \psi_{A,B}(y)  z^2(t,y)  dy,  \quad  \et =\chi_A \zB z .
\end{equation}
This localization is used below to control some error terms and some nonlinear terms. A similar localization is used in \cite{MaMu25}.

\begin{prop}\label{prop:dtJ}
There exist $C_2=C_2(W)>0$ and $\delta_2>0$ such that for any $0<\delta \leq \delta_2$ and any $0<\gar \leq \gar_1$, the following holds. Fix $A=\delta^{-1}$ as in \eqref{eq:A}, and
\begin{equation}\label{eq:A2}
B=A^{1/2}=\delta^{-1/2}.
\end{equation}
Assume that \eqref{eq:small} holds. Then, for all $t\geq 0$, we have
\begin{equation}\label{cota_J}
\begin{aligned}
\frac{d}{dt} \mathcal J
\leq &~{}
-\frac12 \int \left( 3(\py \et)^2 + b_1 \et^2 \right)
+ C_2 \left(\delta^{1/2}+\gar^{1/2}\right)\|\et \|_{H^1}^2\\
&~{}+ C_2 \gar^{-1}\delta^{1/2}  \|w\|_{H^1}^2 .
\end{aligned}
\end{equation}
\end{prop}

\begin{rem}\label{rem:eta_conv}
By $|\chi_A^{(n)}|\lesssim A^{-n}$, \eqref{eq:z11} and $B\leq A$, one has $|(\chi_A\zB)'|+|(\chi_A\zB)''|\leq CB^{-1}\zB$. Since
\[
\chi_A\zB  \py z=\py \et-(\chi_A\zB)'z,\quad \chi_A\zB  \py^2 z=\py^2\et-2(\chi_A\zB)'\py z-(\chi_A\zB)''z,
\]
we get from \eqref{eq:zA_z} the direct bounds
\begin{equation}\label{eq:eta_conv}
\begin{aligned}
\|\chi_A\zB  \py z\|_{L^2}\leq &~{}\|\py \et \|_{L^2}+CB^{-1}\|w\|_{H^1},\\
\|\chi_A\zB  \py^2 z\|_{L^2}\leq &~{}\|\py^2 \et \|_{L^2}+CB^{-1}\gar^{-1/2}\|w\|_{H^1}.
\end{aligned}
\end{equation}
\end{rem}

\begin{lem}\label{lem:der_of_J}
For all $t\geq 0$, one has
\begin{equation}\label{eq:der_of_J}
\begin{aligned}
\frac{d}{dt} \mathcal J(t)=&~{}
-\frac12 \int \psi_{A,B}' \left(3 (\py z)^2 + b_1 z^2\right)
+\frac12 \int \psi_{A,B}'''  z^2
\\&~{}
+\int \psi_{A,B}  z \mathcal M_\rho
+\int \psi_{A,B}  z \mathcal N
+\int \psi_{A,B}  z \Eg
\end{aligned}
\end{equation}
\end{lem}
\begin{proof}
For simplicity, we write $\psi=\psi_{A,B}$. Taking the time derivative in \eqref{eq:sec_vir} and using \eqref{eq:z-eq-v2}, we get
\begin{equation}\label{eq:dtJ_T}
\ba
\frac{d}{dt}\mathcal J=&~{}\int \psi z(-\py^3 z+b_1\py z+\frac12b_1'z)
\\&~{}
+\int \psi_{A,B}  z \mathcal M_\rho
+\int \psi_{A,B}  z \mathcal N
+\int \psi_{A,B}  z \Eg
\\
=:&~{}T_1+T_2+T_3+T_4 .
\ea\end{equation}
Let us focus on $T_1$. Integrating by parts, we obtain
\[
-\int \psi z\py^3 z=\frac12\int \psi'''z^2-\frac32\int \psi'(\py z)^2,
\]
and
\begin{equation*}
\int \psi z\left(b_1\py z+\frac12b_1'z\right)=\frac12\int \psi b_1\py(z^2)+\frac12\int \psi b_1'z^2=-\frac12\int \psi'b_1z^2 .
\end{equation*}
Then, gathering the above identities, we obtain
\be\label{T1}
T_1= -\frac32\int \psi'(\py z)^2 -\frac12\int \psi'b_1z^2 +\frac12\int \psi'''z^2
\ee
This completes the proof.
\end{proof}

\subsubsection{Change of variables}\label{ssec:cov}
Now we rewrite the main term using the localized variable. By definition of $\psi_{A,B}$, we have
\begin{equation}\label{eq:psi_deriv}
\begin{aligned}
\psi_{A,B}' =&~{}\chi_A^2 \zB^2+(\chi_A^2)'\varphi_B,\\
\psi_{A,B}'' = &~{} \chi_A^2 (\zB^2)'+2(\chi_A^2)' \zB^2+(\chi_A^2)''\varphi_B,\\
\psi_{A,B}''' =& ~{}\chi_A^2 (\zB^2)''+3(\chi_A^2)' (\zB^2)'+3(\chi_A^2)'' \zB^2+(\chi_A^2)'''\varphi_B .
\end{aligned}
\end{equation}
Then, for any bounded $P$,
\[
\int \psi_{A,B}'Pz^2=\int P\et^2+\int(\chi_A^2)'\vB Pz^2.
\]
Also, since $\chi_A\zB  \py z=\py \et-(\chi_A\zB)'z$, we have
\begin{equation}\label{eq:CzB_zix}
\begin{aligned}
\int \chi_A^2\zB^2 (\py z)^2=&~{}\int(\py \et)^2-2\int \py \et (\chi_A\zB)'z+\int \left((\chi_A\zB)'\right)^2z^2\\
=&~{}\int(\py \et)^2+\int \frac{\zB''}{\zB}\et^2+\int \chi_A\left(\chi_A''+2\chi_A'\frac{\zB'}{\zB}\right)\zB^2z^2.
\end{aligned}
\end{equation}

\medskip

First, for the gradient term, using \eqref{eq:psi_deriv} and \eqref{eq:CzB_zix} we get
\be\label{T11}
\begin{aligned}
-\frac32\int \psi_{A,B}' (\py z)^2
=&~{}-\frac32\int(\py \et)^2-\frac32\int \frac{\zB''}{\zB} \et^2\\
&~{}-\frac32\int \chi_A\left(\chi_A''+2\chi_A'\frac{\zB'}{\zB}\right)\zB^2z^2
-\frac32\int(\chi_A^2)'\vB  (\py z)^2 .
\end{aligned}
\ee

\medskip

For the potential term (the second term in \eqref{T1}), taking the bounded function $P\equiv b_1$, we obtain
\begin{equation}\label{T12}
-\frac12\int \psi_{A,B}' b_1 z^2
=-\frac12\int b_1\et^2-\frac12\int(\chi_A^2)'\vB b_1 z^2 .
\end{equation}

\medskip

For the third term in \eqref{T1}, we have
\[
\chi_A^2(\zB^2)''z^2=\frac{(\zB^2)''}{\zB^2}\et^2,\quad \frac{(\zB^2)''}{\zB^2}=2\left(\frac{\zB'}{\zB}\right)^2+2\frac{\zB''}{\zB}.
\]
By \eqref{eq:psi_deriv}, we get
\begin{equation} \label{T13}
\begin{aligned}
\frac12\int \psi_{A,B}''' z^2
=&~{}\int \left(\left(\frac{\zB'}{\zB}\right)^2+\frac{\zB''}{\zB}\right)\et^2\\
&~{}+\frac12\int \left( 3(\chi_A^2)'(\zB^2)'+3(\chi_A^2)''\zB^2+(\chi_A^2)'''\vB \right) z^2 .
\end{aligned}
\end{equation}
Gathering \eqref{T11}, \eqref{T12}, and \eqref{T13},
 we obtain
\begin{equation}\label{eq:T1_cv}
T_1= -\frac12  \int  \left[ 3 (\py \et)^2+b_1 \et^2\right]+T_{E},
\end{equation}
where
\begin{equation}\label{eq:JE}
\begin{aligned}
T_{E}
=&~{} \frac12 \int \left( 2 \left( \frac{\zB'}{\zB}\right)^2-\frac{\zB''}{\zB} \right)  \et^2
		-\frac32 \int \chi_A\left(\chi_A''+2\chi_A'\frac{\zB'}{\zB}\right)\zB^2 z^2\\
&~{}		+\frac12 \int  \left( 3(\chi_A^2)' (\zB^2)'+3(\chi_A^2)'' \zB^2+(\chi_A^2)'''\vB \right) z^2
\\&~{}
		-\frac12  \int  (\chi_A^2)'\vB  \left[ 3 (\py z)^2+b_1  z^2\right] .
\end{aligned}
\end{equation}
The quadratic form in \eqref{eq:T1_cv} has a positive potential, and it is coercive without any spectral input or orthogonality condition. Indeed, by \eqref{eq:b1pos},
\begin{equation}\label{eq:wV_pos}
\frac12\int \left(3(\py \et)^2+b_1 \et^2\right)\geq \frac{{\mu_1}}{2} \|\et \|_{H^1}^2 ,\quad {\mu_1}=\min \{3,\bmin \}.
\end{equation}

\subsubsection{Control of the error term $T_E$}\label{ssec:error}
Following \eqref{eq:JE}, we split $T_E=T_{E,\et}+T_{E,z}+T_{E,zy}$, where
\begin{equation}\label{eq:TE_split}
\begin{aligned}
T_{E,\et}=&~{}\frac12 \int \left( 2 \left( \frac{\zB'}{\zB}\right)^2-\frac{\zB''}{\zB} \right)  \et^2,\\
T_{E,z}=&~{}-\frac32 \int \chi_A\left(\chi_A''+2\chi_A'\frac{\zB'}{\zB}\right)\zB^2 z^2\\
&~{}+\frac12 \int  \left( 3(\chi_A^2)' (\zB^2)'+3(\chi_A^2)'' \zB^2+(\chi_A^2)'''\vB \right) z^2,\\
T_{E,zy}=&~{}-\frac12  \int  (\chi_A^2)'\vB  \left[ 3 (\py z)^2+b_1  z^2\right] .
\end{aligned}
\end{equation}
First, by \eqref{eq:z11}, one has
\begin{equation}\label{eq:TEet}
|T_{E,\et}| \lesssim  B^{-1}\|\et \|_{L^2}^2.
\end{equation}
Let us focus on $T_{E,z}$. Having in mid \eqref{eq:z11}, \eqref{eq:C*z'/z}, and  along with \eqref{eq:zA_z}, one gets
\begin{equation}\label{eq:TEz}
\begin{aligned}
|T_{E,z}|
\lesssim &~{}
[(A^{-2}+(AB)^{-1})+A^{-1}B^{-1}+A^{-2}+A^{-3}B] \left(\|\zB z\|_{L^2}^2+ \|\zeta_A^2 z\|_{L^2}^2 \right)
\\
\lesssim &~{}	(AB)^{-1} \left(\|\zB z\|_{L^2}^2+ \|\zeta_A^2 z\|_{L^2}^2 \right)\\
\lesssim &~{} (AB)^{-1}\|w\|_{H^1}^2 .
\end{aligned}
\end{equation}

For $T_{E,zy}$, notice that
\begin{equation*}
|(\chi_A^2)'\vB|\lesssim A^{-1}B \mathbf 1_{\{A\leq|y|\leq2A\}}.\end{equation*}
Using \eqref{eq:chiA_zA} and \eqref{eq:zA_z}, we obtain
\begin{equation}\label{eq:TEzy}
\begin{aligned}
|T_{E,zy}|
\lesssim &~{}		A^{-1}B \left( \|\zeta_A^2\py z\|_{L^2}^2+\|\zeta_A^2 z\|_{L^2}^2\right)\\
\lesssim &~{} A^{-1}B\gar^{-1} \|w\|_{H^1}^2 .
\end{aligned}
\end{equation}
 Gathering \eqref{eq:TEet}, \eqref{eq:TEz} and \eqref{eq:TEzy}, it follows that
\begin{equation}\label{eq:TE_bound}
\begin{aligned}
|T_E|= &~{}|T_{E,\et}+T_{E,z}+T_{E,zy}|\lesssim B^{-1}\|\et \|_{L^2}^2+\left((AB)^{-1}+A^{-1}B\gar^{-1}\right)\|w\|_{H^1}^2\\
\lesssim &~{}B^{-1}\|\et \|_{L^2}^2+A^{-1}B\gar^{-1} \|w\|_{H^1}^2 ,
\end{aligned}
\end{equation}
since $(AB)^{-1}\leq A^{-1}B\gar^{-1}$.

\subsubsection{The nonlinear term $T_3$}\label{ssec:nonlin}
Recall that $\mathcal N=\Opg M\py \Rf[\eps]$, see \eqref{eq:MN}. Since $M\py f=\py Mf+a'f$, integrating by parts we have
\[
\begin{aligned}
T_3=&~{} \int \psi_{A,B}  z  \Opg M\py \Rf[\eps]\\
=&~{}-\int (\psi_{A,B}'  z +\psi_{A,B}  \py z ) \Opg M \Rf[\eps]
\\&~{}+\int \psi_{A,B}  z  \Opg (a' \Rf[\eps] ).
\end{aligned}
\]
Then, using Cauchy-Schwarz in the form \eqref{eq:chiA_zA}, one gets
\begin{equation}\label{eq:T3_CS}
\begin{aligned}
|T_3|\lesssim &~{} \left(\|\zeta_A^2 z\|_{L^2}+B\|\zeta_A^2 \py z\|_{L^2}\right)\big\|\zeta_A^2\Opg M\Rf[\eps]\big\|_{L^2}\\
&~{} +B\|\zeta_A^2 z\|_{L^2}\big\|\zeta_A^2\Opg (a'\Rf[\eps])\big\|_{L^2}.
\end{aligned}
\end{equation}
Using the second part of Lemma \ref{lem:weighted_Opg} with the weight $\zeta_A^2$ and since $M\Rf[\eps]=\py\Rf[\eps]-a\Rf[\eps]$, with $a$ and $a'$ bounded by Lemma \ref{lem:kink}, we obtain from \eqref{eq:R_loc}
\begin{equation}\label{eq:N_loc}
\ba
\big\|\zeta_A^2\Opg M\Rf[\eps]\big\|_{L^2}+\big\|\zeta_A^2\Opg & (a'\Rf[\eps])\big\|_{L^2}\\
\lesssim&
		\|\zeta_A\py\Rf[\eps]\|_{L^2}+\|\zeta_A\Rf[\eps]\|_{L^2}.
 \ea
\end{equation}

Now, by \eqref{Rf}, the exponential decay of $H'$ (see Lemma \ref{lem:kink0})), and the smallnest of $\eps$ in  \eqref{eq:small}, the nonlinear terms satisfy
\[
|\zeta_A\py\Rf[\eps]|+|\zeta_A\Rf[\eps]|\lesssim \delta\left(|\zeta_A\py\eps|+|w|\right).
\]
Using \eqref{eq:w_py_eps} and
\eqref{eq:z11}, we get
\begin{equation}\label{eq:R_loc}
\|\zeta_A\py\Rf[\eps]\|_{L^2}+\|\zeta_A\Rf[\eps]\|_{L^2}\lesssim \delta\|w\|_{H^1}.
\end{equation}

Finally, by \eqref{eq:zA_z} and gathering \eqref{eq:T3_CS}, \eqref{eq:N_loc} and $\delta=A^{-1}$, see \eqref{eq:A}, we conclude
\begin{equation}\label{eq:T3_bound}
|T_3|\lesssim \left(1+B+B\gar^{-1/2}\right)A^{-1}\|w\|_{H^1}^2\lesssim A^{-1}B\gar^{-1/2}  \|w\|_{H^1}^2 .
\end{equation}

\subsubsection{The modulation term $T_2$}\label{ssec:modul}
Recalling $T_2$ in \eqref{eq:dtJ_T} and $\mathcal{M}_{\rho}$ in \eqref{eq:MN}. We decompose $T_2=T_{2,1}+T_{2,2}$, where
\begin{equation}\label{eq:T2i}
T_{2,1}=-\rho'\int \psi_{A,B}  z  \py z, \quad
T_{2,2}=-\rho'\int \psi_{A,B}  z  \Opg(a' \eps).
\end{equation}
For $T_{2,1}$, integrating by parts, using \eqref{eq:psi_deriv} along with the definition of $\eta$ in \eqref{eq:sec_vir},  one gets
\[
T_{2,1}=\frac12\rho'\int \psi_{A,B}'z^2=\frac12\rho'\left[ \int \et^2+\int(\chi_A^2)'\vB z^2\right].
\]
Using \eqref{eq:psi_deriv} and  \eqref{eq:chiA_zA}, along with \eqref{eq:zA_z}, we obtain
\begin{equation}\label{eq:T21_bound}
|T_{2,1}|\lesssim |\rho'|\left( \|\et \|_{L^2}^2+A^{-1}B \|w\|_{H^1}^2\right).
\end{equation}

Now we deal with $T_{2,2}$, for which we need the following auxiliary function. Let
\be \label{eq:phic}
\phi_c(y)=\sech(\kk y)
\ee
Applying Cauchy-Schwarz inequality,
\[\ba
|T_{2,2}|\lesssim&~{} |\rho'| \| \chi_A \phi_c \vB z\|_{L^2} \| \chi_A  \phi_c^{-1}\Opg(a' \eps)\|_{L^2}\\
\lesssim&~{} |\rho'| \| \phi_c \vB \zB^{-1} \et\|_{L^2} \| \chi_A  \phi_c^{-1}\Opg(a' \eps)\|_{L^2}.
\ea
\]
Then, for the first term in the last inequality, recalling \eqref{eq:vB_psi_prop}, and \eqref{eq:a'} which satisfies \eqref{eq:bound_a'} with $\kk=\kappa/2$ (see 	\eqref{Hc'}), we have
\begin{equation}\label{eq:eta_pairing}
\big|\vB  \zB^{-1} \phi_c\big|
\leq C_*. \end{equation}
Notice that this constant does not depend on $B$.
Now, by Lemma \ref{lem:kink}, $|a'|\lesssim e^{-2\kk|y|}$, and then $|\phi_c^{-1}a'|\lesssim \sech(\kk y)$. Using \eqref{eq:cosh_kink} with $K=\kk \leq K_0$ and $\sech(\kk y)\lesssim \zeta_A$, we get
\begin{equation*}
\begin{aligned}
\big \|\phi_c^{-1}\Opg (a' \eps)\big \|_{L^2}
\lesssim &~{} \big \|\phi_c^{-1}a' \eps \big \|_{L^2}\\
\lesssim &~{} \|\sech(\kk y) \eps \|_{L^2}\lesssim \|w\|_{L^2} .
\end{aligned}
\end{equation*}
Collecting the above inequalities, we conclude \begin{equation}\label{eq:T22_bound}
|T_{2,2}|\lesssim |\rho'|  \|\et \|_{L^2} \|w\|_{L^2} .
\end{equation}
Finally, from \eqref{eq:T21_bound}  and \eqref{eq:T22_bound},  we obtain
\begin{equation}\label{eq:T2_bound}
|T_2|\lesssim |\rho'|  \left( \|\et \|_{L^2}^2+\|w\|_{H^1}^2\right).
\end{equation}

\subsubsection{The commutator term $T_4$}\label{ssec:comm}
Recalling $T_4$ in \eqref{eq:dtJ_T} and  $\Eg$ in \eqref{eq:Eg}, and using that $\Opg$ is self-adjoint and commutes with $\py$, we decompose $T_4=T_{4,1}+T_{4,2}$, where
\begin{equation}\label{eq:T4_split}
\ba
T_{4,1}&=\frac{\gar}2 \int \Opg(\psi_{A,B}z)\, b_1'\py^2 z,\quad\\
T_{4,2}&=-\frac{\gar}2\int \Opg \py(\psi_{A,B}z)\left(3b_1'\py z+b_1''z\right).
\ea
\end{equation}
First, we localize $\Opg(\psi_{A,B}z)$ and $\Opg\py (\psi_{A,B}z)$. Recalling $\phi_c$ in \eqref{eq:phic} and writing $\phi_c\psi_{A,B}z=\chi_A \vB \phi_c\zB^{-1} \et$, by \eqref{eq:sech_Opg}, \eqref{eq:sech_Opg_p} and the bound \eqref{eq:eta_pairing}, we obtain
\begin{equation}\label{eq:Psi_loc}
\begin{gathered}
\|\phi_c\Opg(\psi_{A,B}z)\|_{L^2}\lesssim \|\phi_c\psi_{A,B}z\|_{L^2}\leq \Cst \|\et \|_{L^2},\\
\|\phi_c\Opg \py(\psi_{A,B}z)\|_{L^2}\lesssim \gar^{-1/2}\|\phi_c\psi_{A,B}z\|_{L^2}\lesssim \gar^{-1/2}\|\et \|_{L^2} .
\end{gathered}
\end{equation}
Now, by Proposition \ref{prop:free}, $|b_1'|+|b_1''|\lesssim e^{-2\kk|y|}$, and then $|\phi_c^{-1}b_1^{(k)}|\lesssim \sech(\kk y)$ for $k=1,2$. Since $\zeta_K\geq e^{-|y|/K}$, see \eqref{eq:varphi}, and $\chi_A=1$ on $[-A,A]$, for $B\geq2/\kk$ and $A\geq4/\kk$ one has
\begin{equation}\label{eq:sech_split}
\sech(\kk y)\leq 2\chi_A\zB+2e^{-\kk A/2}\zeta_A^2 .
\end{equation}
Then, by \eqref{eq:sech_split}, the definition of $\et$ in \eqref{eq:sec_vir}, \eqref{eq:eta_conv} and \eqref{eq:zA_z}, for $k=1,2$, we get
\begin{equation}\label{eq:loc_z}
\begin{aligned}
\|\phi_c^{-1}b_1^{(k)}z\|_{L^2}\lesssim &~{}\|\et \|_{L^2}+e^{-\kk A/2}\|w\|_{H^1},\\
\|\phi_c^{-1}b_1^{(k)}\py z\|_{L^2}\lesssim &~{}\|\py \et \|_{L^2}+B^{-1}\|w\|_{H^1}+e^{-\kk A/2}\gar^{-1/2}\|w\|_{H^1},\\
\|\phi_c^{-1}b_1^{(k)}\py^2 z\|_{L^2}\lesssim &~{}\|\py^2\et \|_{L^2}+B^{-1}\gar^{-1/2}\|w\|_{H^1}+e^{-\kk A/2}\gar^{-1}\|w\|_{H^1} .
\end{aligned}
\end{equation}
Since  $b_1'\in W^{1,\infty}$, by Proposition \ref{prop:free}, integrating by parts in $T_{4,1}$, we get
\begin{equation}\label{eq:T41_ibp}
T_{4,1}=-\frac{\gar}2\int \Opg \py(\psi_{A,B}z)\, b_1'\py z-\frac{\gar}2\int \Opg(\psi_{A,B}z)\, b_1''\py z .
\end{equation}
Replacing \eqref{eq:Psi_loc}-\eqref{eq:loc_z} in \eqref{eq:T41_ibp} and \eqref{eq:T4_split}, and using the Cauchy-Schwarz inequality with the weights $\phi_c$ and $\phi_c^{-1}$ and $\gar \leq1$, we obtain
\begin{equation}\label{eq:T41_bound}
|T_{4,1}|\lesssim \gar^{1/2}\|\et \|_{L^2}\left(\|\py \et \|_{L^2}+B^{-1}\|w\|_{H^1}+e^{-\kk A/2}\gar^{-1/2}\|w\|_{H^1}\right),
\end{equation}
and, similarly \begin{equation}\label{eq:T42_bound}
|T_{4,2}|\lesssim \gar^{1/2}\|\et \|_{L^2}\left(\|\et \|_{L^2}+\|\py \et \|_{L^2}+B^{-1}\|w\|_{H^1}+e^{-\kk A/2}\gar^{-1/2}\|w\|_{H^1}\right).
\end{equation}
Gathering \eqref{eq:T41_bound} and \eqref{eq:T42_bound}, and
Young's inequality, we obtain
\begin{equation*}
\begin{aligned}
|T_4|\lesssim &~{}\gar^{1/2}\|\et \|_{H^1}^2+\left(\gar^{1/2}B^{-1}+e^{-\kk A/2}\right)\|\et \|_{L^2}\|w\|_{H^1}\\
\lesssim &~{}\left(\gar^{1/2}+B^{-1}+e^{-\kk A/2}\right)\|\et \|_{H^1}^2+\left(\gar B^{-1}+e^{-\kk A/2}\right)\|w\|_{H^1}^2 .
\end{aligned}
\end{equation*}
Since $B\geq1$ and, for $A$ large, we conclude
\begin{equation}\label{eq:T4_bound}
|T_4|\lesssim \left(\gar^{1/2}+B^{-1}\right)\|\et \|_{H^1}^2+\left(A^{-1}B\gar^{-1}+\gar B^{-1}\right)\|w\|_{H^1}^2 .
\end{equation}

\subsubsection{End of the proof of Proposition \ref{prop:dtJ}}
Gathering Lemma \ref{lem:der_of_J}, \eqref{eq:T1_cv}, \eqref{eq:TE_bound}, \eqref{eq:T2_bound}, \eqref{eq:T3_bound} and \eqref{eq:T4_bound}, it follows that
\begin{equation*}
\begin{aligned}
\frac{d}{dt}\mathcal J\leq &~{} -\frac12\int(3(\py \et)^2+b_1 \et^2)+|T_E|+|T_2|+|T_3|+|T_4|\\
\leq &~{} -\frac12\int(3(\py \et)^2+b_1 \et^2)+C\left(B^{-1}+A^{-1}+\gar^{1/2}\right)\|\et \|_{H^1}^2\\
&~{}+C\left(A^{-1}B\gar^{-1}+A^{-1}B\gar^{-1/2}+A^{-1}+\gar B^{-1}\right)\|w\|_{H^1}^2\\
\leq &~{} -\frac12\int(3(\py \et)^2+b_1 \et^2)+C\left(\delta^{1/2}+\gar^{1/2}\right)\|\et \|_{H^1}^2\\
&~{}+C\gar^{-1}\delta^{1/2}\|w\|_{H^1}^2 .
\end{aligned}
\end{equation*}
In the last inequality we used $A=\delta^{-1}$, $B=\delta^{-1/2}$, see \eqref{eq:A} and \eqref{eq:A2}, and $\gar \leq1$.
This proves \eqref{cota_J}, with $C_2>0$ independent of $\delta$ small and of $\gar \in(0,\gar_1]$, and ends the proof of Proposition \ref{prop:dtJ}.

\subsection{Third virial estimate}\label{Sec:transfer}

Since $\eps\in H^1$, one has $z\in H^2$, and hence $\|\py^2 \et\|_{L^2}$ is finite. Notice that $|\rho'|$ will be controlled by this norm, among other terms, see Corollary \ref{cor:mod}. Therefore, we need a virial estimate that provides control of $\|\py^2 \et\|_{L^2}$. To this end, we introduce a new functional. As before, $\psi_{A,B}=\chi_A^2\varphi_B$, and we set
\begin{equation}\label{eq:third_vir}
\mathcal K(t)=\frac12\int \psi_{A,B}(y) \left(\py z\right)^2(t,y) dy .
\end{equation}

\begin{prop}\label{prop:dtK}
 There exist $C_3=C_3(W)>0$ and $0<\delta_3\leq \delta_2$ such that for any $0<\delta \leq \delta_3$ and any $0<\gar \leq \gar_1$, the following holds. Fix $A$ and $B$ as in \eqref{eq:A} and \eqref{eq:A2}, and assume that \eqref{eq:small} holds. Then, for all $t\geq0$, we have
\begin{equation}\label{cota_K}
\begin{aligned}
\frac{d}{dt}\mathcal K
\leq &~{}
-\frac12\int \left(3\left(\py^2\et \right)^2+b_1 \left(\py \et \right)^2\right)
+C_3 \left(\delta^{1/2}+\gar^{1/2}\right)\|\py \et \|_{H^1}^2
\\
&~{}+C_3 \|\et \|_{H^1}^2
+C_3 \gar^{-2}\delta^{1/2} \|w\|_{H^1}^2 .
\end{aligned}
\end{equation}
\end{prop}

\begin{lem}\label{lem:der_of_K}
For all $t\geq0$, one has
\begin{equation}\label{eq:der_of_K}
\begin{aligned}
\frac{d}{dt}\mathcal K(t)=&~{}
-\frac12\int \psi_{A,B}' \left(3 (\py^2 z)^2+b_1 (\py z)^2\right)+\frac12\int \psi_{A,B}''' (\py z)^2
\\&~{}
+\int \psi_{A,B} b_1' (\py z)^2+\frac12\int \psi_{A,B} b_1'' z \py z
\\&~{}
-\int \left(\psi_{A,B}' \py z+\psi_{A,B} \py^2 z\right) \mathcal M_\rho
-\int \left(\psi_{A,B}' \py z+\psi_{A,B} \py^2 z\right) \mathcal N
\\&~{}
-\int \left(\psi_{A,B}' \py z+\psi_{A,B} \py^2 z\right) \Eg .
\end{aligned}
\end{equation}
\end{lem}
\begin{proof}
For simplicity, we write $\psi=\psi_{A,B}$. Taking the time derivative in \eqref{eq:third_vir}, integrating by parts and using \eqref{eq:z-eq-v2}, we get
\begin{equation}\label{eq:dtK_S}
\ba
\frac{d}{dt}\mathcal K=&~{}-\int \left(\psi'\py z+\psi \py^2 z\right)\left(-\py^3 z+b_1\py z+\frac12b_1'z\right)
\\&~{}
-\int \left(\psi'\py z+\psi \py^2 z\right) \mathcal M_\rho
-\int \left(\psi'\py z+\psi \py^2 z\right) \mathcal N
-\int \left(\psi'\py z+\psi \py^2 z\right) \Eg
\\
=:&~{}S_1+S_2+S_3+S_4 .
\ea\end{equation}
Let us focus on $S_1$. Integrating by parts, we obtain
\[
\int \left(\psi'\py z+\psi \py^2 z\right)\py^3 z=\frac12\int \psi'''(\py z)^2-\frac32\int \psi'(\py^2 z)^2,
\]
and, \begin{equation*}
\begin{aligned}
-\int \left(\psi'\py z+\psi \py^2 z\right)\left(b_1\py z+\frac12b_1'z\right)
=&~{}-\frac12\int \psi'b_1(\py z)^2+\frac12\int \psi b_1'(\py z)^2\\
&~{}-\frac12\int \psi'b_1'z\py z-\frac12\int \psi b_1'z\py^2 z .
\end{aligned}
\end{equation*}
Since $z\in H^2$ and $\psi b_1'\in W^{1,\infty}$, see Proposition \ref{prop:free}, integrating by parts in the last term, we get
\[
-\frac12\int \psi b_1'z\py^2 z=\frac12\int \psi'b_1'z\py z+\frac12\int \psi b_1''z\py z+\frac12\int \psi b_1'(\py z)^2 .
\]
Then, gathering the above identities, we obtain
\be\label{S1}
S_1=-\frac32\int \psi'(\py^2 z)^2-\frac12\int \psi'b_1(\py z)^2+\frac12\int \psi'''(\py z)^2+S_5,
\ee
where
\begin{equation}\label{eq:S5_def}
S_5=\int \psi b_1'(\py z)^2+\frac12\int \psi b_1''z\py z .
\end{equation}
This completes the proof.
\end{proof}

\subsubsection{Change of variables}

Now we rewrite the main term in terms of $\py \et$. Recall that $\psi_{A,B}'=\chi_A^2\zB^2+(\chi_A^2)'\vB$, see \eqref{eq:psi_deriv}. As in \eqref{eq:CzB_zix}, we use the identities of Remark \ref{rem:eta_conv}, namely
\begin{equation}\label{eq:g_def}
\chi_A\zB  \py z=\py \et -(\chi_A\zB)'z,\quad \chi_A\zB  \py^2 z=\py^2\et -2(\chi_A\zB)'\py z-(\chi_A\zB)''z .
\end{equation}

\medskip

First, for the gradient term, using \eqref{eq:g_def} and expanding the square, we get
\begin{equation}\label{eq:S11}
\begin{aligned}
-\frac32\int \psi_{A,B}'(\py^2 z)^2
=&~{}-\frac32\int \left(\py^2\et \right)^2+3\int \py^2\et \left(2(\chi_A\zB)'\py z+(\chi_A\zB)''z\right)\\
&~{}-\frac32\int \left(2(\chi_A\zB)'\py z+(\chi_A\zB)''z\right)^2-\frac32\int(\chi_A^2)'\vB (\py^2 z)^2 .
\end{aligned}
\end{equation}

\medskip

For the potential term (the second term in \eqref{S1}), in the same way, we obtain
\begin{equation}\label{eq:S12}
\begin{aligned}
-\frac12\int \psi_{A,B}'b_1(\py z)^2
=&~{}-\frac12\int b_1\left(\py \et \right)^2+\int b_1\py \et (\chi_A\zB)'z\\
&~{}-\frac12\int b_1\left((\chi_A\zB)'\right)^2z^2-\frac12\int(\chi_A^2)'\vB b_1 (\py z)^2 .
\end{aligned}
\end{equation}

\medskip

For the third term in \eqref{S1}, by \eqref{eq:psi_deriv}, we get
\begin{equation}\label{eq:S13}
\begin{aligned}
\frac12\int \psi_{A,B}'''(\py z)^2
=&~{}\frac12\int \frac{(\zB^2)''}{\zB^2}\left(\chi_A\zB  \py z\right)^2\\
&~{}+\frac12\int \left(3(\chi_A^2)'(\zB^2)'+3(\chi_A^2)''\zB^2+(\chi_A^2)'''\vB \right)(\py z)^2 .
\end{aligned}
\end{equation}
Gathering \eqref{eq:S11}, \eqref{eq:S12} and \eqref{eq:S13}, we obtain
\begin{equation}\label{eq:S1_cv}
S_1=-\frac12\int \left(3\left(\py^2\et \right)^2+b_1\left(\py \et \right)^2\right)+S_E+S_5 ,
\end{equation}
where
\begin{equation}\label{eq:JE1}
\begin{aligned}
S_E
=&~{}3\int \py^2\et \left(2(\chi_A\zB)'\py z+(\chi_A\zB)''z\right)-\frac32\int \left(2(\chi_A\zB)'\py z+(\chi_A\zB)''z\right)^2\\
&~{}+\int b_1\py \et (\chi_A\zB)'z-\frac12\int b_1\left((\chi_A\zB)'\right)^2z^2+\frac12\int \frac{(\zB^2)''}{\zB^2}\left(\chi_A\zB  \py z\right)^2\\
&~{}+\frac12\int \left(3(\chi_A^2)'(\zB^2)'+3(\chi_A^2)''\zB^2+(\chi_A^2)'''\vB \right)(\py z)^2
\\&~{}
-\frac12\int(\chi_A^2)'\vB \left[3(\py^2 z)^2+b_1 (\py z)^2\right] .
\end{aligned}
\end{equation}
As in \eqref{eq:wV_pos}, the quadratic form in \eqref{eq:S1_cv} is coercive thanks to the positivity \eqref{eq:b1pos} of $b_1$, and one has
\begin{equation}\label{eq:coer_K}
\frac12\int \left(3\left(\py^2\et \right)^2+b_1\left(\py \et \right)^2\right)\geq \frac{{\mu_1}}{2} \big \|\py \et \big \|_{H^1}^2 .
\end{equation}

\subsubsection{Control of the error term $S_E$}
Following \eqref{eq:JE1}, we split $S_E=S_{E,\et}+S_{E,z}+S_{E,zy}$, where
\begin{equation}\label{eq:SE_split}
\begin{aligned}
S_{E,\et}=&~{}3\int \py^2\et \left(2(\chi_A\zB)'\py z+(\chi_A\zB)''z\right)-\frac32\int \left(2(\chi_A\zB)'\py z+(\chi_A\zB)''z\right)^2\\
&~{}+\int b_1\py \et (\chi_A\zB)'z-\frac12\int b_1\left((\chi_A\zB)'\right)^2z^2+\frac12\int \frac{(\zB^2)''}{\zB^2}\left(\chi_A\zB  \py z\right)^2,\\
S_{E,z}=&~{}\frac12\int \left(3(\chi_A^2)'(\zB^2)'+3(\chi_A^2)''\zB^2+(\chi_A^2)'''\vB \right)(\py z)^2,\\
S_{E,zy}=&~{}-\frac12\int(\chi_A^2)'\vB \left[3(\py^2 z)^2+b_1 (\py z)^2\right] .
\end{aligned}
\end{equation}
First, by Remark \ref{rem:eta_conv}, one has $|(\chi_A\zB)'|+|(\chi_A\zB)''|\leq CB^{-1}\zB$. Then, by \eqref{eq:zA_z},
\begin{equation}\label{eq:g_bound}
\|(\chi_A\zB)'z\|_{L^2}\lesssim B^{-1}\|w\|_{H^1},\quad \|2(\chi_A\zB)'\py z+(\chi_A\zB)''z\|_{L^2}\lesssim B^{-1}\gar^{-1/2}\|w\|_{H^1}.
\end{equation}
Moreover, using $|(\zB^2)''/\zB^2|\lesssim B^{-1}$, see \eqref{eq:z11}, and \eqref{eq:eta_conv}, we get
\begin{equation}\label{eq:S1_zB}
\bigg|\frac12\int \frac{(\zB^2)''}{\zB^2}\left(\chi_A\zB  \py z\right)^2\bigg|\lesssim B^{-1}\|\chi_A\zB  \py z\|_{L^2}^2\lesssim B^{-1}\|\py \et \|_{L^2}^2+B^{-3}\|w\|_{H^1}^2.
\end{equation}
By the Cauchy-Schwarz inequality, \eqref{eq:g_bound}, \eqref{eq:S1_zB} and Young's inequality, we obtain
\begin{equation}\label{eq:TE1_first}
|S_{E,\et}|\lesssim B^{-1}\left(\|\py \et \|_{L^2}^2+\|\py^2\et \|_{L^2}^2\right)+B^{-1}\gar^{-1}\|w\|_{H^1}^2 .
\end{equation}
Let us focus on $S_{E,z}$. Notice that $S_{E,z}$ is the second line of $T_{E,z}$ in \eqref{eq:TE_split}, with $\py z$ instead of $z$. Then, proceeding as in \eqref{eq:TEz}, and by \eqref{eq:zA_z}, we get
\begin{equation}\label{eq:TE1_z}
\begin{aligned}
|S_{E,z}|
\lesssim &~{} (AB)^{-1}\left(\|\zB \partial_yz\|_{L^2}^2+\|\zeta_A^2\partial_yz\|_{L^2}^2\right)\\
\lesssim &~{} \frac{\gar^{-1}}{AB}\|w\|_{H^1}^2 .
\end{aligned}
\end{equation}
Similarly, $S_{E,zy}$ is $T_{E,zy}$ in \eqref{eq:TE_split}, with $\py z$ instead of $z$. Proceeding as in \eqref{eq:TEzy}, and by \eqref{eq:zA_z}, we get
\begin{equation}\label{eq:TE1_zy}
\begin{aligned}
|S_{E,zy}|
\lesssim &~{} A^{-1}B\left(\|\zeta_A^2\py^2z\|_{L^2}^2+\|\zeta_A^2\partial_yz\|_{L^2}^2\right)\\
\lesssim &~{} A^{-1}B\gar^{-2}\|w\|_{H^1}^2 .
\end{aligned}
\end{equation}
Gathering \eqref{eq:TE1_first}, \eqref{eq:TE1_z} and \eqref{eq:TE1_zy}, it follows that
\begin{equation}\label{eq:TE1_bound}
\begin{aligned}
|S_E|= &~{}|S_{E,\et}+S_{E,z}+S_{E,zy}|\lesssim B^{-1}\left(\|\py \et \|_{L^2}^2+\|\py^2\et \|_{L^2}^2\right)+\left(B^{-1}\gar^{-1}+(AB)^{-1}\gar^{-1}+A^{-1}B\gar^{-2}\right)\|w\|_{H^1}^2\\
\lesssim &~{}B^{-1}\left(\|\py \et \|_{L^2}^2+\|\py^2\et \|_{L^2}^2\right)+\left(A^{-1}B\gar^{-2}+B^{-1}\gar^{-1}\right)\|w\|_{H^1}^2 ,
\end{aligned}
\end{equation}
since $(AB)^{-1}\gar^{-1}\leq A^{-1}B\gar^{-2}$.

\subsubsection{The nonlinear term $S_3$}
Recall that $\mathcal N=\Opg \py M\Rf[\eps]+\Opg (a'\Rf[\eps])$, see Subsection \ref{ssec:nonlin}. Using the second part of Lemma \ref{lem:weighted_Opg} with the weight $\zeta_A^2$, \eqref{eq:N_loc} and \eqref{eq:R_loc}, one has
\begin{equation}\label{eq:N_loc2}
\|\zeta_A^2 \mathcal N\|_{L^2}\lesssim \gar^{-1/2}\|\zeta_A^2 M\Rf[\eps]\|_{L^2}+\big\|\zeta_A^2\Opg (a'\Rf[\eps])\big\|_{L^2}\lesssim \gar^{-1/2}\delta \|w\|_{H^1}.
\end{equation}
Since $|\psi_{A,B}'|\lesssim1$ and $|\psi_{A,B}|\lesssim B$, both supported in $\{|y|\leq2A\}$, using \eqref{eq:chiA_zA} and \eqref{eq:zA_z} we obtain
\begin{equation}\label{eq:S3_bound}
\begin{aligned}
|S_3|\lesssim &~{} \left(\|\zeta_A^2\partial_yz\|_{L^2}+B \|\zeta_A^2\py^2z\|_{L^2}\right)\|\zeta_A^2\mathcal N\|_{L^2}\\
\lesssim &~{}\left(\gar^{-1/2}+B\gar^{-1}\right)\gar^{-1/2}A^{-1}\|w\|_{H^1}^2
\\
\lesssim &~{} A^{-1}B\gar^{-3/2} \|w\|_{H^1}^2\leq A^{-1}B\gar^{-2}\|w\|_{H^1}^2 .
\end{aligned}
\end{equation}

\subsubsection{The modulation term $S_2$}
Recalling $S_2$ in \eqref{eq:dtK_S} and $\mathcal M_\rho$ in \eqref{eq:MN}, we decompose $S_2=S_{2,1}+S_{2,2}$, where
\begin{equation}\label{eq:S2i}
\begin{aligned}
S_{2,1}=&~{}\rho'\int \left(\psi_{A,B}'\py z+\psi_{A,B}\py^2 z\right)\py z=\frac12\rho'\int \psi_{A,B}'(\py z)^2 ,\\
S_{2,2}=&~{}\rho'\int \left(\psi_{A,B}'\py z+\psi_{A,B}\py^2 z\right)\Opg \left(a'\eps \right).
\end{aligned}
\end{equation}
Proceeding as in \eqref{eq:T21_bound}, and using \eqref{eq:eta_conv} and \eqref{eq:zA_z}, we obtain
\begin{equation}\label{eq:S21_bound}
|S_{2,1}|\lesssim|\rho'|\left(\|\py \et \|_{L^2}^2+B^{-2}\|w\|_{H^1}^2+A^{-1}B\gar^{-1}\|w\|_{H^1}^2\right).
\end{equation}
For $S_{2,2}$, recall that $\|\phi_c^{-1}\Opg(a'\eps)\|_{L^2}\lesssim \|w\|_{L^2}$ from Subsection \ref{ssec:modul}, and that
\[
\|\Opg(a'\eps)\|_{L^2}\leq \|a'\eps \|_{L^2}\lesssim \|w\|_{L^2}.
\]
We split $\psi_{A,B}'=\chi_A^2\zB^2+(\chi_A^2)'\vB$. Using
\begin{equation*}
|\chi_A\zB|\leq \zB \leq1\leq \phi_c^{-1},\quad |(\chi_A^2)'\vB|\lesssim A^{-1}B\zeta_A^2,
\end{equation*}
and \eqref{eq:eta_conv}, we get
\[
\bigg|\int \psi_{A,B}' \py z \Opg \left(a'\eps \right)\bigg|
\lesssim \left(\|\py \et \|_{L^2}+B^{-1}\|w\|_{H^1}+A^{-1}B\gar^{-1/2}\|w\|_{H^1}\right)\|w\|_{L^2} .
\]
On the other hand, proceeding as in \eqref{eq:T22_bound}, with $\et$ replaced by $\chi_A\zB  \py^2 z$, and using \eqref{eq:eta_conv}, we have
\[
\bigg|\int \psi_{A,B} \py^2 z \Opg \left(a'\eps \right)\bigg|
\lesssim \left(\|\py^2\et \|_{L^2}+B^{-1}\gar^{-1/2}\|w\|_{H^1}\right)\|w\|_{L^2} .
\]
Then
\begin{equation}\label{eq:S22_bound}
|S_{2,2}|\lesssim |\rho'|\left(\|\py \et \|_{L^2}+\|\py^2\et \|_{L^2}+B^{-1}\gar^{-1/2}\|w\|_{H^1}+A^{-1}B\gar^{-1/2}\|w\|_{H^1}\right)\|w\|_{L^2} .
\end{equation}
Finally, recalling that $|\rho'|\lesssim A^{-1}$ and $A^{-1}B\leq1$, from \eqref{eq:S21_bound}, \eqref{eq:S22_bound} and Young's inequality, we conclude
\begin{equation}\label{eq:S2_bound}
|S_2|\lesssim A^{-1}\left(\|\py \et \|_{L^2}^2+\|\py^2\et \|_{L^2}^2\right)+\left(A^{-1}B\gar^{-2}+B^{-1}\gar^{-1}\right)\|w\|_{H^1}^2 .
\end{equation}

\subsubsection{The commutator term $S_4$}\label{ssec:comm_K}
Recalling $S_4$ in \eqref{eq:dtK_S} and $\Eg$ in \eqref{eq:Eg}, and proceeding as in \eqref{eq:T4_split}, we have
\begin{equation*}
\begin{aligned}
S_4=&~{}-\frac{\gar}2 \int \Opg \left(\psi_{A,B}'\py z+\psi_{A,B}\py^2 z\right) b_1'\py^2 z\\
&~{}+\frac{\gar}2\int \Opg \py \left(\psi_{A,B}'\py z+\psi_{A,B}\py^2 z\right)\left(3b_1'\py z+b_1''z\right).
\end{aligned}
\end{equation*}
We write
\[
\psi_{A,B}'\py z=\chi_A\zB (\chi_A\zB  \py z)+(\chi_A^2)'\vB \py z,\quad \psi_{A,B}\py^2 z=\chi_A\frac{\vB \phi_c}{\zB}(\chi_A\zB  \py^2 z)\phi_c^{-1},
\]
with $|\chi_A\zB|\leq \phi_c^{-1}$ and $|\vB \phi_c\zB^{-1}|\leq \Cst$, see \eqref{eq:eta_pairing}. The boundary-layer term $(\chi_A^2)'\vB \py z$ is bounded by
\begin{equation*}
\|\phi_c(\chi_A^2)'\vB \py z\|_{L^2}\lesssim A^{-1}Be^{-\kk A}\|\zeta_A^2\py z\|_{L^2}\lesssim e^{-\kk A/2}\gar^{-1/2}\|w\|_{H^1}.
\end{equation*}
As in \eqref{eq:Psi_loc}, by \eqref{eq:eta_conv}, \eqref{eq:sech_Opg} and \eqref{eq:sech_Opg_p}, we get
\begin{equation}\label{eq:Phi_loc}
\begin{aligned}
&\big \|\phi_c\Opg \left(\psi_{A,B}'\py z+\psi_{A,B}\py^2 z\right)\big \|_{L^2}\lesssim \big \|\phi_c\left(\psi_{A,B}'\py z+\psi_{A,B}\py^2 z\right)\big \|_{L^2}\\
&\qquad \lesssim \|\py \et \|_{L^2}+\|\py^2\et \|_{L^2}+B^{-1}\gar^{-1/2}\|w\|_{H^1}+e^{-\kk A/2}\gar^{-1/2}\|w\|_{H^1},\\
&\big \|\phi_c\Opg \py \left(\psi_{A,B}'\py z+\psi_{A,B}\py^2 z\right)\big \|_{L^2}\\
&\qquad \lesssim \gar^{-1/2}\left(\|\py \et \|_{L^2}+\|\py^2\et \|_{L^2}+B^{-1}\gar^{-1/2}\|w\|_{H^1}+e^{-\kk A/2}\gar^{-1/2}\|w\|_{H^1}\right).
\end{aligned}
\end{equation}
Then, as for $T_4$, by \eqref{eq:Phi_loc}, \eqref{eq:loc_z} and $\gar \leq1$, we obtain
\begin{equation*}
\begin{aligned}
|S_4|\lesssim &~{}\gar^{1/2} \left(\|\et \|_{L^2}+\|\py \et \|_{H^1}+B^{-1}\gar^{-1/2}\|w\|_{H^1}+e^{-\kk A/2}\gar^{-1}\|w\|_{H^1}\right)^2\\
\lesssim &~{}\gar^{1/2}\left(\|\et \|_{L^2}^2+\|\py \et \|_{H^1}^2\right)+\left(\gar^{-1/2}B^{-2}+\gar^{-3/2}e^{-\kk A}\right)\|w\|_{H^1}^2 .
\end{aligned}
\end{equation*}
Since $\gar \leq1\leq B$ and, for $A$ large, $e^{-\kk A}\leq A^{-1}B$, we conclude
\begin{equation}\label{eq:S4_bound}
|S_4|\lesssim \gar^{1/2}\left(\|\et \|_{L^2}^2+\|\py \et \|_{H^1}^2\right)+\left(A^{-1}B\gar^{-2}+B^{-1}\gar^{-1}\right)\|w\|_{H^1}^2 .
\end{equation}

\subsubsection{The localized term $S_5$}\label{ssec:loc_K}
Recalling $S_5$ in \eqref{eq:S5_def}, by \eqref{eq:eta_pairing} and \eqref{eq:eta_conv}, one has
\[
\|\phi_c\psi_{A,B}\py z\|_{L^2}=\big\|\chi_A\vB \phi_c\zB^{-1}\left(\chi_A\zB  \py z\right)\big\|_{L^2}\lesssim \|\py \et \|_{L^2}+B^{-1}\|w\|_{H^1}.
\]
Then, as for $T_4$, by the Cauchy-Schwarz inequality with the weights $\phi_c$ and $\phi_c^{-1}$, \eqref{eq:loc_z} and $\gar \leq1$, we obtain
\begin{equation*}
\begin{aligned}
|S_5|\lesssim &~{}\|\phi_c\psi_{A,B}\py z\|_{L^2}\left(\|\phi_c^{-1}b_1'\py z\|_{L^2}+\|\phi_c^{-1}b_1''z\|_{L^2}\right)\\
\lesssim &~{}\left(\|\py \et \|_{L^2}+B^{-1}\|w\|_{H^1}\right)\left(\|\et \|_{H^1}+B^{-1}\|w\|_{H^1}+e^{-\kk A/2}\gar^{-1/2}\|w\|_{H^1}\right)\\
\lesssim &~{}\|\et \|_{H^1}^2+\left(B^{-2}+e^{-\kk A}\gar^{-1}\right)\|w\|_{H^1}^2 .
\end{aligned}
\end{equation*}
Since $\gar \leq1\leq B$ and, for $A$ large, $e^{-\kk A}\leq B^{-1}$, we conclude
\begin{equation}\label{eq:S5_bound}
|S_5|\lesssim \|\et \|_{H^1}^2+B^{-1}\gar^{-1}\|w\|_{H^1}^2 .
\end{equation}

\subsubsection{End of the proof of Proposition \ref{prop:dtK}}
Gathering Lemma \ref{lem:der_of_K}, \eqref{eq:S1_cv}, \eqref{eq:TE1_bound}, \eqref{eq:S2_bound}, \eqref{eq:S3_bound}, \eqref{eq:S4_bound} and \eqref{eq:S5_bound}, and using $\|\py \et \|_{L^2}^2+\|\py^2\et \|_{L^2}^2=\|\py \et \|_{H^1}^2$, it follows that
\begin{equation*}
\begin{aligned}
\frac{d}{dt}\mathcal K\leq &~{}-\frac12\int(3(\py^2\et)^2+b_1(\py \et)^2)+|S_E|+|S_2|+|S_3|+|S_4|+|S_5|\\
\leq &~{}-\frac12\int(3(\py^2\et)^2+b_1(\py \et)^2)+C\left(B^{-1}+A^{-1}+\gar^{1/2}\right)\|\py \et \|_{H^1}^2+C\|\et \|_{H^1}^2\\
&~{}+C\left(A^{-1}B\gar^{-2}+B^{-1}\gar^{-1}\right)\|w\|_{H^1}^2\\
\leq &~{}-\frac12\int(3(\py^2\et)^2+b_1(\py \et)^2)+C\left(\delta^{1/2}+\gar^{1/2}\right)\|\py \et \|_{H^1}^2+C\|\et \|_{H^1}^2\\
&~{}+C\gar^{-2}\delta^{1/2}\|w\|_{H^1}^2 .
\end{aligned}
\end{equation*}
In the last inequality we used $A=\delta^{-1}$, $B=\delta^{-1/2}$, see \eqref{eq:A} and \eqref{eq:A2}, and $\gar \leq1$.
This proves \eqref{cota_K}, with $C_3>0$ independent of $\delta$ small and of $\gar \in(0,\gar_1]$, and ends the proof of Proposition \ref{prop:dtK}.

\section{Asymptotic stability}\label{Sec:proof}

In this section we prove Theorem \ref{MT}.

\subsection{Weighted coercivity of $\LL$}\label{Sec:coer}
The quadratic forms in $\et$ and $\py \et$ are coercive by \eqref{eq:wV_pos} and \eqref{eq:coer_K}, and the quadratic form in $w$ of \eqref{cota_I} needs no coercivity argument, see \eqref{eq:V_lower}. Here we prove a weighted coercivity property of $\LL$.

Therefore, a coercivity estimate requiring such an orthogonality could not be used here.
\begin{lem}\label{lem:coer}
Let ${\mu_1}=\min \{3,\bmin \}$. For any $\et \in H^1(\R)$, one has
\begin{equation}\label{eq:coer_eta}
\int(3(\py \et)^2+b_1 \et^2)\geq {\mu_1} \|\et \|_{H^1}^2.
\end{equation}
Moreover, if $\et \in H^2(\R)$, then
\begin{equation}\label{eq:coer_py_eta}
\int(3(\py^2\et)^2+b_1 (\py \et)^2)\geq {\mu_1} \|\py \et \|_{H^1}^2.
\end{equation}
\end{lem}

Here, we can observe condition \eqref{eq:bmin} is only used in the proof of Theorem \ref{MT} to obtain Lemma \ref{lem:coer}, and, as mentioned after the statement of this theorem, this is the point where it may be relaxed. Indeed, it is enough to check that the quadratic form of $-3\py^2+b_1$ is coercive, that is, that there exists $\lambda>0$ such that
\begin{equation}\label{eq:coer_spectral}
\int\left(3(\py v)^2+b_1v^2\right)\geq \lambda\|v\|_{L^2}^2\quad \mbox{for all } v\in H^1(\R).
\end{equation}
Since $b_1$ is bounded, taking $\theta=\frac{\lambda}{2(\lambda+\|b_1\|_{L^\infty})}$, we have
\[
\int\left(3(\py v)^2+b_1v^2\right)\geq \theta\int\left(3(\py v)^2-\|b_1\|_{L^\infty}v^2\right)+(1-\theta)\lambda\int v^2=3\theta\|\py v\|_{L^2}^2+\frac\lambda2\|v\|_{L^2}^2 .
\]
Thus Lemma \ref{lem:coer} holds with $\mu_1$ replaced by $\min\{3\theta,\frac\lambda2\}$, and the rest of the proof does not change. Since $b_1\to\kappa_\pm^2$ as $y\to\pm\infty$, the essential spectrum of $-3\py^2+b_1$ is $[\kappa^2,\infty)$, and \eqref{eq:coer_spectral} holds if and only if this operator has no eigenvalue in $(-\infty,0]$. Under \eqref{eq:bmin}, \eqref{eq:coer_spectral} holds with $\lambda=\bmin$.

\medskip
For $\ell \in(0,1]$, we set
\begin{equation}\label{eq:rhoell}
\rhoell(y)=\sech(\ell \kk y),\quad \mbox{so that}\quad \sech(\kk y)\leq \rhoell \leq1,\quad |\rhoell'|\leq \ell \kk \rhoell .
\end{equation}

\begin{lem}\label{lem:weighted_coer}
There exist $\ell_0=\ell_0(W)\in(0,1]$ and $C=C(W)>0$ such that the following holds. For any $\ell \in(0,\ell_0]$ and any $\eps \in H^1(\R)$ satisfying $\Jap{\eps}{H'}=0$, one has
\begin{equation}\label{eq:weighted_coer}
\int \rhoell \left[\eps^2+(\py \eps)^2\right] \leq C\int \rhoell (M\eps)^2 .
\end{equation}
\end{lem}
\begin{proof}
Let $u=\rhoell^{1/2}\eps \in H^1$. Then
\[
Mu=\rhoell^{1/2}M\eps+(\rhoell^{1/2})'\eps,\quad |(\rhoell^{1/2})'|=\frac12\rhoell^{1/2}|\rhoell'/\rhoell|\leq \frac{\ell \kk}2\rhoell^{1/2},
\]
and therefore
\begin{equation}\label{eq:Mu}
\|Mu\|_{L^2}\leq \|\rhoell^{1/2}M\eps \|_{L^2}+\frac{\ell \kk}2\|u\|_{L^2} .
\end{equation}
Let us estimate the orthogonality defect of $u$. Since $\Jap{\eps}{H'}=0$,
\begin{equation*}
\Jap{u}{H'}=\Jap{\eps}{(\rhoell^{1/2}-1)H'}=\Jap{u}{\rhoell^{-1/2}(\rhoell^{1/2}-1)H'} .
\end{equation*}
Using that $\sech(a)\geq e^{-|a|}$, one has
\[
0\leq1-\rhoell^{1/2}\leq1-e^{-\ell \kk|y|/2}\leq \frac{\ell \kk|y|}2,
\]
and $\rhoell^{-1/2}\leq e^{\ell \kk|y|/2}$. For $\ell \leq1$, by \eqref{Hc'}, we get
\begin{equation*}
\big|\rhoell^{-1/2}(\rhoell^{1/2}-1)H'\big|\leq \frac{\ell \kk}{2}|y|e^{\kk|y|/2}Ce^{-2\kk|y|}\leq C \ell \sech(\kk y),
\quad \mbox{so}\quad |\Jap{u}{H'}|\leq C\ell \|u\|_{L^2} .
\end{equation*}
We write $u=u^\perp+\beta H'$, with $\beta=\Jap{u}{H'}/\|H'\|_{L^2}^2$. Then $|\beta|\|H'\|_{L^2}\leq C\ell \|u\|_{L^2}$ and $\|u^\perp \|_{L^2}\geq(1-C\ell)\|u\|_{L^2}$. Using $MH'=0$, we have $Mu=Mu^\perp$, and by the spectral gap \eqref{eq:gap} we get
\[
\|Mu\|_{L^2}^2=\|Mu^\perp \|_{L^2}^2\geq \lambda_1\|u^\perp \|_{L^2}^2\geq \lambda_1(1-C\ell)^2\|u\|_{L^2}^2 .
\]
Gathering this estimate and \eqref{eq:Mu}, we obtain, for $\ell \leq \ell_0$,
\begin{equation*}
\|\rhoell^{1/2}M\eps \|_{L^2}\geq \left[\sqrt{\lambda_1} (1-C\ell)-\frac{\ell \kk}2\right]\|u\|_{L^2}\geq \frac12\sqrt{\lambda_1} \|u\|_{L^2},
\end{equation*}
and, after squaring,
\begin{equation}\label{eq:weighted_gap}
\int \rhoell(M\eps)^2\geq \frac{\lambda_1}4\int \rhoell \eps^2 .
\end{equation}
Finally, using the identity $\py \eps=M\eps+a\eps$, we get
\[
\int \rhoell(\py \eps)^2\leq2\int \rhoell(M\eps)^2+2\|a\|_{L^\infty}^2\int \rhoell \eps^2,
\]
and \eqref{eq:weighted_coer} follows with $C=(4+8\|a\|_{L^\infty}^2)/\lambda_1+2$.
\end{proof}

\subsection{Transfer of the localized term}
Now we bound the localized term
\[\int \sech(\kk y)\eps^2\]
 of \eqref{cota_I} in terms of $\et$, $\py^2\et$ and $w$.

\begin{lem}\label{lem:transfer}
Let $\ell_0$ be as in Lemma \ref{lem:weighted_coer}. There exist $C_4=C_4(W)>0$ and $\delta_4>0$ such that for any $0<\delta \leq \delta_4$ and any $0<\gar \leq \gar_1$, the following holds. Fix $A$ and $B$ as in \eqref{eq:A} and \eqref{eq:A2}, and assume that \eqref{eq:small} holds, in particular $\Jap{\eps}{H'}=0$. Then, for all $t\geq0$, one has
\begin{equation}\label{eq:transfer}
\int \sech(\kk y) \eps^2 \leq C_4\left(\|\et \|_{L^2}^2+\gar^2 \|\py^2\et \|_{L^2}^2+\delta \|w\|_{H^1}^2\right).
\end{equation}
\end{lem}
\begin{proof}
We take $\delta_4>0$ small enough such that, by \eqref{eq:A} and \eqref{eq:A2},
\begin{equation}\label{eq:B0}
B=\delta^{-1/2}\geq \frac{4}{\ell_0\kk},\quad A=\delta^{-1}\geq \frac{8}{\ell_0\kk},\quad e^{-\frac{\ell_0\kk}{2}A}\leq \delta .
\end{equation}
Let $\varrho=\rhoell$ with $\ell=\ell_0$. Recall that $M\eps=z-\gar \py^2 z$, see \eqref{eq:z_cv_v2}. Using \eqref{eq:rhoell} and Lemma \ref{lem:weighted_coer}, we obtain
\begin{equation}\label{eq:step1}
\begin{aligned}
\int \sech(\kk y)\eps^2\leq &~{}\int \varrho \eps^2\leq C\int \varrho (z-\gar \py^2 z)^2\\
\leq &~{}2C\int \varrho z^2+2C\gar^2\int \varrho (\py^2 z)^2 .
\end{aligned}
\end{equation}
Since $\sech(a)^{1/2}\leq \sqrt2\sech(a/2)$, one has $\varrho^{1/2}\leq \sqrt2\sech(\frac{\ell_0\kk}{2}y)$. Then, by \eqref{eq:sech_split} with $\kk$ replaced by $\ell_0\kk/2$, which holds by \eqref{eq:B0}, and proceeding as in \eqref{eq:loc_z}, we get
\begin{equation}\label{eq:transfer_loc}
\begin{aligned}
\|\varrho^{1/2}z\|_{L^2}\lesssim &~{}\|\et \|_{L^2}+e^{-\frac{\ell_0\kk}{4}A}\|w\|_{H^1},\\
\|\varrho^{1/2}\py^2 z\|_{L^2}\lesssim &~{}\|\py^2\et \|_{L^2}+B^{-1}\gar^{-1/2}\|w\|_{H^1}+e^{-\frac{\ell_0\kk}{4}A}\gar^{-1}\|w\|_{H^1} .
\end{aligned}
\end{equation}
Gathering \eqref{eq:step1} and \eqref{eq:transfer_loc}, it follows that
\begin{equation*}
\begin{aligned}
\int \sech(\kk y)\eps^2\lesssim &~{}\|\et \|_{L^2}^2+\gar^2 \|\py^2\et \|_{L^2}^2+\left(\gar B^{-2}+e^{-\frac{\ell_0\kk}{2}A}\right)\|w\|_{H^1}^2\\
\lesssim &~{}\|\et \|_{L^2}^2+\gar^2 \|\py^2\et \|_{L^2}^2+\delta \|w\|_{H^1}^2 ,
\end{aligned}
\end{equation*}
where in the last inequality we used $\gar \leq1$, \eqref{eq:A2} and \eqref{eq:B0}, which give $\gar B^{-2}+e^{-\frac{\ell_0\kk}{2}A}\leq2\delta$. This proves \eqref{eq:transfer}.
\end{proof}
\begin{cor}\label{cor:mod}
There exists $C_5=C_5(W)>0$ such that, under the assumptions of Lemma \ref{lem:transfer}, one has
\begin{equation}\label{eq:mod_absorb}
|\rho'| \leq  C_5\left(\|\et \|_{L^2}+\gar \|\py^2\et \|_{L^2}+\delta^{1/2} \|w\|_{H^1}\right).
\end{equation}
\end{cor}
\begin{proof}
Direct from \eqref{eq:c'} and \eqref{eq:transfer}.
\end{proof}

\subsection{The three estimates in final form}
We now gather the three virial estimates in a single Lyapunov functional.

Without loss of generality, we can assume $1\leq C_1,C_2,C_3,C_4,C_5$, replacing each $C_i$ by $\max \{C_i,1\}$. We also set
\begin{equation}\label{eq:kappa1}
\kappa_1=\min \{1,\kappa^2\},\quad \mbox{so that}\quad \frac12\int \left(3(\py w)^2+\kappa^2w^2\right)\geq \frac{\kappa_1}2\|w\|_{H^1}^2 .
\end{equation}
Let $0<\gar \leq \gar_1$ and $0<\delta \leq \min \{\delta_1,\delta_2,\delta_3,\delta_4\}$ be such that
\begin{equation}\label{eq:small_dg}
C_2\left(\delta^{1/2}+\gar^{1/2}\right)\leq \frac{{\mu_1}}8,\quad C_3\left(\delta^{1/2}+\gar^{1/2}\right)\leq \frac{{\mu_1}}4 .
\end{equation}
This will follow from the choice of $\gar_0$ and $\delta_5$ in Proposition \ref{prop:Lyap}. Fix $A=\delta^{-1}$ and $B=\delta^{-1/2}$ as in \eqref{eq:A} and \eqref{eq:A2}, and assume \eqref{eq:small}. In particular, $\delta^{1/2}=B^{-1}$, and $\delta\leq B^{-1}$, since $\delta\leq1$ by \eqref{eq:small_dg}, $C_2\geq1$ and $\mu_1\leq3$. Here and below, enlarging them if necessary, we assume $C_1,C_2\geq1$. From Proposition \ref{prop:dtJ}, \eqref{eq:wV_pos} and \eqref{eq:small_dg}, we get
\begin{equation}\label{dt_J_F}
\frac{d}{dt}\mathcal J\leq -\frac{3\mu_1}{8}\|\et \|_{H^1}^2+C_2\gar^{-1}B^{-1}\|w\|_{H^1}^2 .
\end{equation}
From Proposition \ref{prop:dtI}{, \eqref{eq:kappa1}} and Lemma \ref{lem:transfer}, we obtain
\begin{equation}\label{eq:dtI_F}
\begin{aligned}
\frac{d}{dt}\mathcal I\leq &~{} {-\frac{\kappa_1}{2}} \|w\|_{H^1}^2
+C_1|\rho'| \|w\|_{L^2}
+C_4\left(\|\et \|_{L^2}^2+\gar^2\|\py^2\et \|_{L^2}^2\right)\\
&~{} +\left(C_4+C_1\right)\delta \|w\|_{H^1}^2 .
\end{aligned}
\end{equation}
Here and below, $C_4$ stands for $C_1C_4$; the constant $C_5$ of Corollary \ref{cor:mod} is not changed.
In \eqref{eq:dtI_F}, by \eqref{eq:mod_absorb} and Young's inequality,
\[
C_1|\rho'|\|w\|_{L^2}\leq \frac{\kappa_1}{4}\|w\|_{L^2}^2+\frac{2C_1^2C_5^2}{\kappa_1}\left(\|\et \|_{L^2}^2+\gar^2\|\py^2\et \|_{L^2}^2\right)+C_1C_5B^{-1}\|w\|_{H^1}^2 .
\]
Since $\delta\leq B^{-1}$, we obtain
\begin{equation}\label{eq:dtI_sum}
\frac{d}{dt}\mathcal I\leq -\frac{\kappa_1}{4}\|w\|_{H^1}^2+C_1\left(\|\et \|_{L^2}^2+\gar^2\|\py^2\et \|_{L^2}^2\right)+C_1B^{-1}\|w\|_{H^1}^2 .
\end{equation}
Here and below, $C_1$ stands for $C_1+C_4+C_1C_5+\frac{2C_1^2C_5^2}{\kappa_1}$. Finally, from Proposition \ref{prop:dtK}, \eqref{eq:coer_K} and \eqref{eq:small_dg}, we get
\begin{equation}\label{dt_K_F}
\frac{d}{dt}\mathcal K\leq -\frac{\mu_1}{4}\|\py \et \|_{H^1}^2+C_3\|\et \|_{H^1}^2+C_3\gar^{-2}B^{-1}\|w\|_{H^1}^2 .
\end{equation}

\begin{prop}\label{prop:Lyap}
Let $0<\gar_0\leq \gar_1$, depending only on $W$, be such that
\begin{equation}\label{eq:gamma0}
C_2\gar_0^{1/2}\leq \frac{\mu_1}{16},\quad C_3\gar_0^{1/2}\leq \frac{\mu_1}{8}.
\end{equation}
There exists $0<\delta_5\leq \min \{\delta_1,\delta_2,\delta_3,\delta_4\}$ such that for any $0<\delta \leq \delta_5$ the following holds. Fix $A$ and $B$ as in \eqref{eq:A} and \eqref{eq:A2}, assume \eqref{eq:small}, and let
\begin{equation}\label{eq:Hdef}
\mathcal H=\mathcal J+\frac{8C_2}{\kappa_1}\gar_0^{-1}B^{-1}\mathcal I+\frac{64C_1C_2}{\kappa_1\mu_1}\gar_0B^{-1}\mathcal K .
\end{equation}
Then, for all $t\geq0$, one has
\begin{equation}\label{eq:dtH}
\frac{d}{dt}\mathcal H\leq -\frac{C_2}{2}\gar_0^{-1}B^{-1}\left(\|w\|_{H^1}^2+\gar_0^2\|\py \et \|_{H^1}^2\right)-\frac{\mu_1}{4}\|\et \|_{H^1}^2 .
\end{equation}
\end{prop}

\begin{proof}
Let $\delta_5>0$ be small enough so that, for all $0<\delta \leq \delta_5$,
\begin{equation}\label{eq:scale_constraints}
(C_2+C_3)\delta^{1/2}\leq \frac{\mu_1}{16},\quad
\frac{8C_1}{\kappa_1}\left(1+\frac{8C_3}{\mu_1}\right)\delta^{1/2}\leq \frac12,\quad
\frac{8C_1C_2}{\kappa_1}\left(\gar_0^{-1}+\frac{8C_3}{\mu_1}\gar_0\right)\delta^{1/2}\leq \frac{\mu_1}{8}.
\end{equation}
By \eqref{eq:gamma0} and the first condition in \eqref{eq:scale_constraints}, \eqref{eq:small_dg} holds with $\gar=\gar_0$, and \eqref{dt_J_F}, \eqref{eq:dtI_sum} and \eqref{dt_K_F} are available.
As in \cite[Proposition 8.1]{MaMu25}, we add the estimates one by one.

\medskip

\noindent First, gathering \eqref{dt_J_F} and \eqref{eq:dtI_sum}, we get
\begin{equation}\label{eq:dtJI_sum}
\begin{aligned}
\frac{d}{dt}\left(\mathcal J+\frac{8C_2}{\kappa_1}\gar^{-1}B^{-1}\mathcal I\right)\leq &~{}-\frac{3\mu_1}{8}\|\et \|_{H^1}^2+C_2\gar^{-1}B^{-1}\|w\|_{H^1}^2-2C_2\gar^{-1}B^{-1}\|w\|_{H^1}^2\\
&~{}+\frac{8C_1C_2}{\kappa_1}\gar^{-1}B^{-1}\left(\|\et \|_{H^1}^2+\gar^2\|\py \et \|_{H^1}^2\right)+\frac{8C_1C_2}{\kappa_1}\gar^{-1}B^{-2}\|w\|_{H^1}^2\\
=&~{}-C_2\gar^{-1}B^{-1}\left(1-\frac{8C_1}{\kappa_1}B^{-1}\right)\|w\|_{H^1}^2\\
&~{}-\left(\frac{3\mu_1}{8}-\frac{8C_1C_2}{\kappa_1}\gar^{-1}B^{-1}\right)\|\et \|_{H^1}^2+\frac{8C_1C_2}{\kappa_1}\gar B^{-1}\|\py \et \|_{H^1}^2 .
\end{aligned}
\end{equation}

\medskip

\noindent On the other hand, multiplying \eqref{dt_K_F} by $\frac{64C_1C_2}{\kappa_1\mu_1}\gar B^{-1}$, we get
\begin{equation}\label{eq:dtK_sum}
\begin{aligned}
\frac{d}{dt}\left(\frac{64C_1C_2}{\kappa_1\mu_1}\gar B^{-1}\mathcal K\right)\leq &~{}-\frac{16C_1C_2}{\kappa_1}\gar B^{-1}\|\py \et \|_{H^1}^2+\frac{64C_1C_2C_3}{\kappa_1\mu_1}\gar B^{-1}\|\et \|_{H^1}^2\\
&~{}+\frac{64C_1C_2C_3}{\kappa_1\mu_1}\gar^{-1}B^{-2}\|w\|_{H^1}^2 .
\end{aligned}
\end{equation}

\medskip

\noindent Finally, adding \eqref{eq:dtJI_sum} and \eqref{eq:dtK_sum}, by \eqref{eq:Hdef}, the last two conditions in \eqref{eq:scale_constraints} and $C_1\geq1\geq\kappa_1$, we obtain
\[
\begin{aligned}
\frac{d}{dt}\mathcal H\leq &~{}-C_2\gar^{-1}B^{-1}\left(1-\frac{8C_1}{\kappa_1}\left(1+\frac{8C_3}{\mu_1}\right)B^{-1}\right)\|w\|_{H^1}^2\\
&~{}-\left(\frac{3\mu_1}{8}-\frac{8C_1C_2}{\kappa_1}\left(\gar^{-1}+\frac{8C_3}{\mu_1}\gar\right)B^{-1}\right)\|\et \|_{H^1}^2-\frac{8C_1C_2}{\kappa_1}\gar B^{-1}\|\py \et \|_{H^1}^2\\
\leq &~{}-\frac{C_2}{2}\gar^{-1}B^{-1}\left(\|w\|_{H^1}^2+\gar^2\|\py \et \|_{H^1}^2\right)-\frac{\mu_1}{4}\|\et \|_{H^1}^2 ,
\end{aligned}
\]

which is \eqref{eq:dtH}.
\end{proof}

\begin{rem}\label{rem:mkdv_simpl}
For the mKdV potential $W(s)=\frac14(s^2-c)^2$, one has $b_1\equiv2c$, see Remark \ref{rem:cubic}. Then $\Eg\equiv0$, and \eqref{eq:z-eq-v2} reads $\pt z=\mathcal A_cz+\mathcal M_\rho+\mathcal N$, where $\mathcal A_c=-\py^3+2c\py$ is the Airy operator with constant drift. The commutator terms $T_4$ and $S_4$ of Subsections \ref{ssec:comm} and \ref{ssec:comm_K} vanish identically, and so does the localized term $S_5$ of Subsection \ref{ssec:loc_K}, since $b_1'\equiv0$, see \eqref{eq:S5_def}. Therefore, the term with $\gar^{1/2}$ in \eqref{cota_J}, and the term $C_3\|\et \|_{H^1}^2$ and the part $C_3\gar^{1/2}\|\py \et \|_{H^1}^2$ in \eqref{cota_K}, are not present. In the proof of Proposition \ref{prop:Lyap}, the two constraints in \eqref{eq:gamma0} are only used, through \eqref{eq:small_dg}, to absorb the terms with $\gar^{1/2}$, and in this case one may take $\gar_0=\gar_1$. The term $C_3\|\et \|_{H^1}^2$ only enters the last condition in \eqref{eq:scale_constraints}, through the summand $\frac{8C_3}{\mu_1}\gar_0$. However, the third virial estimate is still needed, since $\eps$ is recovered from $M\eps=(1-\gar \py^2)z$, see Lemma \ref{lem:transfer}.
\end{rem}

\subsection{Boundedness and integrability}\label{ssec:bdd}
We now integrate in time the estimate of Proposition \ref{prop:Lyap}.

From now on, we fix $\gar=\gar_0$ as in \eqref{eq:gamma0}, and $0<\delta<\delta_0$. Reducing the constant $\delta_0$ of Theorem \ref{MT1} if necessary, we assume $\delta_0\leq \delta_5$. In particular, Proposition \ref{prop:Lyap} applies, and all the constants below depend only on $W$.

\medskip

Using $|\vA|\leq CA$, see \eqref{eq:vA_prop}, directly from \eqref{eq:def_I} and \eqref{eq:small} we have
\begin{equation*}
|\mathcal I|\leq \frac12 CA \|\eps \|_{L^2}^2\lesssim A\delta^2=\delta .
\end{equation*}
On the other hand, using $|\psi_{A,B}|\leq CB\chi_A^2$, see \eqref{eq:vB_psi_prop}, \eqref{eq:chiA_zA} and \eqref{eq:zA_z}, we get
\[
\begin{aligned}
|\mathcal J|\leq &~{} \frac12 CB\|\zeta_A^2 z\|_{L^2}^2\lesssim B \|w\|_{H^1}^2\lesssim B\delta^2 ,\\
\gar|\mathcal K| \leq &~{} \gar CB\|\zeta_A^2 \py z\|_{L^2}^2\lesssim B \|w\|_{H^1}^2\lesssim B\delta^2 .
\end{aligned}
\]
Since $B=\delta^{-1/2}$, by \eqref{eq:Hdef} we conclude that
\begin{equation*}
\sup_{t\geq0}|\mathcal H(t)|\lesssim B\delta^2+B^{-1}\delta+\delta^2\lesssim \delta^{3/2}=B^{-1}\delta .
\end{equation*}
Integrating \eqref{eq:dtH} on $[0,t]$ and multiplying by $B$, we get
\[
\begin{aligned}
\frac{C_2}{2}\gar^{-1} \int_0^t\left(\|w\|_{H^1}^2+\gar^2\|\py \et \|_{H^1}^2\right) ds+\frac{\mu_1}{4}B\int_0^t\|\et \|_{H^1}^2 ds\leq &~{} B\left(\mathcal H(0)-\mathcal H(t)\right)\\
\leq &~{} 2B\sup_{s\geq0}|\mathcal H(s)|\lesssim \delta ,
\end{aligned}
\]
and then, since $B\geq1$,
\begin{equation}\label{eq:int_w}
\int_0^\infty \left(\|w(s)\|_{H^1}^2+\|\et(s)\|_{H^1}^2+\gar^2\|\py \et(s)\|_{H^1}^2\right) ds\lesssim \delta<\infty .
\end{equation}
Since $\sech^2(\kk y)\leq C\zeta_A^2$, by \eqref{eq:w_py_eps} the local norm of $\eps$ is bounded by $\|w\|_{H^1}$. We conclude
\begin{equation}\label{eq:int_local}
\int_0^\infty \left(\int \sech^2(\kk y)\left(\eps^2+(\py \eps)^2\right) dy\right) ds<\infty ,
\end{equation}
and this proves the first part of \eqref{eq:intro_int}. Furthermore, using \eqref{eq:mod_absorb} and $\delta \leq1$, we get
\begin{equation}\label{eq:rho_int}
|\rho'|^2\lesssim \|\et \|_{L^2}^2+\gar^2\|\py^2\et \|_{L^2}^2+\|w\|_{H^1}^2 ,\quad \mbox{hence}\quad \int_0^\infty|\rho'(s)|^2 ds<\infty .
\end{equation}

\subsection{Local decay along the flow}\label{ssec:localdecay}

Using \eqref{eq:int_local} and \eqref{eq:rho_int}, we now prove the $L^2$ part of \eqref{AS}, following \cite{KMM17,CMPS16}. Let
\be\label{eq:P}
\mathcal P(t)=\int \mu \eps^2(t,y) dy, \mbox{ where } \mu(y)=\sech^2(\kk y) .
\ee
Using \eqref{eq:eps} and integrating by parts as in \eqref{eq:der_of_I}, with $\vA$ replaced by $\mu$, we have
\[
\begin{aligned}
\frac{d}{dt}\mathcal P= &~{}-\int \mu'\left(3(\py \eps)^2+V\eps^2\right)+\int \mu'''\eps^2+2\int \mu H' \Rf[\eps]\\
&~{}-2\int \mu'\left(\eps \left[W'(H+\eps)-W'(H)\right]-\left[W(H+\eps)-W(H)-W'(H)\eps \right]-\frac12V\eps^2\right)\\
&~{}-2\rho'\int \mu \eps H'+\rho'\int \mu'\eps^2 .
\end{aligned}
\]
Since $|\mu'|+|\mu'''|\lesssim \mu$ and $V$ is bounded, the first two terms satisfy
\[
\left\vert-\int \mu'\left(3(\py \eps)^2+V\eps^2\right)+\int \mu'''\eps^2\right\vert\leq  C\int \mu(\eps^2+(\py \eps)^2),
\]
 and by \eqref{eq:cubic_bound}, $|\Rf[\eps]|\lesssim \eps^2$ and \eqref{eq:small}, the next two terms are bounded by $C\int \mu \eps^2$. By the Cauchy-Schwarz inequality and $|\rho'|\lesssim \delta$,
\[
\bigg|2\rho'\int \mu \eps H'\bigg|\lesssim|\rho'|\left(\int \mu \eps^2\right)^{1/2}\leq|\rho'|^2+C\int \mu \eps^2,\quad
\bigg|\rho'\int \mu'\eps^2\bigg|\lesssim \delta \int \mu \eps^2 .
\]
We conclude
\begin{equation*}
\bigg|\frac{d}{dt}\mathcal P(t)\bigg|\lesssim \int \mu \left(\eps^2+(\py \eps)^2\right)+|\rho'|^2 .
\end{equation*}
By \eqref{eq:int_local}, there exists an increasing sequence $t_n\to \infty$ such that $\mathcal P(t_n)\to0$. For $t\geq0$, integrating on $[t,t_n]$ and passing to the limit as $n\to \infty$, we obtain
\[
\mathcal P(t)\lesssim \int_t^\infty \left(\int \mu \left(\eps^2+(\py \eps)^2\right)+|\rho'|^2\right) ds .
\]
By \eqref{eq:int_local} and \eqref{eq:rho_int}, we deduce
\begin{equation}\label{eq:limP}
\lim_{t\to \infty}\int \sech^2(\kk y) \eps^2(t,y) dy=0 .
\end{equation}
Let $I\subset \R$ be a bounded interval. Since $\inf_{y\in I}\sech^2(\kk y)>0$, by \eqref{eq:limP} we get $\|\eps(t)\|_{L^2(I)}\to0$, that is,
\begin{equation*}
\lim_{t\to \infty}\|u(t,\cdot-\rho(t))-H\|_{L^2(I)}=0 ,
\end{equation*}
and this proves the $L^2$ part of \eqref{AS}.

\subsection{Local decay in \texorpdfstring{$H^1$}{H1}}\label{ssec:H1}
In order to obtain the convergence in $H^1_{\rm loc}$, we shall use the local smoothing effect of KdV-type flows \cite{Kato83}, in the form of a localized energy identity for $\eps$. By \eqref{eq:NL},
\[
\LL \eps+\Rf[\eps]=-\py^2 \eps+W'(H+\eps)-W'(H),
\]
and \eqref{eq:eps} reads $\pt \eps=\py(\LL \eps+\Rf[\eps])-\rho'(H'+\py \eps)$. Notice that $|W'(H+\eps)-W'(H)|\lesssim|\eps|$ and $|\py(W'(H+\eps)-W'(H))|\lesssim|\py \eps|+|\eps| H'$, since
\[
\py \left(W'(H+\eps)-W'(H)\right)=W''(H+\eps)\py \eps+\left(W''(H+\eps)-W''(H)\right)H'.
\]
We also have
\begin{equation*}
|H'|+|H''|+|V'|\lesssim e^{-2\kk|y|}\leq \mu,
\end{equation*}
where, as above, $\mu=\sech^2(\kk y)$.

\begin{lem}\label{lem:kato}
Under the assumptions of Theorem \ref{MT}, one has
\[
\int_0^\infty  \int \sech^2(\kk y) (\py^2\eps)^2(t,y) dy dt<\infty .
\]
\end{lem}
\begin{proof}
Let $\phi(y)=\tanh(\kk y)$, which satisfies $\phi'=\kk \mu$ and $|\phi''|\leq2\kk \phi'$, and consider the modified energy associated to $\eps$, localized by $\phi$,\begin{equation*}
\mathcal G(t)=\int \phi \left(\frac12(\py \eps)^2+W(H+\eps)-W(H)-W'(H)\eps \right)dy .
\end{equation*}
Since $|W(H+\eps)-W(H)-W'(H)\eps|\lesssim \eps^2$ and $|\phi|\leq1$, from \eqref{eq:small} we get $\sup_{t\geq0}|\mathcal G(t)|\lesssim \delta^2$.  By \eqref{eq:NL}, the first derivative of $\mathcal G$ with respect of time is given by
\[
\begin{aligned}
\frac{d}{dt}\mathcal G= &~{}\int\left(\phi(\LL \eps+\Rf[\eps])-\phi'\py \eps\right) \py(\LL \eps+\Rf[\eps])\\
&~{}-\rho'\int\left(\phi(\LL \eps+\Rf[\eps])-\phi'\py \eps\right)(H'+\py \eps) .
\end{aligned}
\]
For the first term, integrating by parts,
\begin{equation*}
\begin{aligned}
\int \phi (\LL \eps+\Rf[\eps]) \py(\LL \eps+\Rf[\eps])= &~{}-\frac12\int \phi'(\LL \eps+\Rf[\eps])^2,\\
-\int \phi'\py \eps \py(\LL \eps+\Rf[\eps])= &~{}\int(\phi''\py \eps+\phi'\py^2 \eps)\left(-\py^2 \eps+W'(H+\eps)-W'(H)\right),
\end{aligned}
\end{equation*}
so that
\[
\begin{aligned}
\int\left(\phi(\LL \eps+\Rf[\eps])-\phi'\py \eps\right) \py(\LL \eps+\Rf[\eps])= &~{}-\frac12\int \phi'(\LL \eps+\Rf[\eps])^2-\int \phi'(\py^2 \eps)^2-\int \phi''\py \eps \py^2 \eps\\
&~{}+\int(\phi''\py \eps+\phi'\py^2 \eps)\left(W'(H+\eps)-W'(H)\right) .
\end{aligned}
\]
The first term on the right-hand side is nonpositive. Using $|\phi''|\leq2\kk \phi'$, $|W'(H+\eps)-W'(H)|\lesssim|\eps|$ and the Cauchy-Schwarz inequality, the last two terms are bounded by
\begin{equation*}
\frac12\int \phi'(\py^2 \eps)^2+C\int \mu(\eps^2+(\py \eps)^2).
\end{equation*}
Concerning the modulation term, from $\LL H'=0$ we have
\[
\int \phi H'\LL \eps=\int \LL(\phi H') \eps=-\int(\phi''H'+2\phi'H'')\eps .
\]
 Also, a direct computation gives
\begin{equation}\label{eq:Rcal}
\py \left[W(H+\eps)-W(H)-W'(H)\eps \right]={\left(W'(H+\eps)-W'(H)\right)}\py \eps+H' \Rf[\eps],
\end{equation}
and integrating by parts, we get
\begin{equation*}
\int \phi {(\LL \eps+\Rf[\eps])}\py \eps=\frac12\int \phi'(\py \eps)^2-\int \phi'\left[W(H+\eps)-W(H)-W'(H)\eps \right]-\int \phi H' \Rf[\eps].
\end{equation*}
These terms, and also $\int \phi H'\Rf[\eps]$ and $\int \phi'\py \eps(H'+\py \eps)$, are bounded by $C(\int \mu \eps^2)^{1/2}+C\int \mu(\eps^2+(\py \eps)^2)$. Thus, since $|\rho'|\leq1$,
\[
\bigg|\rho'\int{\left(\phi(\LL \eps+\Rf[\eps])-\phi'\py \eps\right)}(H'+\py \eps)\bigg|\lesssim|\rho'|^2+\int \mu(\eps^2+(\py \eps)^2) .
\]
Gathering the previous estimates, it follows that

\begin{equation*}
\begin{aligned}
\frac{d}{dt}\mathcal G= &~{}-\frac12\int \phi'(\LL \eps+\Rf[\eps])^2-\int \phi'(\py^2 \eps)^2-\int \phi''\py \eps \py^2 \eps\\
&~{}+\int(\phi''\py \eps+\phi'\py^2 \eps)\left(W'(H+\eps)-W'(H)\right)-\rho'\int\left(\phi(\LL \eps+\Rf[\eps])-\phi'\py \eps\right)(H'+\py \eps)\\
\leq &~{}-\int \phi'(\py^2 \eps)^2+\frac12\int \phi'(\py^2 \eps)^2+C\int \mu(\eps^2+(\py \eps)^2)+C|\rho'|^2\\
= &~{}-\frac{\kk}2\int \mu (\py^2 \eps)^2+C\int \mu(\eps^2+(\py \eps)^2)+C|\rho'|^2 ,
\end{aligned}
\end{equation*}
since $\phi'=\kk \mu$.
Integrating on $[0,T]$, using $\sup|\mathcal G|\lesssim \delta^2$, \eqref{eq:int_local} and \eqref{eq:rho_int}, and letting $T\to \infty$, the lemma follows.

\medskip

The previous computations are justified by a standard density argument.
\end{proof}

\begin{proof}[End of the proof of Theorem \ref{MT}]
Let $\mu$ as in \eqref{eq:P} and
\[\mathcal P_1(t)=\int \mu (\py \eps)^2(t,y) dy.\]
One has
\begin{equation*}
\frac{d}{dt}\mathcal P_1=-2\int(\mu'\py \eps+\mu \py^2 \eps)\left(\py(\LL \eps+\Rf[\eps])-\rho'(H'+\py \eps)\right) ,
\end{equation*}
where
\[
\begin{aligned}
-2\int \mu \py^2 \eps \py(\LL \eps+\Rf[\eps])= &~{}2\int \mu \py^2 \eps \py^3 \eps-2\int \mu \py^2 \eps \py\left(W'(H+\eps)-W'(H)\right)\\
= &~{}-\int \mu'(\py^2 \eps)^2-2\int \mu \py^2 \eps \py\left(W'(H+\eps)-W'(H)\right),
\end{aligned}
\]
and
\begin{equation*}
-2\int \mu'\py \eps \py(\LL \eps+\Rf[\eps])=2\int(\mu''\py \eps+\mu'\py^2 \eps)\left(-\py^2 \eps+W'(H+\eps)-W'(H)\right).
\end{equation*}
By Lemma \ref{lem:kato}, $\py^2 \eps \in L^2((0,\infty)\times \R;\mu dy dt)$, and these computations are justified by regularizing $\eps$ with the mollifier $J_h$ of Appendix \ref{app:cauchy}, since $\int \mu (J_hg)^2\leq e^{2\kk}\int \mu g^2$ for $h\in(0,1]$, and letting $h\to0$. Since $|\mu'|+|\mu''|\lesssim \mu$, $|W'(H+\eps)-W'(H)|\lesssim|\eps|$ and $|\py(W'(H+\eps)-W'(H))|\lesssim|\py \eps|+|\eps|H'$, we get, for all $0\leq s<t$,
\[
|\mathcal P_1(t)-\mathcal P_1(s)|\lesssim \int_s^t \left(\int \mu\big[ (\py^2 \eps)^2+(\py \eps)^2)+\eps^2\big]+ |\rho'|^2 \right) d\tau .\]
By \eqref{eq:int_local}, there exists an increasing sequence $t_n\to \infty$ such that $\mathcal P_1(t_n)\to0$. For $t\geq0$, using the previous inequality on $[t,t_n]$ and passing to the limit as $n\to \infty$, we obtain
\[
\mathcal P_1(t)\lesssim \int_t^\infty \left(\int \mu\big[ (\py^2 \eps)^2+(\py \eps)^2+\eps^2)\big]+ |\rho'|^2 \right) ds .
\]
By Lemma \ref{lem:kato}, \eqref{eq:int_local} and \eqref{eq:rho_int}, we deduce $\lim_{t\to \infty}\mathcal P_1(t)=0$. Together with \eqref{eq:limP}, we conclude that $\|\eps(t)\|_{H^1(I)}\to0$ for any bounded interval $I$. This proves \eqref{AS}. Finally, \eqref{eq:intro_int} follows from \eqref{eq:int_local}, \eqref{eq:rho_int} and Lemma \ref{lem:kato}. This concludes the proof of Theorem \ref{MT}.
\end{proof}

\begin{rem}[Internal modes]\label{rem:internal}
For the mKdV potential $W(s)=\frac14(s^2-c)^2$, one has $H(y)=\sqrt c\tanh(\kk y)$, with $\kk=\sqrt{c/2}$, and $\LL=-\py^2+2c-3c\sech^2(\kk y)$ is the P\"oschl-Teller operator with $\ell=2$, whose spectrum is
\begin{equation*}
\sigma(\LL)=\left \{0,\frac{3c}2\right \}\cup[2c,\infty),
\end{equation*}
with eigenfunctions $\sech^2(\kk y)$ for $0$ and $\sech(\kk y)\tanh(\kk y)$ for $\frac{3c}2$. Thus $\lambda_1=\frac{3c}2$ and $\LL$ has one internal mode. Let now $W=W_{p,c}$ be the power potential of Subsection \ref{ssec:powers}.
We check that, for $p\in \{4,5\}$, the operator $\LL$ has an eigenvalue in $(0,\kappa^2)$, where $\kappa^2=(p-1)c$. The function $H''=W'(H)\in H^1(\R)$ is odd, so that it is orthogonal to $\ker \LL=\mathrm{span}\{H'\}$, and differentiating \eqref{eq:Hcprofile} twice we get $\LL H''=-W'''(H)(H')^2$. Now we use $s=H(y)$ as a new variable. Recalling that $H'=\sqrt{2W(H)}$ and that $W$ is even, we obtain
\begin{equation*}
\Jap{(\LL-\kappa^2)H''}{H''}=2\int_0^{\hs}|W'(s)|\left(2W(s)W'''(s)-\kappa^2|W'(s)|\right)\frac{ds}{\sqrt{2W(s)}} .
\end{equation*}
By scaling, we can assume $c=1$, and then $\hs=1$. In this case, the inequality $2WW'''<\kappa^2|W'|$ on $(0,1)$ reads
\[
(1-s)(8s^5+8s^4+8s^3-7s^2-7s+5)>0\quad (p=4),\qquad 2(1-s^2)(5s^6+5s^4-7s^2+3)>0\quad (p=5).
\]
For $p=5$ the last factor is $5s^6+(5r^2-7r+3)$, $r=s^2$, and the discriminant of $5r^2-7r+3$ is negative. For $p=4$ we write $s=(1+x)^{-1}$, $x>0$, and the last factor becomes $(1+x)^{-5}(5x^5+18x^4+15x^3-5x^2+15)$, where $15x^3-5x^2+15>0$. Hence $\Jap{(\LL-\kappa^2)H''}{H''}<0$, and the min-max principle on odd functions gives an eigenvalue of $\LL$ in $(0,\kappa^2)$ with odd eigenfunction. It is not zero, since $\LL \geq0$ and the kernel is spanned by the even function $H'$. An eigenfunction of $\LL$ is not a mode of the linearized flow $\py \LL$. Indeed, consider the linear conjugated flow
\begin{equation*}
\pt z=\left(-\py^3+\frac12(b_1\py+\py b_1)\right)z.
\end{equation*}
Applying Lemma \ref{lem:der_of_J} to this flow with the weight $\vB$ (without the cut-off $\chi_A$), for which $\vB'=\zB^2>0$ on $\R$ and $|\vB'''|\leq CB^{-1}\zB^2$ by \eqref{eq:z11}, we get
\[
\begin{aligned}
\frac{d}{dt}\frac12\int \vB z^2 = &~{} -\frac12\int \zB^2\left(3(\py z)^2+b_1z^2\right)+\frac12\int \vB'''z^2\\
\leq &~{} -\frac14\int \zB^2\left(3(\py z)^2+\bmin z^2\right)
\end{aligned}
\]
for $B\geq B(W)$ large. Consequently, this flow has no nontrivial time-periodic solution $z\in C(\R;H^3(\R))$.
\end{rem}

\section{Applications}\label{Sec:appl}

In this section we apply Theorem \ref{MT} and Corollary \ref{cor:lab} to several models, following \cite[\S5]{KMMV21}. For each model, we give the potential $W$, we check \ref{W1}-\ref{W3} directly on $W$, and we prove \eqref{eq:bmin}. By Lemma \ref{lem:bW}$(i)$, $\bW$ extends continuously to $[\zeta_-,\zeta_+]$ with $\bW(\zeta_\pm)=W''(\zeta_\pm)>0$, so that \eqref{eq:bmin} holds if and only if $\bW>0$ on $(\zeta_-,\zeta_+)$.

In all the examples except one, we prove \eqref{eq:bmin} in one of the following three ways.
\begin{enumerate}[label=(\roman*)]
\item $\bW$ is constant, see Lemma \ref{lem:bW}$(iii)$.
\item The minimum of $\bW$ is attained at an endpoint, so that $\bmin=\min\{W''(\zeta_-),W''(\zeta_+)\}$.
\item $\zeta_-=-\zeta_+$, $W$ is even, and the minimum of $\bW$ is attained at $s=0$, so that $\bmin=\bW(0)=-2W''(0)$ by \eqref{eq:bW}.
\end{enumerate}
In case (iii), for \eqref{eq:gkdv_lab} with $f'(0)=0$, \eqref{eq:W_f} implies $W''(0)=-c$, so that $\bmin=2c$, and \eqref{eq:bmin} holds if and only if $c>0$, that is, if the kink travels to the left.

The exception is a family of double sine-Gordon potentials in Subsection \ref{ssec:compare}, where we only bound $\bW$ from below.

In the following examples, we check that Theorem \ref{MT} or Corollary \ref{cor:lab} applies. Let us start with the nonlinearities for which $\bW$ is constant, that is, the mKdV and Gardner equations.

\subsection{The mKdV and Gardner equations}
The quadratic-cubic nonlinearity $f(v)=av^3+bv^2$, with $a>0$ and $b\in\R$, gives the Gardner equation, which models internal waves of large amplitude in two-layer fluids \cite{Ka12}. For $a=1$ and $b=0$ it is the defocusing mKdV equation. For any $\ell>0$, this equation has the kink $H(x+ct)$ with
\begin{equation}\label{eq:gardner_data}
c=a\ell^2-\frac{b^2}{3a},\quad \zeta_\pm=-\frac b{3a}\pm\ell,\quad W(s)=\frac a4\left(\left(s+\frac b{3a}\right)^2-\ell^2\right)^2,
\end{equation}
and
\begin{equation*}
H(y)=-\frac b{3a}+\ell\tanh\left(\sqrt{\frac a2}\,\ell y\right).
\end{equation*}
These are all its kinks. Indeed, by \eqref{eq:W_f}, the potential of a kink connecting $\zeta_-<\zeta_+$ is a polynomial of degree four, with leading coefficient $\frac a4$, coefficient $\frac b3$ of $s^3$ and coefficient $-\frac c2$ of $s^2$, which vanishes together with its derivative at $\zeta_\pm$. Then $W(s)=\frac a4(s-\zeta_-)^2(s-\zeta_+)^2$, and comparing these coefficients we obtain \eqref{eq:gardner_data}, with $\ell=\frac12(\zeta_+-\zeta_-)$. Conversely, for $W$ and $c$ as in \eqref{eq:gardner_data}, $W'(s)-f(s)+cs$ is constant.

The potential is a polynomial and $W''(\zeta_\pm)=2a\ell^2>0$, so that \ref{W1}-\ref{W3} hold. Here $\sqrt W$ is a quadratic polynomial on $(\zeta_-,\zeta_+)$, and by Lemma \ref{lem:bW}$(iii)$ with $\alpha^2=\frac a4$ and $\zeta_+-\zeta_-=2\ell$ we have
\begin{equation*}
\bW\equiv2a\ell^2=\bmin .
\end{equation*}
Then \eqref{eq:bmin} holds for every kink, and Corollary \ref{cor:lab} applies.
\begin{prop}[mKdV and Gardner equations]\label{prop:gardner}
Let $f(v)=av^3+bv^2$, with $a>0$ and $b\in\R$. Then every kink of \eqref{eq:gkdv_lab} is asymptotically stable.
\end{prop}
For the mKdV equation, \eqref{eq:gardner_data} reads $c=\ell^2$ and $W(s)=\frac14(s^2-c)^2$, and Proposition \ref{prop:gardner} recovers \cite[Corollary~4.4]{MV03}, see Remark \ref{rem:cubic}. For the Gardner equation, the change of unknown $v\mapsto v+\frac b{3a}$, followed by a Galilean transformation, sends it to the defocusing mKdV equation \cite[Section~I]{Ka12}, so that the asymptotic stability of its kinks also follows from \cite[Corollary~4.4]{MV03}.

\subsection{Power nonlinearities}\label{ssec:powers}
Now we consider the power nonlinearities $f(v)=|v|^{p-1}v$, $p>1$, of the generalized KdV equations \cite{Kato83,KPV93}, with the defocusing sign, which include the mKdV equation for $p=3$. Let $c>0$. The potential \eqref{eq:W_f}, normalized by $W(\zeta_\pm)=0$, is
\begin{equation}\label{eq:Wpc}
W_{p,c}(s)=\frac{|s|^{p+1}}{p+1}-\frac c2 s^2+\frac{p-1}{2(p+1)} c^{\frac{p+1}{p-1}},\quad \zeta_\pm=\pm \hs,\quad \hs=c^{\frac1{p-1}} .
\end{equation}
This potential is even and nonnegative, its zeros are $\pm \hs$, and
\begin{equation*}
W_{p,c}''(\pm \hs)=(p-1)c,\qquad \bW(0)=-2W_{p,c}''(0)=2c .
\end{equation*}
For $p\geq3$ it is of class $C^4$, since
\begin{equation*}
W_{p,c}^{(4)}(s)=p(p-1)(p-2)|s|^{p-3}
\end{equation*}
is continuous, and \ref{W3}(b) holds since it is even. Then \ref{W1}-\ref{W3} hold for $p\geq3$. For $p\neq3$ the function $\bW$ is not constant, and $\bmin$ is obtained from the following bounds.
\begin{lem}\label{lem:b1}
Let $p>1$, $c>0$ and $W=W_{p,c}$. Then $\bW$ is an even function on $(-\hs,\hs)$ and
\begin{equation}\label{eq:b1pos_powers}
\min \{2,p-1\} c\ \leq \ \bW(s)\ \leq \ \max \{2,p-1\} c\quad \mbox{for all }s\in(-\hs,\hs) .
\end{equation}
\end{lem}

\begin{proof}
\noindent {\it Reduction to $c=1$.} By scaling, one has
\begin{equation*}
W_{p,c}(s)=c^{\frac{p+1}{p-1}}W_{p,1}(s/\hs),\quad \mbox{and then}\quad \bW_{p,c}(s)=c \bW_{p,1}(s/\hs).
\end{equation*}
Therefore, we can assume $c=1$ and $\hs=1$. Since $W$ is even, $\bW$ is even. For $s\in[0,1]$, we have
\[
W(s)=\frac{p-1}{2(p+1)}-\frac{s^2}2+\frac{s^{p+1}}{p+1},\quad W'(s)=s\left(s^{p-1}-1\right),\quad W''(s)=ps^{p-1}-1 .
\]
Notice that $W(1)=W'(1)=0$ and $W'<0$ on $(0,1)$, so that $W>0$ on $[0,1)$. For $p=3$ one has $W(s)=\frac14(1-s^2)^2$ and $\bW\equiv2$, see Remark \ref{rem:integrable}, and \eqref{eq:b1pos_powers} holds. From now on, we assume $p\neq3$. Since $\bW$ is even and $\bW(0)=2$, it is enough to consider $s\in(0,1)$. By \eqref{eq:bW}, for $\beta\in\R$ one has
\begin{equation*}
\bW-\beta=\frac{F_\beta}{2W},\qquad F_\beta=3(W')^2-4WW''-2\beta W,
\end{equation*}
so that the sign of $\bW-\beta$ is the sign of $F_\beta$. We take $\beta=p-1$ and $\beta=2$.

\medskip

\noindent {\it The bound with $\beta=p-1$.} Using $W''-(p-1)=p(s^{p-1}-1)$ and $W'''=p(p-1)s^{p-2}$, we have
\begin{equation*}
F_{p-1}'=2W'\left(W''-(p-1)\right)-4WW'''=2ps\Lambda,\quad \mbox{where}\quad \Lambda(s)=\left(s^{p-1}-1\right)^2-2(p-1)s^{p-3}W(s).
\end{equation*}
Now, we compute
\begin{equation*}
\begin{aligned}
\Lambda'(s)= &~{}2(p-1)s^{p-2}\left(s^{p-1}-1\right)-2(p-1)s^{p-2}\left(s^{p-1}-1\right)-2(p-1)(p-3)s^{p-4}W\\
= &~{}-2(p-1)(p-3)s^{p-4}W .
\end{aligned}
\end{equation*}
Since $W>0$ on $(0,1)$ and $\Lambda(1)=0$, $\Lambda$ has the sign of $p-3$ on $(0,1)$, and so does $F_{p-1}'$. Since $F_{p-1}(1)=0$, $F_{p-1}$ has the sign of $3-p$ on $(0,1)$. Therefore, $\bW-(p-1)$ has the sign of $3-p$ on $(0,1)$.

\medskip

\noindent {\it The bound with $\beta=2$.} Using $W''+1=ps^{p-1}$, we have
\begin{equation*}
F_2=3(W')^2-4W(W''+1)=3s^2\left(s^{p-1}-1\right)^2-4ps^{p-1}W=3s^2\Lambda+2(p-3)s^{p-1}W .
\end{equation*}
On $(0,1)$, the two terms of the right-hand side have the sign of $p-3$, and so does $\bW-2$. Therefore, $\bW$ lies strictly between $2$ and $p-1$ on $(0,1)$. This ends the proof of \eqref{eq:b1pos_powers}.
\end{proof}

Recall that $\bW(0)=2c$. Then, by \eqref{eq:b1pos_powers}, for $p\geq3$ we have
\begin{equation*}
\bmin=\min \{2,p-1\}c=2c>0 .
\end{equation*}
Thus the minimum of $\bW$ is attained at the center $s=0$, and Corollary \ref{cor:lab} applies.
\begin{prop}[Power nonlinearities]\label{prop:powers}
Let $p\geq3$ and $c>0$. Then the kink $H(x+ct)$ of \eqref{eq:gkdv_lab} with $f(v)=|v|^{p-1}v$ is asymptotically stable.
\end{prop}

For $p=3$, Proposition \ref{prop:powers} is contained in Proposition \ref{prop:gardner}. For $p>3$, it answers in $H^1_{\rm loc}$ the question left open in \cite[p.~751]{MV03}.
\begin{rem}[On the range of $p$]\label{rem:p}
For $1<p<3$, condition \eqref{eq:bmin} still holds, since $\bmin\geq\min \{2,p-1\} c>0$ by Lemma \ref{lem:b1}, but $W_{p,c}$ is not of class $C^4$ near $s=0$. Recall that the kink takes the value $s=0$ only at $y=0$, where $H'(0)\ne0$. This lack of regularity affects three parts of the proof.

$(i)$ For $p\neq2$, the coefficient $b_1=\bW(H)$ satisfies $b_1''(y)\sim|y|^{p-3}$ as $y\to0$, so that $b_1''\in L^2_{\rm loc}$ for $p>\frac52$ and $b_1''\in L^1_{\rm loc}$ for $p>2$. For $p>\frac52$, in the commutator $\Eg$ and in the localized terms of the second and third virial estimates, $b_1''$ can then be multiplied by $z$ or $\py z$, which belong to $L^\infty$ since $z\in H^2\subset C^1$. For $2<p\leq \frac52$, one keeps $S_5$ in the form it has before the last integration by parts of Lemma \ref{lem:der_of_K}. In that form one needs $b_1'\in L^\infty$ and a second derivative of $z$.

$(ii)$ The Taylor bounds on the nonlinear terms are weaker. The first virial estimate only uses $W\in C^3$, see Lemma \ref{lem:der_of_I}. In the second virial estimate, the bound $|W''(H+\eps)-W''(H)-W'''(H)\eps|\lesssim \eps^2$, which gives the term $\eps^2|H'|$ in \eqref{Rf}, becomes $\lesssim|\eps|^{p-1}$, and this bound is still sufficient to make these terms small.

$(iii)$ The Cauchy theory of Proposition \ref{prop:LWP} must be revisited. Notice that $W_{p,c}''$ is still Lipschitz on bounded sets for $p>2$.

We do not consider the range $2\leq p<3$ here. The range $1<p<2$ requires a different treatment of the nonlinear term, since $f''$ is unbounded at $0$ and the bound $|\Rf[\eps]|\lesssim \eps^2$ does not hold uniformly.
\end{rem}

\subsection{Cubic-quintic nonlinearities}\label{ssec:cq}
The cubic-quintic nonlinearity gives the (2+4) KdV equation, which describes internal waves in a three-layer fluid whose upper and lower layers have equal depth \cite{KKSPR11,KP22}. After a Galilean transformation, which removes the linear transport term, a scaling, and the reflection $x\mapsto-x$ if the dispersion coefficient is negative, this equation takes the form \eqref{eq:gkdv_lab} with $f(v)=av^5-bv^3$, $a,b\neq0$.
For $a>0$, the following result describes all its kinks whose potential satisfies \ref{W1}-\ref{W2}.

\begin{prop}[Cubic-quintic nonlinearities]\label{prop:cq}
Let $f(v)=av^5-bv^3$, with $a>0$ and $b\in\R$, and let $v(t,x)=H(x+ct)$ be a kink of \eqref{eq:gkdv_lab} connecting $\zeta_-<\zeta_+$ such that the potential \eqref{eq:W_f}, normalized by $W(\zeta_\pm)=0$, satisfies \ref{W1}-\ref{W2}. Then, up to replacing $W(s)$ by $W(-s)$, which is the potential of the kink $-H(-\,\cdot)$ of the same equation, one of the following holds.
\begin{enumerate}[label=(\roman*)]
\item $\zeta_-=-\zeta_+$, $\zeta_+^2>\frac{3b}{4a}$, $c=a\zeta_+^4-b\zeta_+^2$, and
\[
W(s)=\frac a6\left(s^2-\zeta_+^2\right)^2\left(s^2+2\zeta_+^2-\frac{3b}{2a}\right).
\]
Moreover, the minimum of $\bW$ is attained at $s=0$, and $\bmin=2c$. In particular, \eqref{eq:bmin} holds if and only if $\zeta_+^2>\frac ba$.
\item $b>0$, $0\leq\zeta_-<\zeta_+$, $2\zeta_-^2+\zeta_-\zeta_++2\zeta_+^2=\frac{3b}{2a}$, $c<0$, and
\[
W(s)=\frac a6(s-\zeta_-)^2(s-\zeta_+)^2\left((s+\zeta_-+\zeta_+)^2+\zeta_-\zeta_+\right).
\]
Moreover, $\bW$ is increasing on $(\zeta_-,\zeta_+)$, so that its minimum is attained at $\zeta_-$, and
\[
\bmin=W''(\zeta_-)=\frac a3(\zeta_+-\zeta_-)^2(\zeta_++\zeta_-)(\zeta_++4\zeta_-)>0.
\]
\end{enumerate}
Conversely, each potential in (i) and (ii) is given by \eqref{eq:W_f}, and it satisfies \ref{W1}-\ref{W3}. In particular, the kinks in (ii), and the kinks in (i) with $c>0$, are asymptotically stable.
\end{prop}
\begin{proof}
By \eqref{eq:W_f}, $W$ is a polynomial of degree six, with leading coefficient $\frac a6$, coefficient $-\frac b4$ of $s^4$, and no terms of degree five and three. Since $W(\zeta_\pm)=W'(\zeta_\pm)=0$, $W$ is the product of $(s-\zeta_-)^2(s-\zeta_+)^2$ and a quadratic polynomial with leading coefficient $\frac a6$. The absence of the term of degree five shows that this quadratic polynomial is $\frac a6\big((s+\zeta_-+\zeta_+)^2+\zeta_-\zeta_+\big)$ plus a constant. Then the coefficient of $s^3$ in $W$ is $-2(\zeta_-+\zeta_+)$ times this constant, and it vanishes. The kink $-H(-\,\cdot)$ connects $-\zeta_+$ to $-\zeta_-$, and since $f$ is odd, it solves the profile equation with the same $c$, so that its potential is $W(-s)$. Thus we may assume $\zeta_-+\zeta_+\geq0$.

If $\zeta_-+\zeta_+=0$, the coefficient of $s^4$ determines this constant, and $W$ is as in (i). Since $W>0$ on $(-\zeta_+,\zeta_+)$, the last factor is positive at $s=0$, that is, $\zeta_+^2>\frac{3b}{4a}$. Then $W\geq0$ on $\R$, and
\begin{equation*}
W''(\pm\zeta_+)=2\zeta_+^2(2a\zeta_+^2-b)>0,\qquad c=\frac{f(\zeta_+)}{\zeta_+}=a\zeta_+^4-b\zeta_+^2.
\end{equation*}
Since $W'(0)=0$ and $W''(0)=f'(0)-c=-c$, one has $\bW(0)=2c$.
Set $\vartheta=2\zeta_+^2-\frac{3b}{2a}>0$. On $(-\zeta_+,\zeta_+)$ we have $\sqrt W=\sqrt{a/6}\,(\zeta_+^2-s^2)\sqrt{s^2+\vartheta}$, and a direct computation gives
\[
{\left(\sqrt W\right)'''(s)=-3\sqrt{\frac a6}\ \frac{s\left(2s^4+5\vartheta s^2+4\vartheta^2+\vartheta\zeta_+^2\right)}{\left(s^2+\vartheta\right)^{5/2}}.}
\]
Then $s\left(\sqrt W\right)'''(s)\leq0$ on $(-\zeta_+,\zeta_+)$, and Lemma \ref{lem:bW}$(v)$ with $\zeta_0=0$ gives $\bmin=\bW(0)=2c$. This is (i).

If $\zeta_-+\zeta_+>0$, this constant is zero, and $W$ is as in (ii). The minimum of the quadratic factor is $\frac a6\zeta_-\zeta_+$. If $\zeta_-\zeta_+<0$, this factor has two simple real zeros, which are zeros of odd order of $W$, and $W$ changes sign, a contradiction with \ref{W1}. Therefore $\zeta_-\zeta_+\geq0$, and $0\leq\zeta_-<\zeta_+$. The coefficient of $s^4$ gives $2\zeta_-^2+\zeta_-\zeta_++2\zeta_+^2=\frac{3b}{2a}$, so that $b>0$. Moreover, $W>0$ on $(\zeta_-,\zeta_+)$,
\begin{equation*}
W''(\zeta_\pm)=\frac a3(\zeta_+-\zeta_-)^2(\zeta_++\zeta_-)(\zeta_\mp+4\zeta_\pm)>0,
\end{equation*}
and
\[
c=\frac{f(\zeta_+)-f(\zeta_-)}{\zeta_+-\zeta_-}=-\frac a3\left(\zeta_-^4+3\zeta_-^3\zeta_++7\zeta_-^2\zeta_+^2+3\zeta_-\zeta_+^3+\zeta_+^4\right)<0.
\]
On $(\zeta_-,\zeta_+)$ we have $\sqrt W=\sqrt{a/6}\,(s-\zeta_-)(\zeta_+-s)\left((s+\zeta_-+\zeta_+)^2+\zeta_-\zeta_+\right)^{1/2}$, and a direct computation shows that
\begin{equation*}
\begin{aligned}
\left(\sqrt W\right)'''(s)= &~{}-\frac{3\sqrt{a/6}}{\left((s+\zeta_-+\zeta_+)^2+\zeta_-\zeta_+\right)^{5/2}}\Big[2(s+\zeta_-+\zeta_+)^5+3\zeta_-^2\zeta_+^2s\\
&~{}+\zeta_-\zeta_+(s+\zeta_-+\zeta_+)\left(5(s+\zeta_-+\zeta_+)^2-2(\zeta_-+\zeta_+)^2\right)\Big].
\end{aligned}
\end{equation*}
Since $s>0$ on $(\zeta_-,\zeta_+)$, one has $s+\zeta_-+\zeta_+>\zeta_-+\zeta_+>0$, so that the first term in brackets is positive and the other two are nonnegative. Then $(\sqrt W)'''<0$, so that $\bW'=-4\sqrt W(\sqrt W)'''>0$ on $(\zeta_-,\zeta_+)$ by Lemma \ref{lem:bW}$(ii)$, and $\bmin=\bW(\zeta_-)=W''(\zeta_-)$ by Lemma \ref{lem:bW}$(i)$. This is (ii).

Conversely, in both cases $W'(s)-f(s)+cs$ is constant, so that $W$ is given by \eqref{eq:W_f}, and the computations above show \ref{W1}-\ref{W2}. Since $W$ is a polynomial of degree six, \ref{W3}(a) holds. Theorem \ref{MT} and Corollary \ref{cor:lab} conclude the proof.
\end{proof}

The kinks in (ii) with $\zeta_->0$ connect two states of the same sign, and $k\neq0$ in \eqref{eq:W_f}.

Up to scaling, Proposition \ref{prop:cq} contains the case $p=5$ of Proposition \ref{prop:powers} (case (i) with $b=0$) and the following kinks: a quintic perturbation of the mKdV kink; the $\phi^6$ kink of the $P(\phi)_2$ theories \cite{Lo79}, which is the gKdV analogue of \cite[Theorem~4]{KMMV21} and the front of the table-top solitary waves of the (2+4) KdV equation, see Remark \ref{rem:24KdV}; and kinks whose potentials are, up to a constant factor, the Christ-Lee potentials \cite{CL75,DGRS23}.
\begin{cor}\label{cor:cq}
The following kinks of \eqref{eq:gkdv_lab} are asymptotically stable.
\begin{enumerate}[label=(\roman*)]
\item\label{cor:cq_quintic} $f(v)=v^3+\mu v^5$, with $\mu>0$, and $c>0$: the kink $H(x+ct)$ connecting $-\hs$ to $\hs$, where $\hs^2=\frac{2c}{1+\sqrt{1+4\mu c}}$. Here $\bmin=2c$.
\item\label{cor:cq_phi6} $f(v)=6v^5-8v^3$: the kink $H(x-2t)$ connecting $0$ to $1$, where $H(y)=\left(1+2e^{-2\sqrt2 y}\right)^{-1/2}$. Here $W(s)=s^2(1-s^2)^2$ satisfies \ref{W3}(a) but not \ref{W3}(b), $\bW(s)=2+12s^2-6s^4$ is increasing on $(0,1)$, and $\bmin=2$.
\item\label{cor:cq_CL} $f(v)=6v^5-8v^3$ and $m^2>\frac43$: the kink $H(x+ct)$ connecting $-m$ to $m$, where $c=6m^4-8m^2$. Here $W(s)=(s^2-m^2)^2(s^2+2m^2-2)$ and $\bmin=2c$.
\end{enumerate}
\end{cor}
\begin{proof}
Item \ref{cor:cq_quintic} is the case $a=\mu$, $b=-1$ of Proposition \ref{prop:cq}. Since $b<0$, only the case (i) occurs, and $\mu\hs^4+\hs^2=c$, which gives the formula for $\hs$. Item \ref{cor:cq_phi6} is the case $a=6$, $b=8$, $\zeta_-=0$, $\zeta_+=1$ of Proposition \ref{prop:cq}(ii), with $c=-2$. The formula for $H$ is checked directly from $H'=\sqrt{2W(H)}=\sqrt2H(1-H^2)$. Since $\sqrt W=s-s^3$ on $(0,1)$, by Lemma \ref{lem:bW}$(i)$ we have $\bW=2(1-3s^2)^2+24s^2(1-s^2)=2+12s^2-6s^4$, and \ref{W3}(b) fails since $W''(0)=2\neq8=W''(1)$. Item \ref{cor:cq_CL} is the case $a=6$, $b=8$, $\zeta_\pm=\pm m$ of Proposition \ref{prop:cq}(i), since $m^2>1=\frac{3b}{4a}$, and $c=6m^4-8m^2>0$ if and only if $m^2>\frac43$.
\end{proof}
For $m\downarrow1$, one has $c\to-2$ and $W(s)\to s^2(1-s^2)^2$, and the kink connecting $-m$ to $m$ splits into the kink of Corollary \ref{cor:cq}\ref{cor:cq_phi6} and its reflection. For $1<m^2\leq\frac43$ the kink connecting $-m$ to $m$ travels to the right or is static, and \eqref{eq:bmin} fails, since $\bmin=2c\leq0$. Moreover, for $c<0$, $s=0$ is a local minimum of $W$, since $W''(0)=-c>0$.

\begin{rem}\label{rem:24KdV}
Let $a,b>0$ in the (2+4) KdV equation, written as \eqref{eq:gkdv_lab} with $f(v)=av^5-bv^3$. A solitary wave $v=Q(x+ct)$ with $Q\to0$ at $\pm\infty$ satisfies $(Q')^2=2W(Q)$, where
\[
W(s)=\frac a6s^6-\frac b4s^4-\frac c2s^2
\]
is given by \eqref{eq:W_f} with $k=0$. Such a solitary wave exists if and only if $-\frac{3b^2}{16a}<c<0$, and its amplitude is smaller than $\sqrt{3b/(4a)}$. Moreover, for $c=-\frac{3b^2}{16a}$ one has
\[
W(s)=\frac a6s^2\left(s^2-\frac{3b}{4a}\right)^2,
\]
which is a $\phi^6$ potential, and, as $c\downarrow-\frac{3b^2}{16a}$, the solitary waves become table-top profiles, whose fronts converge, up to translations, to the kink connecting $0$ to $\sqrt{3b/(4a)}$ and to the reflected antikink. This kink is the case $\zeta_-=0$, $\zeta_+^2=\frac{3b}{4a}$ of Proposition \ref{prop:cq}(ii), and then it is asymptotically stable. The change of variables
\[
v(t,x)=\sqrt{\frac{3b}{4a}}\ w\left(\left(\frac{3b^2}{32a}\right)^{3/2}t,\left(\frac{3b^2}{32a}\right)^{1/2}x\right)
\]
transforms the equation into $\pt w+\partial_x^3w-\partial_x(6w^5-8w^3)=0$. Thus, up to a Galilean transformation, a scaling and a reflection, the equation of Corollary \ref{cor:cq}\ref{cor:cq_phi6} is the (2+4) KdV equation in the regime of \cite{KKSPR11,KP22}, and its kink $H(x-2t)$ is the front of the solitary waves of limiting amplitude, which travel to the right with speeds in $(0,2)$.

The same equation has the kinks of Corollary \ref{cor:cq}\ref{cor:cq_CL}, which connect $-m$ to $m$. More generally, the potentials of the odd kinks in Proposition \ref{prop:cq}(i) satisfy
\[
W(\zeta_+s)=\frac{a\zeta_+^6}6(1-s^2)^2\left(s^2+2-\frac{3b}{2a\zeta_+^2}\right),
\]
and the last constant takes all the values in $(0,\infty)$. Up to a constant factor, these are the potentials of the scalar field model first discussed by Christ and Lee \cite{CL75}, see \cite[\S2]{DGRS23}, whose kinks have been studied recently in \cite{DGRS23,MPAG26}. Therefore, up to scaling, Proposition \ref{prop:cq}(i) covers all the Christ-Lee potentials, and in all cases $\bmin=2c$. In terms of the parameter $\epsilon$ of \cite[\S2]{DGRS23}, one has $\epsilon^2=2-\frac{3b}{2a\zeta_+^2}$ and $c=\frac{a\zeta_+^4}3(2\epsilon^2-1)$, so that \eqref{eq:bmin} holds if and only if $\epsilon>\frac1{\sqrt2}$. For $\epsilon<\frac1{\sqrt2}$, the Christ-Lee potential has a false vacuum at $0$, which disappears at $\epsilon=\frac1{\sqrt2}$ \cite[\S2]{DGRS23}.
\end{rem}

\subsection{Other potentials of scalar field models}\label{ssec:compare}
The remaining examples are potentials of the scalar field models of \cite{KMMV21}: the squares of cubic polynomials, which contain the $\phi^6$ potential, the $\phi^8$ potentials, and the sine-Gordon and double sine-Gordon potentials. Except for the $\phi^6$ potential, which comes from the (2+4) KdV equation, see Remark \ref{rem:24KdV}, we do not know a derivation of the corresponding nonlinearity $f$ from a physical model of KdV type. We include them to compare \eqref{eq:bmin} with the criterion \cite[(1.6)]{KMMV21} for the same potential, see Subsection \ref{ssec:criteria}.

\subsubsection{Squares of cubic polynomials}
Squares of polynomials are potentials of the $P(\phi)_2$ theories \cite{Lo79}, see \cite[\S5.3]{KMMV21}. Let $W=P^2$, where $P$ is a real polynomial of degree three with three simple real zeros, and let $\zeta_-<\zeta_+$ be two consecutive zeros of $P$. The potential is a nonnegative polynomial of degree six, and $W''(\zeta_\pm)=2P'(\zeta_\pm)^2>0$, so that \ref{W1}-\ref{W2} and \ref{W3}(a) hold. On $(\zeta_-,\zeta_+)$ one has $\sqrt W=\pm P$ with a fixed sign, and then
\begin{equation*}
\left(\sqrt W\right)'''=\pm6p_3\neq0,
\end{equation*}
where $p_3$ is the leading coefficient of $P$. Thus \eqref{eq:monot} holds with $\zeta_0=\zeta_-$ if this constant is positive, and with $\zeta_0=\zeta_+$ if it is negative. By Corollary \ref{cor:monot},
\begin{equation*}
\bmin=\min\{W''(\zeta_-),W''(\zeta_+)\}>0.
\end{equation*}
Thus the minimum of $\bW$ is attained at an endpoint, and Theorem \ref{MT} applies.
\begin{prop}[Squares of cubic polynomials]\label{prop:P2}
Let $W=P^2$ be as above. Then the kink of \eqref{eq:mKdV} connecting $\zeta_-$ to $\zeta_+$ is asymptotically stable.
\end{prop}
The kink of Corollary \ref{cor:cq}\ref{cor:cq_phi6} is the case $P(s)=s-s^3$, $\zeta_-=0$, $\zeta_+=1$. By \eqref{eq:W_f}, the kinks of Proposition \ref{prop:P2} correspond to the gKdV equations \eqref{eq:gkdv_lab} with the quintic nonlinearities $f(v)=2P(v)P'(v)+cv$, $c\in\R$.

\subsubsection{\texorpdfstring{The $\phi^8$ potentials}{The phi8 potentials}}
Following \cite[\S5.3.3]{KMMV21}, for $m>1$ we consider the generalized $\phi^8$ potential
\begin{equation}\label{eq:phi8}
W(s)=(s^2-1)^2(s^2-m^2)^2,
\end{equation}
which has three kinks: the odd kink connecting $-1$ to $1$, and the kinks connecting $1$ to $m$ and $-m$ to $-1$. Here $W=P^2$ with $P(s)=(s^2-1)(s^2-m^2)$, whose zeros are simple, so that \ref{W1}-\ref{W2} and \ref{W3}(a) hold, with
\begin{equation*}
W''(\pm1)=8(m^2-1)^2,\qquad W''(\pm m)=8m^2(m^2-1)^2 .
\end{equation*}
On each kink interval one has $\sqrt W=\pm P$ with a fixed sign, and
\begin{equation*}
\left(\sqrt W\right)'''(s)=24s\quad \mbox{on }(-1,1),\qquad \left(\sqrt W\right)'''(s)=-24s\quad \mbox{on }(1,m)\mbox{ and on }(-m,-1).
\end{equation*}
Then \eqref{eq:monot} holds with $\zeta_0=0$, $\zeta_0=m$ and $\zeta_0=-m$, respectively. Since each kink has an endpoint at $\pm1$, Corollary \ref{cor:monot} gives, for the three kinks,
\begin{equation}\label{eq:bmin_phi8}
\bmin=8(m^2-1)^2 .
\end{equation}
Thus, for each kink, the minimum of $\bW$ is attained at an endpoint $\pm1$, and Theorem \ref{MT} applies.
\begin{prop}[The $\phi^8$ potentials]\label{prop:phi8}
Let $m>1$. Then the three kinks of \eqref{eq:mKdV} with the potential \eqref{eq:phi8} are asymptotically stable.
\end{prop}

\subsubsection{The sine-Gordon potential}

The potential $W(s)=1-\cos s$ is the potential of the sine-Gordon equation, see the monograph \cite{CKW14} and references therein. For this potential, \eqref{eq:mKdV} reads
\begin{equation*}
\pt u+\partial_x\left(\partial_x^2u-\sin u\right)=0,
\end{equation*}
that is, \eqref{eq:gkdv_lab} with $f=\sin$, which is covered by the local and global theory of \cite{Pal23}, see \cite[Remark~1.9]{Pal23}. To our knowledge, the asymptotic stability of the kink of this flow has not been considered before. We consider the kink connecting the consecutive zeros $\zeta_-=0$ and $\zeta_+=2\pi$, that is,
\begin{equation*}
H(y)=4\arctan \left(e^{y}\right),
\end{equation*}
which is the solution of $H'=\sqrt{2W(H)}=2\sin(H/2)$ with $H(0)=\pi$. The potential is entire, $W>0$ on $(0,2\pi)$ and $W''(0)=W''(2\pi)=1$, so that \ref{W1}-\ref{W3} hold. By direct computation,
\begin{equation}\label{eq:bW_SG}
\bW(s)=\frac{3\sin^2s}{2(1-\cos s)}-2\cos s=\frac{3-\cos s}2,\qquad \bmin=1 .
\end{equation}
The minimum of $\bW$ is attained at the endpoints $0$ and $2\pi$, where $\bW=W''=1$. Therefore, Theorem \ref{MT} applies.
\begin{prop}[Sine-Gordon potential]\label{prop:SG}
The kink $H$ of $\pt u+\partial_x(\partial_x^2u-\sin u)=0$ is asymptotically stable.
\end{prop}

\subsubsection{The double sine-Gordon potential}
Following \cite[\S5.6]{KMMV21}, we consider the double sine-Gordon potentials of \cite{CPS86}, which combine the harmonics $\cos s$ and $\cos\frac s2$. We denote by $\omega$ the parameter called $\eta$ in \cite{KMMV21}.

\medskip

\noindent {\it The case $\omega<-\frac14$.} Let
\begin{equation}\label{eq:DSG2}
W(s)=\frac{8|\omega|}{1+4|\omega|}\left(\cos\frac s2-\frac1{4\omega}\right)^2,
\end{equation}
whose zeros are $\pm2\arccos\frac1{4\omega}+4\pi\mathbb Z$. There are two kinks up to symmetries: the odd kink connecting the two zeros in $(-2\pi,2\pi)$, and the kink connecting $2\arccos\frac1{4\omega}$ to the next zero. The potential is nonnegative, entire and $4\pi$-periodic, and at its zeros
\begin{equation*}
W''=\frac{8|\omega|}{1+4|\omega|}\cdot\frac12\sin^2\frac s2=\frac{4|\omega|-1}{4|\omega|}>0,
\end{equation*}
so that \ref{W1}-\ref{W3} hold for both kinks. On each kink interval, $\sqrt W$ is a constant multiple of $\cos\frac s2-\frac1{4\omega}$, and by Lemma \ref{lem:bW}$(i)$ one has
\begin{equation*}
\bW(s)=\frac12W(s)+\frac{4|\omega|-1}{4|\omega|}.
\end{equation*}
Then the minimum of $\bW$ is attained at the zeros of $W$, which are the endpoints of both kinks. Therefore, for both kinks,
\begin{equation}\label{eq:bmin_DSG2}
\bmin=\frac{4|\omega|-1}{4|\omega|}>0 .
\end{equation}

\medskip

\noindent {\it The case $\omega>-\frac14$.} Let
\begin{equation}\label{eq:DSG1}
W(s)=\frac{4}{1+4|\omega|}\left(1+\cos\frac s2\right)\left(1+2\omega\left(1-\cos\frac s2\right)\right),
\end{equation}
whose kink connects $-2\pi$ to $2\pi$. On $(-2\pi,2\pi)$ one has $1+\cos\frac s2>0$ and $1+2\omega(1-\cos\frac s2)\geq\min\{1,1+4\omega\}>0$. Then $W>0$ there, and
\begin{equation*}
W''(\pm2\pi)=\frac{1+4\omega}{1+4|\omega|}>0.
\end{equation*}
Since the potential is entire, \ref{W1}-\ref{W3} hold. Using Lemma \ref{lem:bW}$(i)$, a direct computation gives, with $x=\cos\frac s2\in(-1,1]$,
\begin{equation}\label{eq:bW_DSG1}
\begin{aligned}
\bW(s)= &~{}\frac{(1-x)R_\omega(x)+4(1-4\omega)}{2(1+4|\omega|)\left(1+2\omega(1-x)\right)},\\
R_\omega(x)= &~{}-16\omega^2x^2+16\omega x+32\omega^2+32\omega-1 .
\end{aligned}
\end{equation}
Let $0\leq\omega<\frac14$. Since $R_\omega$ is concave, on $[-1,1]$ we have
\begin{equation*}
R_\omega(x)\geq\min\{R_\omega(-1),R_\omega(1)\}=16\omega^2+16\omega-1 .
\end{equation*}
Using $0\leq1-x\leq2$, the numerator in \eqref{eq:bW_DSG1} is bounded below by
\begin{equation*}
\min\left\{4(1-4\omega),\ 2+16\omega+32\omega^2\right\}>0 .
\end{equation*}
Since the denominator is positive and bounded, we conclude that $\bmin>0$.
Therefore, in both cases, Theorem \ref{MT} applies.
\begin{prop}[Double sine-Gordon potentials]\label{prop:DSG}
$(i)$ Let $\omega<-\frac14$. Then both kinks of \eqref{eq:mKdV} with the potential \eqref{eq:DSG2} are asymptotically stable.

\noindent $(ii)$ Let $0\leq\omega<\frac14$. Then the kink of \eqref{eq:mKdV} with the potential \eqref{eq:DSG1} is asymptotically stable.
\end{prop}
For the potential \eqref{eq:DSG1}, condition \eqref{eq:bmin} fails if $\omega\geq\frac14$, since for $x=1$ the numerator in \eqref{eq:bW_DSG1} is $4(1-4\omega)\leq0$. It also fails for $\omega=-\frac6{25}$, since for $x=-\frac78$ this numerator is $-\frac1{500}$. In both cases, the denominator is positive.

\subsection{Comparison with the repulsivity condition}\label{ssec:criteria}
We compare \eqref{eq:bmin} with the repulsivity condition \cite[(1.6), Lemmas~2.1 and~2.2, and \S4.2]{KMMV21}. In the scalar field case, the transformed linear problem is of second order in time, with operator $\widetilde\LL=-\py^2+\V(H)$, see \eqref{eq:LMM}. Its virial identity contains the potential $\V(H)$ only through its derivative. Therefore the natural condition there is the repulsivity, that is, $\V'\not\equiv0$ and $(s-\zeta_0)\V'(s)\leq0$ on $(\zeta_-,\zeta_+)$ for some $\zeta_0\in[\zeta_-,\zeta_+]$. Since $\V(\zeta_\pm)=W''(\zeta_\pm)$, the repulsivity implies $\V\geq\kappa^2>0$. However, the positivity of $\V$ is not sufficient. First, it does not exclude eigenvalues of $\widetilde\LL$. These are the nonzero eigenvalues of $\LL$, see \S4.2 there, and they correspond to time-periodic solutions of the transformed linear problem. This is the case of the $\phi^4$ potential $W(s)=\frac14(s^2-c)^2$, where $\V(s)=s^2+c$ and $\LL$ has the eigenvalue $\frac{3c}2$, see Remark \ref{rem:internal}. Second, for the sine-Gordon potential one has $\V\equiv1$, see Remark \ref{rem:integrable}, and the kink is not asymptotically stable in the energy space for the wave-type flow, because of the wobbling kinks \cite[Remark~1.3]{KMM17}.

For \eqref{eq:mKdV} the flow is of first order in time. In the virial identity of the linearized flow $\py\LL$, the potential $V=W''(H)$ also enters through its derivative, by the term $\frac12\int\vA V'\eps^2$ in the proof of Lemma \ref{lem:der_of_I}. This term is the analogue of the one controlled by the repulsivity in the scalar field case. However, a repulsivity condition on $V$ never holds. Indeed, it would imply $V\geq\kappa^2$ as above, while $V$ takes negative values because $\Jap{\LL H'}{H'}=0$. In \eqref{eq:der_of_I}, this term is the quadratic part of $\int\vA H'\Rf[\eps]$, which is bounded by the localized term in \eqref{cota_I}, see \eqref{eq:R_bound}. For the conjugated flow, by Proposition \ref{prop:free}, one has $M\py M^*=\py\left(-\py^2+b_1\right)-\frac12b_1'$. Since this operator is anti-self-adjoint, the zero-order term cancels the term with $b_1'$ in the virial identity, see Lemma \ref{lem:der_of_J}. In the main term of \eqref{eq:der_of_J}, $b_1$ is multiplied by $\psi_{A,B}'$, as the term $3(\py z)^2$. Thus we only need \eqref{eq:bmin}, which is a pointwise condition on $\bW$, whereas the repulsivity is a condition on the derivative of the potential.

Condition \eqref{eq:monot} is a repulsivity condition for $\bW$, see Corollary \ref{cor:monot}. It is sufficient, but it is not necessary, since the proof of Theorem \ref{MT} does not use the shape of $b_1=\bW(H)$. For instance, for the power nonlinearities with $p>3$ one has $\bmin=\bW(0)=2c<(p-1)c=\kappa^2$ by Lemma \ref{lem:b1}, and \eqref{eq:monot} fails.

On a given potential, \eqref{eq:bmin} and the repulsivity condition for $\V$ are not comparable, see \cite[\S5.3.1 and Theorems~4, 5, 10 and~11]{KMMV21}. For the double sine-Gordon potential \eqref{eq:DSG1}, the repulsivity condition holds and \eqref{eq:bmin} fails for $\omega=-\frac6{25}$, while for $0<\omega<\frac14$ the converse happens. In the other examples, \eqref{eq:bmin} holds, and the repulsivity condition holds for the $\phi^6$ kink and the odd kink of \eqref{eq:DSG2}, only in part of the parameter range for the squares of cubic polynomials of Proposition \ref{prop:P2} and the $\phi^8$ potentials \eqref{eq:phi8}, and it fails for the Christ-Lee potentials of Corollary \ref{cor:cq}\ref{cor:cq_CL} and the second kink of \eqref{eq:DSG2}.

\subsection*{AI Use Statement}. In this work, we used generative AI tools to: (i) generate code to study the numerical spectrum for selected examples; (ii) improve the writing; and (iii) conduct an internal review of the first draft of this paper. The authors take full responsibility for the final content of this work.

\appendix

\section{The Cauchy problem in \texorpdfstring{$\Hc$}{the energy space}}\label{app:cauchy}
In this appendix we prove Proposition \ref{prop:LWP} and, under a growth condition on $W$, the global existence of its solutions. Writing $u=H+v$, the perturbation $v$ solves \eqref{eq:eps} with $\rho\equiv0$. By \eqref{eq:NL}, this equation reads
\begin{equation}\label{eq:v_eq}
\pt v=\py\left(-\py^2 v+W'(H+v)-W'(H)\right),
\end{equation}
and by \eqref{eq:Hcprofile}, $-\py^2 v+W'(H+v)-W'(H)=-\py^2 u+W'(u)=E'(u)$.

A solution of \eqref{eq:v_eq} on $[0,T]$ is a function $v\in L^\infty((0,T);H^1(\R))$ which satisfies \eqref{eq:v_eq} in the sense of distributions. Then $\pt v\in L^\infty((0,T);H^{-2}(\R))$ and, after modification on a set of measure zero, $v\in C([0,T];H^{-2}(\R))$ is weakly continuous with values in $H^1(\R)$, so that $v(0)$ is well defined. If, in addition, $v\in L^\infty((0,T);H^2(\R))$, then $v$ is weakly continuous with values in $H^2(\R)$.

The existence and uniqueness of solutions in $H+H^2$, the conservation of $E$ and the continuation of these solutions as long as their $H^1$ norm remains bounded are stated in \cite[Theorem~III.2.1, Theorem~I.1.3 and Proposition~III.1.1]{Zhi01}, the last two for decaying solutions. The assumptions of Theorem~III.2.1 there follow from \ref{W1}-\ref{W2} (in the notation there, $f=-W''$ and $\omega=0$), and its proof is only indicated, by analogy with the other two results. We give a complete proof, since we also need an existence time depending only on the $H^2$ norm and the uniqueness among distributional solutions in $L^\infty_tH^1$.

Let $\varrho\in C_c^\infty(\R)$ be nonnegative, supported in $[-1,1]$, with $\int\varrho=1$, and for $h\in(0,1]$ let $J_h$ be the convolution with $h^{-1}\varrho(\cdot/h)$. Recall that $J_h$ commutes with $\py$.

\subsection{Proof of local well-posedness}
For $u\in H+H^2(\R)$, let us introduce the modified second-order energy and the auxiliary functional
\begin{equation}\label{eq:F2}
\begin{aligned}
F_2[u]=&~{}\int \left(\frac12(\py^2 u)^2+\frac56W''(u) (\py u)^2\right),\\
\Phi[u]=&~{}\int \left(\frac16W^{(4)}(u) (\py u)^3\py^2 u+\frac56W''(u)W'''(u) (\py u)^3\right).
\end{aligned}
\end{equation}
Both quantities are finite, since $\py u=H'+\py v\in H^1$.

\begin{lem}\label{lem:H2loc}
Assume \ref{W1}-\ref{W2}. For any $M>0$ there exists $T_2(M)>0$, depending only on $M$ and $W$, such that, for any $v_0\in H^2(\R)$ with $\|v_0\|_{H^2}\leq M$, there is a solution $v\in C([0,T_2(M)];H^2(\R))$ of \eqref{eq:v_eq} with $v(0)=v_0$. Additionally, for any $T>0$, a distributional solution $v$ of \eqref{eq:v_eq} in $L^\infty((0,T);H^2(\R))$ coincides on $[0,T]$ with any distributional solution in $L^\infty((0,T);H^1(\R))$ with the same data and, with $u=H+v$, it satisfies, for all $t\in[0,T]$,
\begin{equation}\label{eq:H2id}
E[u(t)]=E[u(0)],\quad F_2[u(t)]=F_2[u(0)]+\int_0^t\Phi[u(\tau)] d\tau .
\end{equation}
\end{lem}

\begin{proof}
Let $N(f)=\|f\|_{L^2}^2+\|\py^2 f\|_{L^2}^2$, so that $\|f\|_{W^{1,\infty}}^2\leq CN(f)$. Let $Q\geq1$ denote continuous nondecreasing functions on $[0,\infty)$, depending only on $W$, which may change from line to line. For $w\in H^2$, we write
\begin{equation}\label{eq:D3}
\py^3\left(W'(H+w)-W'(H)\right)=\alpha(w) \py^3 w+\ell(w),\quad \alpha(w)=W''(H+w),
\end{equation}
where $\alpha(w)\py^3 w=\py(\alpha(w)\py^2 w)-\py(\alpha(w)) \py^2 w\in H^{-1}$, and
\begin{equation*}
\begin{aligned}
\ell(w)=&~{}3W'''(H+w)(H'+\py w)\py^2 w+W^{(4)}(H+w)(H'+\py w)^3\\
&~{}+3W'''(H+w)(H'+\py w)H''+W''(H+w)H'''-\py^3\left(W'(H)\right).
\end{aligned}
\end{equation*}
By \eqref{eq:D3} and the expression of $\ell$, we have
\begin{equation}\label{eq:Q_bounds}
\|\py(\alpha(w))\|_{L^\infty}+\|\ell(w)\|_{L^2}+\|W'(H+w)-W'(H)\|_{H^2}\leq Q(N(w)).
\end{equation}
Since $W'''$ is Lipschitz on bounded sets, the map $w\mapsto \py\left(W'(H+w)-W'(H)\right)$ is Lipschitz on bounded sets of $H^2$, with values in $H^1$.

The identity \eqref{eq:Rcal} does not use \eqref{eq:Hcprofile}, and then it holds with $H$ replaced by $H+v$, for any $v\in H^2$. We integrate it in $y$, with $\eps=z\in H^1$. By Taylor's formula, for some $\xi$ between $H+v$ and $H+v+z$,
\begin{equation*}
W'(H+v+z)-W'(H+v)-W''(H+v)z=\frac12W'''(\xi)z^2,
\end{equation*}
and we obtain
\begin{equation}\label{eq:Rcal_bound}
\big|\Jap{W'(H+v+z)-W'(H+v)}{\py z}\big|\leq C\|H'+\py v\|_{L^\infty}\|z\|_{L^2}^2,
\end{equation}
where $C$ only depends on $W$ and on upper bounds on $\|v\|_{L^\infty}$ and $\|z\|_{L^\infty}$.

\medskip

For $\mu \in(0,1]$, we consider the regularized problem
\begin{equation*}
\pt v=\py\left(-\py^2 v+W'(H+v)-W'(H)\right)-\mu \py^4v,\quad v(0)=v_0.
\end{equation*}
The semigroup generated by $-\py^3-\mu \py^4$ is a contraction on $H^k$ for all $k$, and it maps $H^1$ into $H^2$ with norm at most $C(1+(\mu t)^{-1/4})$. By a fixed point argument on the Duhamel formula, we obtain a solution $v^\mu \in C([0,\tau];H^2)$, with $\tau>0$ depending on $\mu$ and $N(v_0)$. This solution can be continued as long as $N(v^\mu)$ stays bounded. Since $v_0\in H^2$, by $L^2$ maximal regularity, $v^\mu \in L^2(0,\tau;H^4)$ and $\pt v^\mu \in L^2(0,\tau;L^2)$, which justifies the computations below.

\medskip

We bound $N(v^\mu)$ uniformly in $\mu$. Recalling that $\Jap{\py^3f}{\py^4f}=0$ for $f\in H^4$, we have
\begin{equation}\label{eq:dtN}
\begin{aligned}
\frac12\frac{d}{dt}\|\py^2 v^\mu \|_{L^2}^2+\mu \|\py^4v^\mu \|_{L^2}^2=&~{}-\frac12\int \py \left(\alpha(v^\mu)\right)(\py^2 v^\mu)^2+\int \ell(v^\mu) \py^2 v^\mu,\\
\frac12\frac{d}{dt}\|v^\mu \|_{L^2}^2+\mu \|\py^2 v^\mu \|_{L^2}^2=&~{}-\int \left(W'(H+v^\mu)-W'(H)\right) \py v^\mu .
\end{aligned}
\end{equation}
Gathering \eqref{eq:dtN} and \eqref{eq:Q_bounds}, we obtain $\frac{d}{dt}N(v^\mu)\leq Q(N(v^\mu))$, with $Q$ independent of $\mu$. Let $T_2(M)=M^2/Q(2M^2)$, with this function $Q$. Since $N(v_0)\leq M^2$, a continuity argument shows that $v^\mu$ is defined on $[0,T_2(M)]$, and that $N(v^\mu(t))\leq2M^2$ there, for all $\mu \in(0,1]$.

\medskip

The family $v^\mu$ converges as $\mu\to0$. For $\mu,\nu \in(0,1]$, let $z=v^\mu-v^\nu$. By \eqref{eq:Rcal_bound} with $v=v^\nu$, and since $\|H'+\py v^\nu\|_{L^\infty}\leq Q(2M^2)$, we get
\begin{equation*}
\begin{aligned}
\frac12\frac{d}{dt}\|z\|_{L^2}^2=&~{}-\Jap{W'(H+v^\mu)-W'(H+v^\nu)}{\py z}-\mu \Jap{\py^2 v^\mu}{\py^2 z}+\nu \Jap{\py^2 v^\nu}{\py^2 z}\\
\leq&~{}Q(2M^2)\left(\|z\|_{L^2}^2+\mu+\nu \right).
\end{aligned}
\end{equation*}
Then $\sup_{[0,T_2(M)]}\|z\|_{L^2}^2\leq C(M)(\mu+\nu)$, and $v^\mu$ converges to a limit $v$ in $C([0,T_2(M)];L^2)$ as $\mu \to0$. By interpolation with $N(v^\mu)\leq2M^2$, the convergence also holds in $C([0,T_2(M)];H^s)$ for any $s<2$. The limit satisfies $v\in C([0,T_2(M)];H^1)$, $N(v(t))\leq2M^2$ for all $t$, and $v(0)=v_0$. It solves \eqref{eq:v_eq} in the distributional sense, since $\py\left(W'(H+v^\mu)\right)\to \py\left(W'(H+v)\right)$ in $C([0,T_2(M)];L^2)$ and $\mu \py^4v^\mu \to0$ in the sense of distributions.

\medskip

We prove the uniqueness. Let $T>0$, and let $v\in L^\infty((0,T);H^2)$ and $\tilde v\in L^\infty((0,T);H^1)$ be distributional solutions of \eqref{eq:v_eq} with $\tilde v(0)=v(0)$. Let $z=\tilde v-v$. Since $\pt z=-\py^3z+\py\left(W'(H+\tilde v)-W'(H+v)\right)$, we have $J_hz\in W^{1,\infty}((0,T);H^k)$ for all $k$, with $J_hz(0)=0$, and $\Jap{\py^3J_hz}{J_hz}=0$. Integrating in time and letting $h\to0$, by \eqref{eq:Rcal_bound} we obtain
\begin{equation*}
\frac12\|z(t)\|_{L^2}^2=-\int_0^t\Jap{W'(H+\tilde v)-W'(H+v)}{\py z}\leq C\int_0^t\|z\|_{L^2}^2,
\end{equation*}
where $C$ depends on the norms of $v$ in $L^\infty((0,T);H^2)$ and of $\tilde v$ in $L^\infty((0,T);H^1)$. Then $z\equiv0$.

\medskip

We prove \eqref{eq:H2id} by the argument of \cite[Lemmas~I.1.13-I.1.15 and (I.1.27)]{Zhi01}, where the second identity is written for decaying solutions. For $u\in H+H^4$, let
\begin{equation*}
F_2'(u)=\py^4u-\frac53\py \left(W''(u)\py u\right)+\frac56W'''(u)(\py u)^2.
\end{equation*}
Recall that $\py E'(u)=-\py^3 u+W''(u)\py u$. Integrating by parts, a direct computation shows that $\Jap{F_2'(u)}{\py E'(u)}=\Phi[u]$, where the coefficient $\frac56$ in \eqref{eq:F2} cancels the terms with $\py u(\py^2 u)^2$, and also $\Jap{E'(u)}{\py E'(u)}=0$. Let $v^\mu$ be a solution of the regularized problem, and $u^\mu=H+v^\mu$. Since $\pt u^\mu=\py E'(u^\mu)-\mu\py^4v^\mu$ and $E'(u^\mu)=-\py^2v^\mu+W'(H+v^\mu)-W'(H)$, we get
\begin{equation}\label{eq:EF2_mu}
\begin{aligned}
\frac{d}{dt}E[u^\mu]=&~{}-\mu\|\py^3v^\mu\|_{L^2}^2-\mu\Jap{\py^2\left(W'(H+v^\mu)-W'(H)\right)}{\py^2v^\mu}\leq\mu Q(N(v^\mu)),\\
\frac{d}{dt}F_2[u^\mu]=&~{}\Phi[u^\mu]-\mu\|\py^4v^\mu\|_{L^2}^2-\mu\Jap{F_2'(u^\mu)-\py^4v^\mu}{\py^4v^\mu}\leq\Phi[u^\mu]+\mu Q(N(v^\mu)).
\end{aligned}
\end{equation}
Here we used \eqref{eq:Q_bounds} and, since $H'\in H^4$ by Lemma \ref{lem:kink0}, $\|F_2'(u^\mu)-\py^4v^\mu\|_{L^2}\leq Q(N(v^\mu))$.

Let $T>0$ and let $v\in L^\infty((0,T);H^2)$ be a distributional solution of \eqref{eq:v_eq}, with $u=H+v$. Then $\|v(t)\|_{H^2}\leq K$ on $[0,T]$ for some $K>0$. The arguments above only use that the background is a solution of $H''=W'(H)$ connecting $\zeta_-$ and $\zeta_+$, with exponentially decaying derivatives, so that they also apply to the antikink $H(-\cdot)$. Since both identities in \eqref{eq:H2id} are additive in time, it suffices to prove them on intervals $[a,b]\subset[0,T]$ with $b-a$ at most the time $T_2(K)$ above, for both backgrounds. By the uniqueness above, $v$ is, on $[a,b]$, the limit of the solutions $v^\mu$ of the regularized problem with $v^\mu(a)=v(a)$, and $N(v^\mu)\leq2K^2$ there. For each $\tau$, $v^\mu(\tau)\to v(\tau)$ in $H^1$ and weakly in $H^2$. Then $E[u^\mu(b)]\to E[u(b)]$, $F_2[u(b)]\leq\liminf_{\mu\to0}F_2[u^\mu(b)]$ by weak lower semicontinuity, and $\Phi[u^\mu(\tau)]\to\Phi[u(\tau)]$, since $\Phi[u]$ is affine in $\py^2u$, with coefficients that converge strongly. Since $|\Phi[u^\mu(\tau)]|\leq Q(2K^2)$, integrating \eqref{eq:EF2_mu} on $[a,b]$ and letting $\mu\to0$, we obtain \eqref{eq:H2id} on $[a,b]$ with $\leq$ instead of $=$, by dominated convergence. Here $\tau\mapsto\Phi[u(\tau)]$ is continuous, since $v$ is continuous with values in $H^1$ and weakly continuous with values in $H^2$.

The reverse inequalities follow by reversibility. The function $\hat v(s,y)=v(b-s,-y)$ is a distributional solution of \eqref{eq:v_eq} on $[0,b-a]$, with $H$ replaced by $H(-\cdot)$, and $H(-\cdot)+\hat v(s)=u(b-s,-\cdot)$. Since $E$ and $F_2$ are invariant under $w\mapsto w(-\cdot)$ and $\Phi$ changes sign, the inequalities for $\hat v$ on $[0,b-a]$ are the reverse inequalities for $v$ on $[a,b]$. This proves \eqref{eq:H2id}.

\medskip

We prove that the limit $v$ of the solutions $v^\mu$ with $v^\mu(0)=v_0$ belongs to $C([0,T_2(M)];H^2)$. Since $N(v(t))\leq2M^2$, $v$ satisfies \eqref{eq:H2id}, and $t\mapsto F_2[H+v(t)]$ is continuous. The maps
\begin{equation*}
t\mapsto \int W''(H+v)(H'+\py v)^2,\quad t\mapsto \Jap{H''}{\py^2 v}=-\Jap{H'''}{\py v}
\end{equation*}
are also continuous, so that $t\mapsto \|\py^2 v(t)\|_{L^2}$ is continuous. The function $\py^2 v$ is also weakly continuous with values in $L^2$, since $v$ is continuous with values in $H^1$ and $N(v(t))\leq2M^2$. We conclude that $v\in C([0,T_2(M)];H^2)$.
\end{proof}

\begin{proof}[Proof of Proposition \ref{prop:LWP}]
In case \ref{W3}(a), we check the assumptions of \cite[(1.4), (1.5) and (1.7)]{Pal23}. The equation \eqref{eq:v_eq} is (1.4) there, with the background $\Psi=H$ and the nonlinearity $f=-W'$ in the notation there, which satisfies (1.5) there by \ref{W3}(a). The assumptions (1.7) there hold for any $s>\frac12$, since $H$ does not depend on time, $H$ has bounded derivatives of all orders by $H''=W'(H)$ and $W\in C^\infty$, and $\partial_x^3H-\partial_x(W'(H))=0$.

The local theory in $\Hc$ then follows from \cite[Theorem~1.4, Definition~1.2, Remark~1.3, Proposition~3.2, Sections~4.1-4.2 and (4.1)-(4.3)]{Pal23} with $s=1$. For $v_0\in H^1$, there exist $T_1=T_1(\|v_0\|_{H^1})>0$ and a solution $v\in C([0,T_1];H^1)$ of \eqref{eq:v_eq} with $v(0)=v_0$, unique in $L^\infty((0,T_1);H^1)$, and the data-to-solution map is continuous from $H^1$ into $C([0,T_1];H^1)$. In the proof of Theorem~1.4 there, the time is fixed by a continuity argument on (4.1) there and, as observed after (4.2) there, it can be chosen depending only on $\|v_0\|_{H^1}$ and on norms of $\Psi$. Since the function of the norm of $v$ in (4.1) there can be replaced by a nondecreasing one, we may take $T_1$ nonincreasing in $\|v_0\|_{H^1}$. Then, by the proof of the continuity of the flow in Section~4.2 there, for any $M>0$ the data-to-solution map is continuous from $\{\|v_0\|_{H^1}\leq M\}$ into $C([0,T_1(M)];H^1)$. By Proposition~3.2 and (4.3) there, two solutions in $L^\infty((0,T);H^1)$ with the same data coincide on $[0,T']$, where $T'>0$ only depends on their norms in $L^\infty((0,T);H^1)$. Since solutions are weakly continuous with values in $H^1$, we can repeat this argument from $T'$, and the uniqueness holds on any interval $[0,T]$.

In case \ref{W3}(b), we have $\kappa_-=\kappa_+$. With $w(t,z)=v(t,z-\kappa_+^2t)$ and $\widetilde H(t,z)=H(z-\kappa_+^2t)$, as in \eqref{eq:class_b}, the equation \eqref{eq:v_eq} becomes
\begin{equation*}
\pt w+\partial_z^3w=\partial_z \widetilde D(w),\quad \widetilde D(w)=W'(\widetilde H+w)-W'(\widetilde H)-\kappa_+^2w .
\end{equation*}
The linear coefficient $\widetilde V=W''(\widetilde H)-\kappa_+^2$ is a translate of the exponentially decaying function $W''(H)-\kappa_+^2$. Thus $\sup_{0\leq t\leq T}|\widetilde V(t,z)|$ is bounded for $z\in[0,\kappa_+^2T]$ and decays exponentially with the distance from $z$ to this interval, so that, for any $T>0$,
\begin{equation}\label{eq:supV}
\int_\R \sup_{0\leq t\leq T}|\widetilde V(t,z)|^2 dz\leq C(1+\kappa_+^2T).
\end{equation}
This change of frame and \eqref{eq:supV} are those of \cite[Proposition~3.1 and (3.2)-(3.4)]{MV03} for the mKdV equation, see also \cite[Section~1]{Mu16}.

We follow, with $s=1$, the contraction argument in the proof of \cite[Theorem~2.1, p.~580, (4.1)-(4.4), (3.6), (3.36), (3.38) and (4.11)]{KPV93}, which is written there for the Korteweg-de Vries equation and $\frac34<s<1$, with the observation that the case $s\geq1$ is simpler. For $T>0$, let
\begin{equation*}
\Gamma_T(w)=\|w\|_{L^\infty_TH^1_z}+\|\partial_z w\|_{L^4_TL^\infty_z}+\|\partial_z^2w\|_{L^\infty_zL^2_T}+\|w\|_{L^2_zL^\infty_T}.
\end{equation*}
These are the norms (4.1)-(4.4) there for $s=1$, with $\partial_z^2$ instead of $D_z\partial_z$ and without the weight in $T$. As in (4.11) there, the estimates (3.6), (3.36) and (3.38) there and Minkowski's inequality provide a constant $c_*>0$ such that, for $T\in(0,1]$,
\begin{equation}\label{eq:Duh_b}
\Gamma_T\left(e^{-t\partial_z^3}w_0\right)\leq c_*\|w_0\|_{H^1},\quad
\Gamma_T\left(\int_0^te^{-(t-t')\partial_z^3}F(t') dt'\right)\leq c_*T^{1/2}\|F\|_{L^2_TH^1_z}.
\end{equation}

We estimate the nonlinear term in $L^2_TH^1_z$. Let $T\in(0,1]$, $r>0$ and $\Gamma_T(w)\leq r$, so that $\|w\|_{L^\infty}\leq r$. Let $C\geq1$ denote constants depending only on $r$ and $W$, nondecreasing in $r$. By \eqref{eq:supV} for the second term and by H\"older's inequality in time for the third one, three of the terms of $\partial_z^2\widetilde D(w)$ satisfy
\begin{equation*}
\begin{aligned}
\|(W''(\widetilde H+w)-W''(\widetilde H))\partial_z^2w\|_{L^2_zL^2_T}\leq&~{}C\|w\|_{L^2_zL^\infty_T}\|\partial_z^2w\|_{L^\infty_zL^2_T},\\
\|\widetilde V\partial_z^2w\|_{L^2_zL^2_T}\leq&~{}C\|\partial_z^2w\|_{L^\infty_zL^2_T},\\
\|W'''(\widetilde H+w)(\partial_z w)^2\|_{L^2_TL^2_z}\leq&~{}CT^{1/4}\|\partial_z w\|_{L^4_TL^\infty_z}\|\partial_z w\|_{L^\infty_TL^2_z}.
\end{aligned}
\end{equation*}
The other three terms of $\partial_z^2\widetilde D(w)$ contain $\partial_z\widetilde H$ or $\partial_z^2\widetilde H$. These terms, and $\partial_z\widetilde D(w)$, are bounded pointwise by $C(|w|+|\partial_z w|)$, and then in $L^2_TL^2_z$ by $CT^{1/2}\|w\|_{L^\infty_TH^1_z}$. Gathering these bounds, and using the bound on $W^{(4)}$ for the differences, we get
\begin{equation}\label{eq:D_est}
\|\partial_z \widetilde D(w)\|_{L^2_TH^1_z}\leq C\Gamma_T(w),\quad
\|\partial_z \widetilde D(w_1)-\partial_z \widetilde D(w_2)\|_{L^2_TH^1_z}\leq C\Gamma_T(w_1-w_2),
\end{equation}
if $\Gamma_T(w)$, $\Gamma_T(w_1)$ and $\Gamma_T(w_2)$ are at most $r$.

Let $M>0$, $\|v_0\|_{H^1}\leq M$ and $r=2c_*M$, and let $T_1=T_1(M)\in(0,1]$ be such that $2c_*CT_1^{1/2}\leq1$. Then $T_1$ is nonincreasing in $M$ and, by \eqref{eq:Duh_b} and \eqref{eq:D_est}, the map
\begin{equation*}
w\mapsto e^{-t\partial_z^3}v_0+\int_0^te^{-(t-t')\partial_z^3}\partial_z \widetilde D(w)(t') dt'
\end{equation*}
is a contraction on $\{w\in C([0,T_1];H^1):\ \Gamma_{T_1}(w)\leq r\}$ for the distance $\Gamma_{T_1}(w_1-w_2)$, see \cite[(4.12)-(4.15)]{KPV93}. Its fixed point $w$ is a solution in the class \eqref{eq:class_b}, and the map $v_0\mapsto w$ is Lipschitz from $\{\|v_0\|_{H^1}\leq M\}$ into $C([0,T_1];H^1)$. Since the forcing $\partial_z \widetilde D(w)$ belongs to $L^2_TH^1_z$, the function $v(t,y)=w(t,y+\kappa_+^2t)$, with $\|v(t)\|_{H^1}=\|w(t)\|_{H^1}$, is a distributional solution of \eqref{eq:v_eq}.

As at the end of the proof of \cite[Theorem~2.1]{KPV93}, the uniqueness holds in the class \eqref{eq:class_b} on any interval $[0,T]$. Let $w$ and $\tilde w$ be two solutions in this class on $[0,T]$, with the same data. Let $r=\Gamma_T(w)+\Gamma_T(\tilde w)$, and let $T'\in(0,1]$ be such that $2c_*C(T')^{1/2}\leq1$, where $C$ is the constant of \eqref{eq:D_est} for this $r$. Since \eqref{eq:supV} is invariant under translations in time, \eqref{eq:Duh_b} and \eqref{eq:D_est} hold with the same constants on any interval $[t_0,t_0+T']\subset[0,T]$. If $w(t_0)=\tilde w(t_0)$, then, by \eqref{eq:D_est}, both functions satisfy the Duhamel formula from $t_0$, and the norm $\Gamma$ of $w-\tilde w$ on $[t_0,t_0+T']$ is at most one half of itself, so that $\tilde w=w$ there. After finitely many steps, $\tilde w=w$ on $[0,T]$.

The class \eqref{eq:class_b} is stable under restriction and concatenation in time, and restarting at a time $t_0$ replaces $w$ by $w(t_0+\cdot,\cdot+\kappa_+^2t_0)$, which has the same norms. We obtain the same conclusions as in case (a), with uniqueness in the class \eqref{eq:class_b}.

In both cases, the local theory in $H+H^2$ follows from Lemma \ref{lem:H2loc}. For $\|v_0\|_{H^2}\leq M$, it provides a solution $v\in C([0,T_2(M)];H^2)$. By the uniqueness in this lemma, the solutions in $C([0,T];H^2)$ are unique, and they coincide with the $H^1$ solution on any interval where both are defined.

\medskip

Maximal solutions and the blow-up alternative follow from the local theory above, by the standard continuation argument. Let $s\in \{1,2\}$. Since solutions are continuous with values in $H^{-2}$ and unique, the maximal interval of existence $[0,T^{(s)}_{\max})$ in $H+H^s$ is well defined. If $T^{(s)}_{\max}<\infty$ and $\|v(t_n)\|_{H^s}\leq M$ along a sequence $t_n\uparrow T^{(s)}_{\max}$, then solving from $t_n$ with the time $T_s(M)$ extends $v$ beyond $T^{(s)}_{\max}$ for $n$ large, a contradiction. With $T_{\max}=T^{(1)}_{\max}$, this is $(i)$.

The first part of $(ii)$ follows from the local theory in $\Hc$, since $T_1$ only depends on an upper bound of $\|v_0\|_{H^1}$. For the second part, let $t<T_{\max}$, $v_{0,n}\to v_0$ in $H^1$ and $M=1+\sup_{[0,t]}\|v\|_{H^1}$. If $v_n\to v$ in $C([0,t_0];H^1)$ for some $t_0\in[0,t)$, then $\|v_n(t_0)\|_{H^1}\leq M$ for $n$ large, and, by the first part applied from $t_0$, $v_n$ is defined on $[0,t_0+T_1(M)]$ and converges to $v$ in $C([0,t_0+T_1(M)];H^1)$. Starting from $t_0=0$, finitely many steps cover $[0,t]$.

\medskip

The persistence of $H^2$ regularity follows from \eqref{eq:H2id} and Gronwall's lemma. Let $v_0\in H^2$. By the uniqueness in Lemma \ref{lem:H2loc}, the $H^2$ and $H^1$ solutions coincide. Then $T^{(2)}_{\max}\leq T_{\max}$, since otherwise $\|v(t)\|_{H^1}$ would remain bounded as $t\uparrow T_{\max}$, a contradiction with the blow-up alternative in $H+H^1$. Assume by contradiction that $T^{(2)}_{\max}<T_{\max}$, so that
\begin{equation*}
M_1=\sup_{t\in[0,T^{(2)}_{\max}]}\|v(t)\|_{H^1}<\infty,
\end{equation*}
and let $K\geq1$ denote constants depending only on $M_1$ and $W$.

For $t<T^{(2)}_{\max}$, let $u=H+v(t)$. Since $\|u\|_{L^\infty}\leq \|H\|_{L^\infty}+M_1$, we have $|W^{(k)}(u)|\leq K$ for $k\leq4$. Also, $\|\py u\|_{L^2}\leq K$ and, by the Gagliardo-Nirenberg inequality,
\[
\|\py u\|_{L^\infty}^2\leq2\|H'\|_{L^\infty}^2+2\|\py v\|_{L^2} \|\py^2 v\|_{L^2}\leq K(1+\|\py^2 v\|_{L^2}).
\]
Then
\begin{equation*}
|\Phi[u]|\leq K(1+\|\py^2 v\|_{L^2}^2),\quad \frac14\|\py^2 v\|_{L^2}^2-K\leq F_2[u]\leq \|\py^2 v\|_{L^2}^2+K.
\end{equation*}
By \eqref{eq:H2id}, the function $X(t)=\|\py^2 v(t)\|_{L^2}^2$ satisfies
\begin{equation*}
X(t)\leq4X(0)+K+K\int_0^t(1+X).
\end{equation*}
By Gronwall's lemma, $X$ is bounded on $[0,T^{(2)}_{\max})$, which contradicts the blow-up alternative in $H+H^2$. Therefore $T^{(2)}_{\max}=T_{\max}$, which proves $(iii)$.

\medskip

The conservation of energy follows from \eqref{eq:H2id} and a density argument. If $u_0\in H+H^2$, $(iii)$ and Lemma \ref{lem:H2loc} imply $E[u(t)]=E[u_0]$ for $t<T_{\max}$. For $u_0\in \Hc$ and $t<T_{\max}$, let $v_{0,n}\in H^2$ with $v_{0,n}\to v_0$ in $H^1$. By $(ii)$, for $n$ large the corresponding solutions are defined on $[0,t]$ and $v_n\to v$ in $C([0,t];H^1)$. By continuity of $E$ on $\Hc$, we get
\begin{equation*}
E[u(t)]=\lim_nE[u_n(t)]=\lim_nE[u_n(0)]=E[u_0].
\end{equation*}
This proves $(iv)$.

\medskip

For the time reversal, let $\hat u(t,x)=u(-t,-x)$. Then
\[
\pt \hat u+\partial_x(\partial_x^2\hat u-W'(\hat u))=-\left[\pt u+\partial_x(\partial_x^2u-W'(u))\right](-t,-x),
\]
and $\hat u-H(-\cdot)=(u-H)(-t,-\cdot)$. Since the proof of the local theory and of $(i)$-$(iv)$ above only uses that the background is a solution of $H''=W'(H)$ connecting $\zeta_-$ and $\zeta_+$, with exponentially decaying derivatives, it applies to $\hat u$ and the antikink $H(-\cdot)$, whose drifts at $\pm\infty$ are $\kappa_\mp^2$. This proves $(v)$. In case \ref{W3}(b), the function associated with $\hat u$ and $H(-\cdot)$ as in \eqref{eq:class_b} is $w(-t,-z)$. This ends the proof of Proposition \ref{prop:LWP}.
\end{proof}

\subsection{Global existence}

\begin{prop}\label{prop:global}
Assume \ref{W1}-\ref{W3} and, in addition,
\begin{equation*}
\int_{\zeta_+}^{+\infty}\sqrt{W(s)} ds=\int_{-\infty}^{\zeta_-}\sqrt{W(s)} ds=+\infty.
\end{equation*}
Then, for any $u_0\in \Hc$, the solution of Proposition \ref{prop:LWP} is global and, with $v=u-H$, we have
\[
\sup_{t\in \R}\|u(t)\|_{L^\infty}\leq \mathcal C_0\left(E[u_0]\right),\quad
\sup_{t\in \R}\|\py v(t)\|_{L^2}\leq C\left(E[u_0]\right),\quad
\|v(t)\|_{L^2}\leq \|v(0)\|_{L^2}+C\left(E[u_0]\right)|t|.
\]
\end{prop}
The additional condition holds if $W$ grows at least quadratically at infinity, or if $W$ is periodic and not identically zero, which covers all the examples of Section \ref{Sec:appl}.
\begin{proof}
Since $W\geq0$, the conservation of $E$ implies $\frac12\|\partial_x u(t)\|_{L^2}^2\leq E[u_0]$. By Young's inequality $|\partial_x u|\sqrt{2W(u)}\leq \frac12(\partial_x u)^2+W(u)$, we get
\begin{equation*}
\int_\R \big|\partial_x\Theta(u(t,x))\big| dx\leq E[u_0],\quad \Theta(s)=\int_{\zeta_+}^s\sqrt{2W(\sigma)} d\sigma .
\end{equation*}
Since $u(t,x)\to \zeta_+$ as $x\to+\infty$ and $\Theta(\zeta_+)=0$, we have $\|\Theta(u(t))\|_{L^\infty}\leq E[u_0]$. The function $\Theta$ is nondecreasing, with $\Theta(s)\to \pm \infty$ as $s\to \pm \infty$ by hypothesis, so that the set $\{s:\ |\Theta(s)|\leq E[u_0]\}$ is a bounded interval, and the uniform $L^\infty$ bound follows. Also, $\|\py v\|_{L^2}\leq \|\partial_x u\|_{L^2}+\|H'\|_{L^2}$.

For the last bound, we integrate \eqref{eq:Rcal} in $y$, with $\eps=v$. Then, by \eqref{eq:v_eq}, first for $u_0\in H+H^2$ and then by density, using Proposition \ref{prop:LWP}$(ii)$, for all $t\in[0,T_{\max})$ we have
\begin{equation*}
\|v(t)\|_{L^2}^2=\|v(0)\|_{L^2}^2-2\int_0^t\int \py v\left(W'(H+v)-W'(H)\right)=\|v(0)\|_{L^2}^2+2\int_0^t\int H'\Rf[v].
\end{equation*}
Since $\|v\|_{L^\infty}\leq \mathcal C_0+\|H\|_{L^\infty}$, by \eqref{Rf} we have $|\Rf[v]|\leq C|v|$, with $C=C(E[u_0])$, and the derivative of $\|v(t)\|_{L^2}^2$ is bounded by $C\|H'\|_{L^2}\|v(t)\|_{L^2}$. This implies the last bound on $[0,T_{\max})$, and $T_{\max}=+\infty$ by the blow-up alternative. For $t\leq0$ we argue in the same way, by Proposition \ref{prop:LWP}$(v)$.
\end{proof}

\end{document}